\pdfoutput=1
\documentclass[11pt]{article}
\usepackage[left=0.7in,right=0.7in,top=0.9in,bottom=0.9in]{geometry}
\usepackage{enumerate}
\usepackage[OT1]{fontenc}
\usepackage[usenames]{color}
\usepackage{smile}
\usepackage[colorlinks,
linkcolor=red,
anchorcolor=blue,
citecolor=blue
]{hyperref}
\usepackage{mathrsfs}
\usepackage[protrusion=true, expansion=true]{microtype}
\usepackage{float}
\usepackage{subfigure}
\usepackage{amsfonts,amsmath,amssymb,amsthm,url,xspace}
\usepackage{tikz}
\usepackage{verbatim}
\usetikzlibrary{arrows,shapes}
\usepackage{mathtools}
\usepackage{authblk}
\usepackage[bottom]{footmisc}
\usepackage{enumitem}
\usepackage{lscape}
\usepackage{caption}

\usepackage{algorithm}
\usepackage{algorithmicx,algpseudocode}

\ifx\counterwithout\undefined\usepackage{chngcntr}\fi
\counterwithout{equation}{section}

\allowdisplaybreaks[1]

\newcommand{\mR}{\mathbb{R}}

\newcommand{\mE}{\mathbb{E}}

\def\P{{\mathcal P}}

\def\L{{\mathcal L}}

\def\0{{\boldsymbol 0}}

\def\F{{\mathcal F}}

\def\bv{{\boldsymbol{v}}}
\def\bs{{\boldsymbol{s}}}
\def\b1{{\boldsymbol{1}}}
\def\bx{{\boldsymbol{x}}}
\def\bu{{\boldsymbol{u}}}
\def\bd{{\boldsymbol{d}}}

\def\blambda{{\boldsymbol{\lambda}}}

\def\barH{\bar{H}}

\def\bs{{\boldsymbol{s}}}

\def \b0{{\boldsymbol{0}}}
\def\barg{{\bar{g}}}

\def\barH{{\bar{H}}}

\def\bargamma{{\bar{\gamma}}}

\def\barmu{{\bar{\mu}}}

\def\hatmu{{\hat{\mu}}}

\mathtoolsset{showonlyrefs=true}

\usepackage{alphalph}

\allowdisplaybreaks

\begin{document}

\title{Trust-Region Interior-Point Stochastic Sequential Quadratic Programming for Expectation Constrained Optimization with Heavy-Tailed Noise}

\author[1]{Yuchen Fang}
\author[2]{Sen Na}
\author[3]{James Demmel}
\author[4]{Javad Lavaei}

\affil[1]{Department of Mathematics, University of California, Berkeley}
\affil[2]{School of Industrial and Systems Engineering, Georgia Institute of Technology}
\affil[3]{Department of Electrical Engineering and Computer Science, University of California, Berkeley}
\affil[4]{Department of Industrial Engineering and Operations Research, University of California, Berkeley}

\date{}

\maketitle

\begin{abstract}
We propose a trust-region interior-point stochastic sequential quadratic programming (TR-IP-SSQP) method for solving stochastic nonlinear optimization problems with both equality and inequality expectation constraints, where the objective and constraint functions and their derivatives are not available exactly and can be accessed only through noisy stochastic samples. 
The trust-region framework enables the direct (unregularized) use of Hessian information, while inequality constraints are handled via an interior-point strategy based on a logarithmic barrier function with a prescribed decaying barrier parameter sequence. 
Our algorithm allows heavy-tailed noise in the stochastic estimates, requiring only bounded $p$-th moments for some $p\in (1,2]$. To address this challenging noise regime, we combine momentum-based stochastic estimates with a normalization technique tailored to the trust-region SSQP setting. Under standard assumptions, we establish both asymptotic and non-asymptotic convergence guarantees. In particular, we prove a liminf-type almost-sure convergence result when the trust-region radius, momentum parameter, and barrier parameter follow suitable polynomial decay schedules. We further establish non-asymptotic convergence rates over a finite horizon of $T$ iterations. With a suitably chosen barrier parameter, the proposed method achieves a rate of $\mathcal{O}(T^{-\frac{p-1}{6p-4}})$ for the expected KKT residual when the trust-region radius and momentum parameters are constants chosen with knowledge of $p$, and a rate of $\mathcal{O}(T^{-\frac{p-1}{4p}})$ when they are chosen independently of $p$. Numerical experiments on a subset of CUTEst problems demonstrate the practical effectiveness of the proposed approach.
\end{abstract}

\section{Introduction}\label{sec:1}

We consider solving optimization problems of the form
\begin{equation}\label{Intro_StoProb}
\min_{\bx\in\mR^d} \;\;f(\bx)=\mE_{\P_f}[f(\bx;\xi_f)],\quad
\text{s.t.}  \quad c(\bx)=\mE_{\P_c}[c(\bx;\xi_c)]=\b0,\; h(\bx)=\mE_{\P_h}[h(\bx;\xi_h)]\leq \b0, 	
\end{equation}
where $f:\mR^d\to\mR$ is the objective, $f(\cdot;\xi_f)$ denotes its stochastic realization, and $c:\mR^d\to\mR^m$ and $h:\mR^d\to\mR^n$ encode the equality and inequality constraints, respectively, with $c(\cdot;\xi_c)$ and $h(\cdot;\xi_h)$ denoting their corresponding stochastic realizations. Here, $\xi_f$, $\xi_c$, and $\xi_h$ are random variables following the distributions $\P_f$, $\P_c$, and $\P_h$, respectively. We assume that the objective $f(\bx)$ and the constraints $c(\bx)$ and $h(\bx)$, together with their gradients and Jacobians, cannot be evaluated exactly and must instead be estimated via sampling. Problem~\eqref{Intro_StoProb} arises in a wide range of applications, including optimal control,~constrained machine learning, and safe reinforcement learning \citep{Betts2010Practical, Chen2018Constraint, Achiam2017Constrained, Cuomo2022Scientific}.

Among the many approaches to constrained stochastic nonlinear optimization, including penalty methods \citep{Wang2017Penalty, Lu2026Variance} and augmented Lagrangian methods \citep{Shi2026Momentum}, stochastic sequential quadratic programming (SSQP) methods are particularly attractive. 
By combining local quadratic approximations of the objective with linear approximations of the constraints, SSQP methods effectively handle highly nonlinear problems through a sequence of linear-quadratic subproblems, thereby preserving the underlying problem structure and achieving strong practical performance. Motivated by these advantages, SSQP methods have been studied extensively in recent years \citep{Berahas2021Sequential,Berahas2024Stochastic,Curtis2024Stochastic,Na2022adaptive,Na2023Inequality,Fang2024Fully,Fang2024Trust,Fang2026Trust,Fang2026High,Berahas2025Sequential,Gao2025Online,Na2025Derivative}, with rigorous theoretical guarantees established in a variety of settings.

Despite this progress, existing SSQP methods still exhibit several important limitations. First, most existing approaches focus on deterministic constraints. One notable exception is the recent work of \cite{Shen2025Sequential}, which considers expectation equality constraints. For expectation \emph{inequality} constraints, SSQP-type methods remain largely unexplored. To our knowledge, the closest work is \cite{Choudhary2023Stochastic}, which solves relaxed strongly convex quadratic subproblems and establishes only asymptotic convergence under noise with bounded second moments. Second, several methods \citep{Berahas2021Sequential,Berahas2024Stochastic,Curtis2024Stochastic,Fang2024Fully} rely on unbiased stochastic estimators with bounded or diminishing variance. Although such assumptions are standard in stochastic optimization, they can be restrictive in modern large-scale learning applications \citep{Battash2024Revisiting, Zhang2020Why, Ahn2024Linear,Garg2021Proximal}, where stochastic estimators often exhibit heavy-tailed behavior: only the $p$-th moment for some $p\in(1,2]$ is finite, while the variance may be infinite. Existing SSQP methods that relax the bounded-variance assumption \citep{Fang2026Trust,Fang2026High,Berahas2025Sequential} typically require function value estimation and increasing per-iteration sample sizes as the algorithm progresses, resulting in growing computational cost. Third, most existing SSQP methods are line-search-based, and therefore require sufficiently accurate linear-system solves together with positive definiteness of the Hessian matrix on a constraint subspace. Consequently, Hessian modifications are often necessary, limiting the direct~use~of second-order information.

In this paper, we address these limitations by developing a trust-region interior-point stochastic sequential quadratic programming (TR-IP-SSQP) method for solving Problem~\eqref{Intro_StoProb} under heavy-tailed noise. In particular, our method accommodates stochastic estimators with only finite $p$-th moments for some $p\in(1,2]$, allowing for potentially infinite variance. We further establish asymptotic convergence of the method by proving a liminf-type almost-sure convergence result, as well as non-asymptotic iteration (i.e., sample) complexity guarantees within a finite number of iterations $T$. Our study~consists of the following three key components.

\vskip4pt
\noindent \textbf{(1) Expectation inequality constraints.}
To handle inequality constraints, we incorporate an interior-point method (IPM) into the SSQP framework. Interior-point methods are among the most successful approaches for inequality-constrained optimization and form the foundation of widely used solvers such as Ipopt \citep{Waechter2005Implementation}, Knitro \citep{Byrd2006Knitro}, and LOQO \citep{Vanderbei1999LOQO}. IPMs have been extensively studied in both deterministic optimization \citep{Byrd1999Interior,Byrd2000Trust,Curtis2010Interior,Waechter2005Implementation} and stochastic optimization with deterministic inequality constraints \citep{Fang2026Trust,Curtis2026single,He2025Stochastic}. Recent works on IPMs \citep{Curtis2025Interior,Usmanova2024Log} further allow noisy evaluations of the constraint functions and their derivatives under bounded or sub-Gaussian noise. However, extending IPMs to expectation inequality constraints is nontrivial: the slack variables must remain strictly positive \emph{deterministically} at every iteration, while only noisy estimates of the constraints are available. To address this challenge, we adopt a relaxed-feasibility interior-point framework, in which feasibility is not enforced at every iteration but is instead attained asymptotically as the optimization proceeds.

\vskip4pt
\noindent \textbf{(2) Heavy-tailed noise.} 
The heavy-tailed regime, in which only the $p$-th moment of the stochastic noise is bounded, has been studied extensively in unconstrained optimization \citep{Zhang2020Why,Sadiev2023High,Cutkosky2021High,Fang2026Why}, but has received much less attention in constrained settings, where existing studies consider deterministic equality constraints \citep{Fang2026High,Wang2026TRSSQP}. To fill this gap, we adapt a normalization technique originally developed for stochastic gradient descent (SGD) \citep{Cutkosky2020Momentum} to the trust-region framework, enabling stable updates without gradient clipping. 
Clipping-based methods can be highly sensitive to the choice of clipping threshold \citep{Zhang2020Why} and may become unstable when the Hessian and gradient estimates are statistically dependent \citep{Fang2026Why}. Incorporating normalization into trust-region methods is nontrivial because the step direction and step size are determined simultaneously. Consequently, the normalization mechanism must carefully account for their interaction. In addition, to maintain a fixed per-iteration sample size, we employ a Polyak momentum scheme \citep{Cutkosky2020Momentum} that reuses information from previous iterates to smooth stochastic estimates, thereby achieving statistical benefits similar to those of increasing batch sizes without incurring additional sampling costs.

\vskip4pt
\noindent \textbf{(3) Trust-region framework.}
To enable the direct use of second-order information, our method is built upon a trust-region framework. Unlike line-search methods, trust-region methods do not require the Hessian approximation to be positive definite on the null space of the constraint Jacobian, thereby eliminating the need for Hessian modification. Moreover, our trust-region analysis only requires the stochastic merit parameter to remain bounded (above or below, depending on the definition), and we show that such a bound holds deterministically owing to the projection of the momentum estimates (cf. Lemma~\ref{lemma: mu_stabilize}).

We summarize the main contributions of this paper as follows.

\begin{enumerate}

\item We propose a TR-IP-SSQP method to handle stochastic optimization problems with both equality and inequality expectation constraints. To accommodate inequality constraints, we adopt a relaxed-feasibility interior-point framework that does not require strict feasibility at every iteration. Our method allows the stochastic estimates of objective gradients, constraint values, and Jacobians to exhibit heavy-tailed noise, requiring only bounded $p$-th moments for some $p \in (1,2]$.

\item To address the heavy-tailed noise regime, we adapt a normalization technique to the trust-region SSQP setting. In addition, we maintain a fixed per-iteration sample size by constructing stochastic estimates through a Polyak momentum scheme (cf. \eqref{eq:momentum}).

\item Under standard assumptions, we establish both asymptotic and non-asymptotic convergence guarantees for the proposed algorithm. In particular, we prove a liminf-type almost-sure convergence result when the trust-region radius, momentum parameter, and barrier parameter follow suitable polynomial decay schedules. This convergence property is consistent with the results established for interior-point methods in stochastic optimization with \textit{deterministic} inequality constraints \citep{Fang2026Trust,Curtis2026single}. We further establish non-asymptotic convergence rates over a finite horizon of $T$ iterations. With a suitably chosen barrier parameter, the proposed method achieves a rate of $\mathcal{O}(T^{-\frac{p-1}{6p-4}})$ for the expected KKT residual when the trust-region radius and momentum parameters are constants chosen with knowledge of $p$, and a rate of $\mathcal{O}(T^{-\frac{p-1}{4p}})$ when they are chosen independently of $p$.   

\item We validate the practical effectiveness of the proposed algorithm on a subset of CUTEst problems subject to heavy-tailed Student-$t$ and Pareto noise across a range of tail indices.

\end{enumerate}

\vspace{0.15cm}
\noindent\textbf{Notation.} 
We use $\|\cdot\|$ to denote the $\ell_2$ norm for vectors and the operator norm for matrices, and use $I$ and $\b0$ to denote the identity matrix and the zero matrix/vector, respectively, whose dimensions are clear from the context. For the constraints $c(\bx): \mR^d\rightarrow\mR^m$ and $h(\bx): \mR^d\rightarrow\mR^n$, we let $G(\bx)\coloneqq \nabla c(\bx)^{\top}\in\mR^{m\times d}$ and $J(\bx)\coloneqq \nabla h(\bx)^{\top}\in\mR^{n\times d}$ be their respective Jacobian matrices. We use $\bx^{(i)}$ and $\bx^{\min}$ to denote the $i$-th entry and the smallest entry of a vector $\bx$, respectively; $c^{(i)}(\bx)$ and $h^{(i)}(\bx)$ to denote the $i$-th equality and inequality constraint, respectively; and $(\cdot \;;\; \cdot)$ to denote the vertical concatenation of vectors. We let $\bar{(\cdot)}$ denote stochastic estimates, e.g., $\bar{G}(\bx) = \bar{\nabla}c(\bx)^{\top}$ denotes the estimate of $G(\bx) = \nabla c(\bx)^{\top}$ and $\barg(\bx)= \bar{\nabla} f(\bx)$ denotes the estimate of $\nabla f(\bx)$. 
We let $(\widetilde{\cdot})$ denote the momentum of stochastic estimates and $(\widehat{\cdot})$ denote the momentum of stochastic estimates after projection. Given positive sequences $\{a_k, b_k\}$, $a_k = \mathcal{O}(b_k)$ indicates that there exists $C>0$ such that $a_k \leq Cb_k$ for all sufficiently large $k$.

\vspace{0.15cm}

\noindent\textbf{Structure of the paper.}
We introduce the interior-point method and step computation in Section~\ref{sec:2}. In Section~\ref{sec:3}, we present the algorithm design. We establish the asymptotic and non-asymptotic convergence guarantees in Section~\ref{sec:4}, and numerical experiments are presented in Section~\ref{sec:5}. Conclusions are drawn in Section~\ref{sec:6}. The proofs of several lemmas and auxiliary results are deferred to the appendices.

\section{Preliminaries}\label{sec:2}

The Lagrangian associated with Problem~\eqref{Intro_StoProb} is $\L(\bx,\blambda,\btau)=f(\bx)+\blambda^{\top} c(\bx)+\btau^{\top} h(\bx)$, where $\blambda$ and $\btau$ denote the Lagrange multipliers associated with the equality and inequality constraints, respectively. Under standard constraint qualifications, finding a first-order stationary point of Problem~\eqref{Intro_StoProb} is equivalent to finding a triple $(\bx_*,\blambda_*,\btau_*)$ satisfying the KKT conditions
\begin{equation}\label{KKT1}
\begin{aligned}
\nabla f(\bx_*)+G(\bx_*)^{\top}\blambda_*+ J(\bx_*)^{\top}\btau_* & =\b0,\quad
c(\bx_*) = \b0, \quad
h(\bx_*)  \leq \b0, \quad
\btau_*  \geq \b0, \quad
\btau_*^{(i)}h^{(i)}(\bx_*) = 0,    	
\end{aligned}
\end{equation}
for $i = 1,2,\cdots,n$.
Following the interior-point framework, we associate Problem~\eqref{Intro_StoProb} with a barrier problem by introducing slack variables $\bs=(\bs^{(1)};\ldots;\bs^{(n)})\in\mathbb{R}^n$ and augmenting the objective with a logarithmic barrier term. Let $\phi>0$ denote the barrier parameter. The resulting barrier problem is
\begin{equation}\label{BarrierProblem}
\min_{\bx\in \mR^d,\bs\in\mR^n} \;\;  f(\bx)- \phi \sum_{i=1}^n \ln (\bs^{(i)}),\quad
\text{s.t.}\quad c(\bx)=\0,\quad h(\bx)+\bs = \0, \quad \bs> \0.    	
\end{equation} 
Our algorithm approximately solves Problem~\eqref{BarrierProblem} while gradually driving the barrier parameter $\phi$ to zero. The Lagrangian of the barrier problem is $\L_{\phi}(\bx,\bs,\blambda,\btau)=f(\bx)- \phi \sum_{i=1}^n \ln \bs^{(i)}+\blambda^{\top}c(\bx)+\btau^{\top}(h(\bx)+\bs)$. For a fixed barrier parameter $\phi$, a first-order stationary point of \eqref{BarrierProblem} is a quadruple $(\bx_\phi,\bs_\phi,\blambda_\phi,\btau_\phi)$ satisfying
\begin{equation*}
\nabla \L_{\phi}(\bx_{\phi}, \bs_{\phi}, \blambda_{\phi},\btau_{\phi})
= \begin{pmatrix}
\nabla f(\bx_{\phi})+G(\bx_{\phi})^{\top}\blambda_{\phi} + J(\bx_{\phi})^{\top}\btau_{\phi}  \\
-\phi S_{\phi}^{-1}\boldsymbol{e} + \btau_{\phi}   \\
c(\bx_{\phi})  \\
h(\bx_{\phi})+\bs_{\phi} 	
\end{pmatrix} = \b0,	
\end{equation*}
where $\boldsymbol{e}\in\mR^n$ denotes the all-ones vector and $S_{\phi} = \text{diag}(\bs_\phi^{(1)},\bs_\phi^{(2)},\cdots,\bs_\phi^{(n)})$.

At iteration $k$, we denote $\nabla f_k=\nabla f(\bx_k)$, $\barg_k=\barg(\bx_k)$, $\L_{\phi_k}=\L_{\phi_k}(\bx_k,\bs_k,\blambda_k,\btau_k)$, and $\nabla \L_{\phi_k}=\nabla\L_{\phi_k}(\bx_k,\bs_k,\blambda_k,\btau_k)$, where $\phi_k$ is the current barrier parameter (similarly for $f_k, c_k,h_k,G_k,J_k,\bar{c}_k,\bar{h}_k,\bar{G}_k,\bar{J}_k,S_k$). We also define the \emph{true} Lagrange multipliers at iteration $k$ as
\begin{equation}\label{def:true_Lag_para}
\btau_k=\phi_k S_k^{-1}\boldsymbol{e},\qquad
\blambda_k=-[G_kG_k^{\top}]^{-1}G_k\bigl(\nabla f_k+ J_k^{\top}\btau_k\bigr).
\end{equation}
To measure convergence, we use the KKT vector $\nabla \L_{\phi_k}$ for the barrier problem \eqref{BarrierProblem}, while we define the KKT vector associated with Problem~\eqref{Intro_StoProb} as
\begin{equation}\label{def:KKT}
V_k = \begin{pmatrix}
\nabla f_k + G_k^{\top}\blambda_k + J_k^{\top}\btau_k \\
c_k\\
\max\{h_k,\0\}\\
h_k \circ \btau_k	
\end{pmatrix},	
\end{equation}
where $\max\{h_k,\0\}$ is an element-wise operation and $h_k \circ \btau_k = (h_k^{(1)} \btau_k^{(1)} ;  \dots; h_k^{(n)} \btau_k^{(n)})$ denotes the Hadamard product. We omit an explicit nonnegativity residual for $\btau_k$, since the definition \eqref{def:true_Lag_para} guarantees that
$\btau_k^{(i)} \geq 0$ for all $1\leq i \leq n$ and $k\geq 0$.

\subsection{TR-IP-SSQP subproblem}

At iteration $k$, we obtain stochastic estimates of the objective gradient, constraint values, and constraint Jacobians $\barg_k,\bar{c}_k,\bar{h}_k,\bar{G}_k,\bar{J}_k$. We then construct momentum-based estimates using the momentum parameter $\theta_k$:
\begin{align}\label{eq:momentum}
\widetilde{g}_k & = (1-\theta_k)\widetilde{g}_{k-1} + \theta_k\bar{g}_k, \quad\;\;
\widetilde{c}_k  = (1-\theta_k)\widetilde{c}_{k-1} + \theta_k\bar{c}_k, \quad \widetilde{h}_k  = (1-\theta_k )\widetilde{h}_{k-1}  + \theta_k \bar{h}_k, \notag \\
\widetilde{G}_k  & = (1-\theta_k)\widetilde{G}_{k-1} + \theta_k \bar{G}_k, \quad
\widetilde{J}_k  = (1-\theta_k )\widetilde{J}_{k-1} + \theta_k \bar{J}_k.	
\end{align}
We apply \eqref{eq:momentum} for $k\geq1$, while for $k=0$ we set $\widetilde{g}_0 = \barg_0$, $\widetilde{c}_0 = \bar{c}_0$, $\widetilde{h}_0 = \bar{h}_0$, $\widetilde{G}_0 = \bar{G}_0$, and $\widetilde{J}_0 = \bar{J}_0$. For simplicity, we use the same momentum parameter for all estimates.

Next, we project the momentum-based estimates $(\widetilde{g}_k,\widetilde{c}_k, \widetilde{h}_k, \widetilde{G}_k, \widetilde{J}_k)$ onto closed balls. Specifically, we define
\begin{equation}
\begin{aligned}\label{eq:proj_momentum}
\widehat{g}_k  & = \text{Proj}_{\mathcal{B}(\kappa_{\nabla f})}(\widetilde{g}_k), \quad  \widehat{c}_k = \text{Proj}_{\mathcal{B}(\kappa_{c})}(\widetilde{c}_k),  \quad
\widehat{h}_k = \text{Proj}_{\mathcal{B}(\kappa_{h})}(\widetilde{h}_k),\\
\widehat{G}_k  & = \text{Proj}_{\mathcal{B}(\kappa_{G})}(\widetilde{G}_k), \quad  \widehat{J}_k = \text{Proj}_{\mathcal{B}(\kappa_{J})}(\widetilde{J}_k),
\end{aligned}
\end{equation}
where $\mathcal{B}(r) = \{\boldsymbol{y}: \|\boldsymbol{y}\|\leq r\}$ is the ball centered at the origin with radius $r$ and $\text{Proj}_{\mathcal{B}(r)}(\boldsymbol{y}) = \min\{1,r/\|\boldsymbol{y}\|\}\boldsymbol{y}$ denotes the radial projection onto $\mathcal{B}(r)$. The constants $\kappa_{\nabla f}$, $ \kappa_{c}$,  $\kappa_h$, $\kappa_G$, $\kappa_J>0$ are chosen such that $\|\nabla f_k\|\leq \kappa_{\nabla f}$, $ \|c_k\|\leq \kappa_c$, $ \|h_k\|\leq \kappa_h$, $\|G_k\| \leq \kappa_G$, and $\|J_k\|\leq \kappa_J$ for all $k \geq 0$. This projection step keeps these estimates bounded, which in particular yields a deterministic upper bound on the merit parameter (cf. Lemma~\ref{lemma: mu_stabilize}). See Remark~\ref{remark: projection} for a more detailed discussion.

Given the current iterate $(\bx_k,\bs_k)$, the barrier parameter $\phi_k$, and the projected momentum estimates above, we formulate the TR-IP-SSQP subproblem for \eqref{BarrierProblem} as
\begin{equation}\label{def:SQPsubproblem_1}
\begin{aligned}
\min_{\Delta\bx_k\in\mathbb{R}^d,\;\Delta\bs_k\in\mathbb{R}^n}\;\;
& \widehat{g}_k^{\top}\Delta\bx_k - \phi_k \boldsymbol{e}^{\top}S_k^{-1}\Delta\bs_k
+ \frac{1}{2}\Delta\bx_k^{\top}\barH_k\Delta\bx_k
+ \frac{1}{2}\phi_k\Delta\bs_k^{\top} S_k^{-2}\Delta\bs_k \\
\text{s.t.}\quad\quad\quad
& \widehat{c}_k + \widehat{G}_k\Delta\bx_k = \b0,\quad
\widehat{h}_k + \bs_k + \widehat{J}_k\Delta\bx_{k} + \Delta\bs_k = \b0, \\
& \|(\Delta\bx_k; S_k^{-1}\Delta\bs_k)\| \le \Delta_k,\quad
\bs_k + \Delta\bs_k \ge (1-\epsilon_s)\bs_k,
\end{aligned}		
\end{equation}
where $\barH_k$ is a symmetric matrix that approximates the Hessian $\nabla^2_{\bx}\L_{\phi_k}$ and $\Delta_k$ denotes the trust-region radius, both to be specified later, and $\epsilon_s\in(0,1)$ is a user-specified parameter.

The formulation above follows deterministic interior-point trust-region methods \citep{Byrd1999Interior, Byrd2000Trust, Curtis2010Interior}, as well as the recent stochastic interior-point method \citep{Fang2026Trust}. The slack variable $\bs$ is treated as an independent variable and updated simultaneously with $\bx$. 
Specifically, Problem~\eqref{def:SQPsubproblem_1} is a local linear-quadratic approximation of the barrier problem \eqref{BarrierProblem}. 
The objective function is a quadratic approximation of the Lagrangian of \eqref{BarrierProblem}, while the constraints are linear approximations of the constraints of \eqref{BarrierProblem}. 
Since the exact objective gradient, constraint values, and constraint Jacobians are unavailable, we construct these approximations using the projected momentum estimates introduced above. To ensure that these local approximations remain reliable, we restrict the step to a neighborhood of $(\bx_k,\bs_k)$ through the trust-region constraint $ \|(\Delta\bx_k;S_k^{-1}\Delta\bs_k)\|\leq \Delta_k$. In~addition,~to~maintain the positivity of the slack variables, we impose the fraction-to-boundary condition~$\bs_k+\Delta\bs_k \ge (1-\epsilon_s)\bs_k$.
This design places the method within a relaxed-feasibility framework, in which it is possible that $h_k^{(i)}>0$ for some $i$. Nevertheless, the constraint violation vanishes asymptotically (cf. Theorems~\ref{theorem_1} and \ref{theorem}), provided the barrier parameter $\phi_k$ decays appropriately. This design differs fundamentally from the stochastic IPMs of \cite{Curtis2025stochastic,Curtis2026single}, which handle deterministic bound and inequality constraints, respectively, without slack variables. In those methods, the barrier is applied directly to the constraint values (i.e., $\bs_k=-h_k$ in our notation), and every iterate is confined to a prescribed inner neighborhood of the feasible region, $h_k\le-\tilde{\theta}_k\boldsymbol{e}$ with $\tilde{\theta}_k\downarrow0$, so that strict feasibility is maintained throughout the algorithm.

Our relaxed-feasibility framework offers two main advantages. First, it provides greater flexibility and has been observed empirically to improve practical performance \citep{Zhang1994Convergence}. Second, it naturally accommodates noisy constraint estimates. Since only the stochastic estimate $\bar{h}_k$ is accessible and the projected momentum estimate $\widehat{h}_k$ is used in the TR-IP-SSQP subproblem, enforcing $\widehat{h}_k\le -\tilde{\theta}_k$ for some prescribed sequence $\{\tilde{\theta}_k\}$ is generally impossible. Moreover, setting $\bs_k=-\widehat{h}_k$ may produce negative slack variables, rendering the logarithmic barrier term ill-defined. Instead, the fraction-to-boundary condition avoids the difficulties described above, reduces the number of tuning parameters, and aligns the method with classical deterministic interior-point algorithms. In practice, $\epsilon_s$ is typically chosen close to one, e.g., $\epsilon_s=0.9$ or $0.99$ \citep{Byrd2000Trust}.

\subsection{Computing the step}\label{sec: Computing the (rescaled) trial step}

Now we compute a composite step $\bd_k = (\Delta\bx_k;\Delta\bs_k)$ based on the subproblem \eqref{def:SQPsubproblem_1}. We first reformulate \eqref{def:SQPsubproblem_1} as\vskip-0.3cm
\begin{equation}\label{def:SQPsubproblem2}
\begin{aligned}
\min_{\bd_k\in\mR^{d+n}} \;\; \widehat{\psi}_k^{\top}\bd_k + \frac{1}{2}\bd_k^{\top} \bar{W}_k\bd_k, \qquad
\text{s.t.}\;\;\;\; \widehat{\vartheta}_k+\widehat{A}_k\bd_k=\b0, \; \|(\Delta\bx_k;S_k^{-1}\Delta\bs_k)\|\leq\Delta_k,\;
S_k^{-1}\Delta\bs_k \geq -\epsilon_s \boldsymbol{e},	
\end{aligned}
\end{equation}\vskip-0.3cm
\noindent where $\widehat{\psi}_k=(\widehat{g}_k ; -\phi_k S_k^{-1} \boldsymbol{e}), \widehat{\vartheta}_k = (\widehat{c}_k ; \widehat{h}_k+\bs_k)$, $ \bar{W}_k=\begin{pmatrix}
\barH_k & 0 \\ 0 & \phi_k S_k^{-2}
\end{pmatrix}$, and $\widehat{A}_k = \begin{pmatrix}
\widehat{G}_k & 0 \\
\widehat{J}_k & I	
\end{pmatrix}$.

A potential difficulty in solving \eqref{def:SQPsubproblem2} is infeasibility, namely, the linearized constraints and the trust-region constraint have no intersection. To address this issue, we decompose the  step into a \emph{normal step} $\bw_k\in\operatorname{im}(\widehat{A}_k^{\top})$ and a \emph{tangential step} $\bt_k\in\ker(\widehat{A}_k)$:
\begin{equation*}
\bd_k =  \bw_k + \bt_k = \begin{pmatrix}
\bw^x_k \\ \bw^s_k
\end{pmatrix} + \begin{pmatrix}
\bt^x_k \\ \bt^s_k
\end{pmatrix}.
\end{equation*}
We use $\bw^x_k$, $\bw^s_k$ and $\bt^x_k$, $\bt^s_k$ to denote the components of the normal and tangential steps corresponding to $\Delta\bx_k$ and $\Delta\bs_k$, respectively. To enforce the trust-region constraint, we also decompose the trust-region radius $\Delta_k$ into two components that separately control the lengths of the (rescaled) normal and tangential steps. Since $(\Delta\bx_k;S_k^{-1}\Delta\bs_k) = (\bw^x_k ; S_k^{-1} \bw^s_k)+ (\bt^x_k ; S_k^{-1} \bt^s_k)$, we impose the constraints
\begin{equation}\label{trust-region decom}
\|(\bw^x_k ; S_k^{-1} \bw^s_k)\| \leq \breve{\Delta}_k \coloneqq \omega\Delta_k, \quad   \| (\bt^x_k ; S_k^{-1} \bt^s_k) \| \leq \hat{\Delta}_k \coloneqq \Delta_k - \|(\bw^x_k ; S_k^{-1} \bw^s_k)\|,
\end{equation}
where $\omega\in(0,1)$ is a user-specified parameter. Similarly, we decompose the fraction-to-boundary condition $S_k^{-1}\Delta\bs_k  = S_k^{-1}\bw^s_k +  S_k^{-1} \bt^s_k  \geq -\epsilon_s \boldsymbol{e}$ in \eqref{def:SQPsubproblem2} as
\begin{equation}\label{fraction to boundary decom}
S_k^{-1}\bw^s_k \geq -\omega\epsilon_s \boldsymbol{e} \quad\quad\text{and}\quad\quad S_k^{-1}\bt^s_k \geq -\epsilon_s \boldsymbol{e} - S_k^{-1}\bw_k^s.
\end{equation}
For simplicity, we use the same parameter $\omega$ in both decompositions.

We first compute the normal step $\bw_k$. Assuming that $\widehat{A}_k$ has full row rank (cf. Assumption~\ref{assump1}), we define
\begin{equation}\label{eq:Sto_compute_v_k}
\begin{pmatrix}
\bv_k^x \\ \bv_k^s
\end{pmatrix} = \bv_k := -\widehat{A}_k^{\top}[\widehat{A}_k\widehat{A}_k^{\top}]^{-1}\widehat{\vartheta}_k.
\end{equation}
In the absence of trust-region and fraction-to-boundary constraints, one could simply set $\bw_k=\bv_k$, which yields $\widehat{\vartheta}_k + \widehat{A}_k\bw_k=\b0$. However, to ensure both \eqref{trust-region decom} and \eqref{fraction to boundary decom}, we have to introduce a scaling factor  $\bargamma_k\in(0,1]$ and retract the normal step as $\bw_k = \bargamma_k\bv_k$, which gives $\widehat{\vartheta}_k + \widehat{A}_k\bw_k=(1-\bargamma_k)\widehat{\vartheta}_k$. To determine an appropriate  value of $\bargamma_k$, we observe that
\begin{equation*}
\begin{pmatrix}
\bw_k^x \\ S_k^{-1}\bw_k^s
\end{pmatrix} =  \underbrace{\begin{pmatrix}
I & 0 \\ 0 & S_k^{-1}
\end{pmatrix}}_{R_k}\begin{pmatrix}
\bw_k^x \\ \bw_k^s
\end{pmatrix} = \bargamma_k R_k\bv_k.
\end{equation*}
Therefore, the trust-region constraint $\|\bargamma_k R_k\bv_k\| = \|(\bw^x_k ; S_k^{-1} \bw^s_k)\| \leq  \omega\Delta_k$ yields $\bargamma_k \leq \frac{\omega\Delta_k}{\|R_k\bv_k\|}$. Further, the fraction-to-boundary condition $\bargamma_k S_k^{-1}\bv^s_k = S_k^{-1}\bw^s_k \geq -\omega\epsilon_s \boldsymbol{e}$ holds provided $\bargamma_k \leq \frac{\omega\epsilon_s}{\|S_k^{-1}\bv_k^s\|}$. We thus choose the scaling factor $\bargamma_k$ as
\begin{equation*}
\bargamma_k = \min\left\{
\frac{\omega\epsilon_s}{\|S_k^{-1}\bv_k^s\|},
\frac{\omega\Delta_k}{\|R_k\bv_k\|},\tilde{\zeta}\Delta_k, 1 \right\},        
\end{equation*}	
where $\tilde{\zeta}>0$ is a user-specified parameter. Here, a ratio with a zero denominator is understood as $+\infty$.

Given the normal step $\bw_k$, the tangential step $\bt_k$ is computed by approximately~solving
\begin{equation}\label{eq:Sto_tangential_step1}
\begin{aligned}
\min_{\bt_k\in\mR^{d+n}} \;\;& \mathcal{M}(\bt_k)=\frac{1}{2}\bt_k^{\top}\bar{W}_k\bt_k+(\widehat{\psi}_k+\bar{W}_k\bw_k)^{\top}\bt_k\\
\text{s.t.}\;\;\;\; & \widehat{A}_k\bt_k=\b0, \; \|(\bt_k^x;S_k^{-1}\bt_k^s)\|\leq\hat{\Delta}_k, \; S_k^{-1}\bt_k^s \geq -\epsilon_s\boldsymbol{e} - S_k^{-1}\bw_k^s.  
\end{aligned}		
\end{equation}
The objective function in \eqref{eq:Sto_tangential_step1} is obtained by substituting the decomposition $\bd_k=\bw_k+\bt_k$ into the subproblem \eqref{def:SQPsubproblem2} and removing all terms that are independent of $\bt_k$, since the normal step $\bw_k$ has already been computed. The equality constraint $\widehat{A}_k\bt_k=\b0$ restricts the tangential step to the kernel of $\widehat{A}_k$, as required by the step decomposition, while the trust-region constraint and the fraction-to-boundary condition are inherited from the decompositions in \eqref{trust-region decom} and \eqref{fraction to boundary decom}, respectively.

Solving \eqref{eq:Sto_tangential_step1} directly may be complicated by the coupled trust-region constraint and fraction-to-boundary condition, so we derive an auxiliary subproblem with a simpler constraint. Since $\bargamma_k$ ensures $\|S_k^{-1}\bw_k^s\|\le\omega\epsilon_s$, the condition $S_k^{-1}\bt_k^s \ge -\epsilon_s\boldsymbol{e}-S_k^{-1}\bw_k^s$ is satisfied whenever $\|S_k^{-1}\bt_k^s \|\le\epsilon_s-\|S_k^{-1}\bw_k^s\|$. Using $\|S_k^{-1}\bt_k^s \|\le \|(\bt_k^x;S_k^{-1}\bt_k^s)\| = \|R_k \bt_k\|$, the trust-region constraint and the fraction-to-boundary condition in \eqref{eq:Sto_tangential_step1} are satisfied simultaneously whenever $\|R_k \bt_k\| \le \min\{\hat{\Delta}_k,\epsilon_s-\|S_k^{-1}\bw_k^s\|\}$, and since $\|R_k\bt_k\|\leq \|R_k\|\|\bt_k\|$, this in turn holds whenever $\|\bt_k\| \le \min\{\hat{\Delta}_k,\epsilon_s-\|S_k^{-1}\bw_k^s\|\}/\|R_k\|$. This motivates the auxiliary subproblem
\begin{equation}\label{eq:Sto_tangential_step_2}
\begin{aligned}
\min_{\bt_k\in\mR^{d+n}} \;\;& \widehat{\mathcal{M}}(\bt_k)=\frac{1}{2}\bt_k^{\top}\bar{W}_k\bt_k+(\widehat{\psi}_k+\bar{W}_k\bw_k)^{\top}\bt_k\\
\text{s.t.}\;\;\;\; & \widehat{A}_k\bt_k=\b0, \; \| \bt_k\| \le \frac{\min\{\hat{\Delta}_k,\epsilon_s-\|S_k^{-1}\bw_k^s\|\}}{\|R_k\|}, 
\end{aligned}		
\end{equation}
whose objective $\widehat{\mathcal{M}}(\cdot)$ coincides with $\mathcal{M}(\cdot)$ in \eqref{eq:Sto_tangential_step1}. We retain the separate symbol only to track which feasible set it is being minimized over. By construction, every $\bt_k$ feasible~for \eqref{eq:Sto_tangential_step_2} is feasible for \eqref{eq:Sto_tangential_step1}. Consequently, the feasible region of \eqref{eq:Sto_tangential_step_2} is a subset of that of~\eqref{eq:Sto_tangential_step1}, and the optimal value of \eqref{eq:Sto_tangential_step_2} is no smaller than that of \eqref{eq:Sto_tangential_step1}. In this sense, \eqref{eq:Sto_tangential_step_2} is a more conservative surrogate for \eqref{eq:Sto_tangential_step1}.

For the sake of computational efficiency, we do not need to solve \eqref{eq:Sto_tangential_step1} to optimality. Instead, we only require the computed step $\bt_k$ to be feasible for \eqref{eq:Sto_tangential_step1} and to achieve at least a fraction $\kappa_{fcd}\in(0,1]$ of the Cauchy reduction of the auxiliary subproblem \eqref{eq:Sto_tangential_step_2} (such a requirement can be met, e.g., by the Cauchy point of \eqref{eq:Sto_tangential_step_2}, i.e., one step of the projected conjugate gradient method applied to \eqref{eq:Sto_tangential_step_2}; see \citealp{Byrd1999Interior}):
\begin{equation}\label{ns:equ:1}
\mathcal{M}(\bt_k) -\mathcal{M}(\b0) \leq \kappa_{fcd}[ \widehat{\mathcal{M}}(\bt_k^C) -\widehat{\mathcal{M}}(\b0)], 
\end{equation}
where $\bt_k^C$ is the Cauchy point of the subproblem \eqref{eq:Sto_tangential_step_2}.

In what follows, we derive an explicit upper bound on the Cauchy reduction on the right-hand side of \eqref{ns:equ:1} for use in the later analysis, as is standard in the trust-region literature \citep{Nocedal2006Numerical, Fang2024Fully, Fang2024Trust}. In particular, for any $\bt_k\in\ker(\widehat{A}_k)$, there exists a unique $\bu_k\in\mR^{d-m}$ such that $\bt_k=\widehat{Z}_k\bu_k$, where $\widehat{Z}_k\in\mR^{(d+n)\times (d-m)}$ is a matrix whose columns form an orthonormal basis for $\ker(\widehat{A}_k)$ satisfying $\widehat{Z}_k^{\top}\widehat{Z}_k=I$ and $\widehat{Z}_k\widehat{Z}_k^{\top}=\widehat{P}_k$, with $\widehat{P}_k = I-\widehat{A}_k^{\top}[\widehat{A}_k\widehat{A}_k^{\top}]^{-1}\widehat{A}_k$ denoting the orthogonal projection matrix onto $\ker(\widehat{A}_k)$. With this reparameterization, it follows that $\bt_k^C = \widehat{Z}_k\bu_k^C$, where $\bu_k^C$ is the Cauchy point of the problem:
\begin{equation}\label{eq:Sto_tangential_step2}
\begin{aligned}
\min_{\bu_k\in\mR^{d-m}} \;\;& \widetilde{\mathcal{M}}(\bu_k)=\frac{1}{2}(\widehat{Z}_k\bu_k)^{\top}\bar{W}_k\widehat{Z}_k\bu_k +[\widehat{Z}_k^{\top}(\widehat{\psi}_k+\bar{W}_k\bw_k)]^{\top}\bu_k\\
\text{s.t.}\;\;\;\; &  \| \bu_k\| \leq \frac{\min\{\hat{\Delta}_k,\epsilon_s-\|S_k^{-1}\bw_k^s\|\}}{\|R_k\|}.
\end{aligned}
\end{equation}
The above problem is simply rewritten from \eqref{eq:Sto_tangential_step_2} under the substitution $\bt_k=\widehat{Z}_k\bu_k$, from which we know $\widehat{\mathcal{M}}(\bt_k) = \widetilde{\mathcal{M}}(\bu_k)$. 
The expression for the Cauchy point $\bu_k^C$ can be found in \citet[Section 4.1, Algorithm 4.2]{Nocedal2006Numerical}, while a direct application of \citet[Lemma 2.1]{Fang2024Fully} to the reduced Hessian $\widehat{Z}_k^{\top}\bar{W}_k\widehat{Z}_k$ yields the following bound on the Cauchy reduction $\widehat{\mathcal{M}}(\bt_k^C) -\widehat{\mathcal{M}}(\b0) = \widetilde{\mathcal{M}}(\bu_k^C)-\widetilde{\mathcal{M}}(\b0)$. We omit the proof.

\begin{lemma}\label{lem:1}
For all $k\geq 0$, the Cauchy reduction of Problem~\eqref{eq:Sto_tangential_step2} satisfies
\begin{align*}
\widetilde{\mathcal{M}}(\bu_k^C)-\widetilde{\mathcal{M}}(\b0)  &
\leq -\|\widehat{Z}_k^{\top}(\widehat{\psi}_k + \bar{W}_k\bw_k)\| \frac{\min\{\hat{\Delta}_k,\epsilon_s-\|S_k^{-1}\bw_k^s\|\}}{\|R_k\|} + \frac{1}{2}\|\widehat{Z}_k^{\top}\bar{W}_k\widehat{Z}_k\|\frac{\min\{\hat{\Delta}_k^2,(\epsilon_s-\|S_k^{-1}\bw_k^s\|)^2\}}{\|R_k\|^2}.
\end{align*}		
\end{lemma}

By Lemma~\ref{lem:1} and \eqref{ns:equ:1}, we derive the following reduction guarantee on $\bt_k$:
\begin{align*}
\mathcal{M}(\bt_k) & - \mathcal{M}(\b0) \leq \kappa_{fcd}[ \widehat{\mathcal{M}}(\bt_k^C) -\widehat{\mathcal{M}}(\b0) ] = \kappa_{fcd}[ \widetilde{\mathcal{M}}(\bu_k^C)-\widetilde{\mathcal{M}}(\b0) ] \\
& \leq -\kappa_{fcd} \|\widehat{Z}_k^{\top}(\widehat{\psi}_k + \bar{W}_k\bw_k)\| \frac{\min\{\hat{\Delta}_k,\epsilon_s-\|S_k^{-1}\bw_k^s\|\}}{\|R_k \|} + \frac{\kappa_{fcd}}{2}\|\widehat{Z}_k^{\top}\bar{W}_k\widehat{Z}_k\|\frac{\min\{\hat{\Delta}_k^2,(\epsilon_s-\|S_k^{-1}\bw_k^s\|)^2\}}{\|R_k \|^2}.
\end{align*}
We mention that \eqref{eq:Sto_tangential_step2} is introduced solely for theoretical analysis. In practice, the method approximately solves \eqref{eq:Sto_tangential_step1} or \eqref{eq:Sto_tangential_step_2}, and the explicit construction of the null-space basis $\widehat{Z}_k$ is never required computationally.

\section{TR-IP-SSQP Method}\label{sec:3}

In this section, we describe our algorithm design, which is summarized in Algorithm~\ref{Alg:TR-IP-SSQP}. At iteration $k$, we are given the current iterate $(\bx_k,\bs_k)$, the constants $\tilde{\zeta}$, $\zeta>0$, $\omega$, $\epsilon_s \in(0,1)$, $\kappa_{fcd}\in(0,1]$, $\rho>1$, and the parameters $(\beta_k, \theta_k, L_{\nabla f,k}, L_{G,k},L_{J,k}, \barmu_{k-1} , \phi_k)$. Here, $\beta_k\in(0,\beta_{\max}]$ is the input radius-related parameter with $\beta_{\max}>0$ being a prescribed upper bound, and $\theta_k\in(0,1]$ is the momentum parameter in \eqref{eq:momentum}. The constants $L_{\nabla f,k}$,  $L_{G,k}$, and $L_{J,k}$ are the positive (estimated, valid) Lipschitz constants of $\nabla f(\bx), G(\bx)$, and $J(\bx)$, respectively (where valid means that the corresponding Lipschitz inequalities hold with these constants on the segment between $\bx_k$ and $\bx_{k+1}$). In practice, they can be estimated by the procedures in \cite{Curtis2018Exploiting} and \cite{Berahas2021Sequential}. Finally, $\barmu_{k-1}$ is the merit parameter of the $\ell_2$ merit function (see \eqref{merit_func}) obtained after the $(k-1)$-th iteration, and $\phi_k$ is the barrier parameter in the $k$-th iteration. The sequences $\{\beta_k, \theta_k, \phi_k\}$ are prescribed and deterministic. With~these parameters, we proceed with the following four steps.

\vskip4pt
\noindent\textbf{Step 1: Obtain stochastic estimates and compute projected momentum.} We sample realizations $\xi^g_k,\xi^c_k,\xi^h_k,\xi^G_k,\xi^J_k$ and compute estimates 
\begin{equation*}
\barg_k=\nabla f(\bx_k;\xi^g_k), \;\; \bar{c}_k = c(\bx_k;\xi^c_k),\;\; \bar{h}_k = h(\bx_k;\xi^h_k),\;\; \bar{G}_k = G(\bx_k;\xi^G_k),\;\; \bar{J}_k = J(\bx_k;\xi^J_k).
\end{equation*}
Here, $\xi^g_k$ is a realization of $\xi_f$, $\xi^c_k$ and $\xi^G_k$ are realizations of $\xi_c$, $\xi^h_k$ and $\xi^J_k$ are realizations of $\xi_h$, and $G(\bx;\xi_c)\coloneqq\nabla c(\bx;\xi_c)^{\top}$ and $J(\bx;\xi_h)\coloneqq\nabla h(\bx;\xi_h)^{\top}$ denote the sample Jacobians.
We then update the momentum estimates as in \eqref{eq:momentum}, and project them to obtain  $(\widehat{g}_k, \widehat{c}_k, \widehat{h}_k, \widehat{G}_k, \widehat{J}_k)$ according to \eqref{eq:proj_momentum}. For simplicity, we assume all estimates are nonzero. Next, we compute the stationarity measure
\begin{equation}\label{def:Qk}
\widehat{Q}_k = (\widehat{P}_k\widehat{\psi}_k; \widehat{\vartheta}_k),
\end{equation}
where $\widehat{\psi}_k=(\widehat{g}_k ; -\phi_k S_k^{-1}\boldsymbol{e}), \widehat{\vartheta}_k = (\widehat{c}_k ; \widehat{h}_k+\bs_k)$, and $\widehat{P}_k = I-\widehat{A}_k^{\top}[\widehat{A}_k\widehat{A}_k^{\top}]^{-1}\widehat{A}_k$. For simplicity, we also assume $\widehat{\vartheta}_k \neq \b0$. We mention that we do not require any independence among $\xi^g_k,\xi^c_k,\xi^h_k,\xi^G_k,\xi^J_k$. For instance, we can use the same sample to estimate both the constraint value and Jacobian.

\vskip4pt
\noindent\textbf{Step 2: Compute control parameters and the trust-region radius.} 
We compute a matrix $\barH_k$ that approximates the Hessian of the Lagrangian $\nabla_{\bx}^2\L_{\phi_k}$ and define $\bar{W}_k=\text{diag}(\barH_k,\phi_k S_k^{-2})$. Using $\bv_k$ defined in \eqref{eq:Sto_compute_v_k}, we then compute the control parameters
\begin{equation}\label{def:control_para}
\begin{aligned}
\eta_{k} &  = \zeta\cdot \frac{\|\bv_k\|}{ \|\widehat{\vartheta}_k\| }, \quad
\delta_k  = L_{\nabla f , k }+ 2 \|\barH_k\| + \barmu_{k-1}(L_{G,k} + L_{J,k}) + \phi_k\left(\frac{2}{1-\epsilon_s} + 2 \right), \quad
\alpha_k   = \frac{\beta_k}{\eta_{k}\sqrt{\delta_k} + \zeta }.
\end{aligned}		
\end{equation}
The trust-region radius is then defined by
\begin{equation}\label{eq:tr_radius}
\Delta_k= \eta_{k}\alpha_k.
\end{equation}

\begin{remark}
The control parameters are introduced primarily to simplify parameter tuning in the convergence analysis (cf. Lemmas~\ref{lemma:para_known} and \ref{lemma:para_unknown}). Their design follows the same philosophy as that in \cite{Fang2024Fully}, but is adapted to the interior-point setting through the inclusion of the term $\phi_k(\frac{2}{1-\epsilon_s} + 2)$ in the definition of $\delta_k$. In the convergence analysis of objective-value-free stochastic optimization methods, such as SGD, it is common to scale the step length by the Lipschitz constant of the objective gradient $L_{\nabla f}$ \citep[e.g., see][]{Huebler2024gradient,Zhang2020Why,Fang2026Why}. Analogously, our analysis requires the step length to be scaled by $L_{\nabla f} + \hatmu(L_G+L_J)$, where $L_G, L_J$ are Lipschitz constants of the constraint Jacobians $G(\bx)$ and $J(\bx)$, respectively (cf. Assumption~\ref{assump1}), and $\hatmu$ is a deterministic upper bound on the merit parameter (cf. Lemma~\ref{lemma: mu_stabilize}). In practice, however, this quantity is difficult to use for parameter tuning because $\hatmu$ is generally unknown and challenging to estimate accurately. To circumvent~this~issue, we introduce $\delta_k$ to rescale the trust-region radius at each iteration. 
\end{remark}

\begin{algorithm}[t]
\caption{TR-IP-SSQP with Expectation Constraints and Heavy-Tailed Noise}\label{Alg:TR-IP-SSQP}
\begin{algorithmic}[1]
\State \textbf{Input:} Initialization $(\bx_0,\bs_0)$ with $\bs_0>\0$,  $\barmu_{-1}>0$; parameters $\zeta,\tilde{\zeta}>0$, $\omega,\epsilon_s\in(0,1)$, $\kappa_{fcd}\in(0,1]$, $\rho>1$, positive Lipschitz constants $\{L_{\nabla f,k}, L_{G,k}, L_{J,k}\}$, radius-related sequence $\{\beta_k\}\subseteq (0,\beta_{\max}]$, momentum parameter sequence $\{\theta_k\}\mathrel{\subseteq} (0,1]$, and positive nonincreasing barrier parameter sequence $\{\phi_k\}$.
\For {$k=0,1,\ldots$}
\State Obtain $\barg_k,\bar{c}_k,\bar{h}_k,\bar{G}_k,\bar{J}_k$, update the momentum estimates as in \eqref{eq:momentum}, and then project them as in \eqref{eq:proj_momentum}.
\State Compute $\widehat{Q}_k$ in \eqref{def:Qk} and $\bv_k$ in \eqref{eq:Sto_compute_v_k}, and construct $\barH_k$ and $\bar{W}_k = \text{diag}(\barH_k,\phi_k S_k^{-2})$.  
\State Generate control parameters in \eqref{def:control_para} and the trust-region radius $\Delta_k$ in \eqref{eq:tr_radius}.
\State Compute the step $\bd_k$ following Section~\ref{sec: Computing the (rescaled) trial step}.
\State Update $\bx_{k+1} = \bx_k+\Delta\bx_k$ and $\bs_{k+1} = \bs_k + \Delta\bs_k$. 
\State Set the merit parameter $\barmu_k \mathrel{\leftarrow} \barmu_{k-1}$ and compute the predicted reduction in~\eqref{def:Pred_k}. Update $\barmu_k \mathrel{\leftarrow} \rho \barmu_k$, recomputing \eqref{def:Pred_k} with the same step $\bd_k$, until \eqref{eq:pred_threshold} is satisfied.
\EndFor
\end{algorithmic}
\end{algorithm}

\vskip4pt
\noindent\textbf{Step 3: Compute the step and update the iterate.} Using the trust-region radius $\Delta_k$ in \eqref{eq:tr_radius}, we compute the step $\bd_k = (\Delta\bx_k ; \Delta\bs_k)$ according to the procedure described in Section~\ref{sec: Computing the (rescaled) trial step}. The iterate is then updated as
\begin{equation*}
\bx_{k+1}=\bx_k+\Delta\bx_k,\quad\quad \bs_{k+1}=\bs_k + \Delta\bs_k .
\end{equation*}

\vskip4pt
\noindent\textbf{Step 4: Update the merit parameter.} We set the merit parameter $\barmu_k \mathrel{\leftarrow} \barmu_{k-1}$ and compute the predicted reduction as
\begin{equation}\label{def:Pred_k}
\text{Pred}_k=\widehat{\psi}_k^{\top}\bd_k + \frac{1}{2} \bd_k^{\top}\bar{W}_k \bd_k+\barmu_k(\|\widehat{\vartheta}_k+\widehat{A}_k \bd_k\|-\|\widehat{\vartheta}_k\|).
\end{equation}
Denoting $R_k = \begin{pmatrix}
I & 0 \\ 0 & S_k^{-1}
\end{pmatrix}$, we then update $\barmu_k \mathrel{\leftarrow} \rho \barmu_k$ until
\begin{equation}\label{eq:pred_threshold}
\text{Pred}_k \leq - \kappa_{fcd} \| \widehat{Q}_k \| \frac{\min\{\Delta_k,\epsilon_s\}}{\|R_k\|} + \frac{1}{2}(\|\barH_k\|+\phi_k)\Delta_k^2.
\end{equation}

\begin{remark}
Since the trust-region subproblem is formulated and solved in terms of $\bd_k$, the predicted reduction is naturally computed using $\bd_k$ directly. For the convergence analysis, however, it is sometimes more convenient to work with $\Delta\bx_k$ and  $\Delta\bs_k$, separately. The predicted reduction can equivalently be written as
\begin{align}\label{def:Pred_k2}
\text{Pred}_k  &=    \widehat{g}_k^{\top}\Delta\bx_k + \frac{1}{2}\Delta\bx_k^{\top}\barH_k\Delta\bx_k -\phi_k\boldsymbol{e}^{\top}S_k^{-1}\Delta\bs_k + \frac{1}{2} \phi_k \Delta\bs_k^{\top}S_k^{-2}\Delta\bs_k \notag\\
& \quad +\barmu_k\left\{\|(\widehat{c}_k + \widehat{G}_k\Delta\bx_k; \widehat{h}_k +\bs_k + \widehat{J}_k\Delta\bx_k+\Delta\bs_k)\| - \|(\widehat{c}_k; \widehat{h}_k+\bs_k)\| \right\}.	
\end{align}	
\end{remark}

\begin{remark}
Similar to interior-point methods in deterministic and stochastic optimization \citep{Byrd1999Interior,Byrd2000Trust,Curtis2010Interior,Curtis2025Interior,Fang2026Trust}, our algorithm design involves an estimated stationarity measure $\widehat{Q}_k$. Our convergence analysis focuses on both $\widehat{Q}_k$ and its deterministic counterpart, 
\begin{equation}\label{def:true_KKT_measure}
Q_k \coloneqq (P_k \psi_k; \vartheta_k) ,
\end{equation}
where $\psi_k = (\nabla f_k; -\phi_k S_k^{-1} \boldsymbol{e})$, $\vartheta_k = (c_k; h_k + \bs_k)$, and $P_k = I - A_k^{\top}[A_kA_k^{\top}]^{-1}A_k$ with $A_k \coloneqq \begin{pmatrix}
G_k & 0 \\
J_k & I
\end{pmatrix}$. 
In fact, $\|Q_k\|$ is closely related to the KKT residual $\|\nabla \L_{\phi_k}\|$ of the barrier problem \eqref{BarrierProblem}. With the Lagrange multipliers defined as in \eqref{def:true_Lag_para}, there exists a constant $\Upsilon_L>0$ such that $\|\nabla\L_{\phi_k}\| \leq \Upsilon_L \| Q_k\|$ for all $k\geq 0$, which is established in Theorem~\ref{theorem_1}.
\end{remark}

\begin{remark}
To handle heavy-tailed noise with only a bounded $p$-th moment (see Assumption~\ref{assump2}), our method adopts two simple yet effective strategies: momentum and normalization.

\noindent \textbf{(1) Momentum}, computed via \eqref{eq:momentum}, effectively smooths the estimates and reduces the $p$-th moment of the stochastic updates by reusing information from past iterations. This design allows us to maintain a fixed sample size (e.g., a single sample) per iteration. In contrast, the algorithm in \cite{Shen2025Sequential} requires the variances of its stochastic estimates to decrease along the iterations (e.g., through growing sample sizes) or with the iteration budget in its non-asymptotic analysis.

\noindent \textbf{(2) Normalization} has been shown to be effective and robust in stabilizing the performance of SGD-based methods when the noise has unbounded variance \citep{Fang2026Why,Liu2025Nonconvex,Cutkosky2021High}, where the step typically takes the form $-\alpha_k \barg_k/\|\barg_k\|$, yielding a step size of order $\mathcal{O}(\alpha_k)$. In SSQP methods, this technique has recently been incorporated for \textit{deterministic equality} constraints \citep{Wang2026TRSSQP}. In this work, we adopt and tailor the idea of normalization to the trust-region interior-point framework with expectation constraints. 

Unlike in SGD, trust-region methods first determine the radius and then compute the step. Since the radius influences both the step direction and magnitude, different radii can lead to entirely different step directions. Therefore, normalization must be applied \textit{before} the step computation, specifically when setting the trust-region radius. Guided by this observation, we define the trust-region radius as in \eqref{eq:tr_radius}. While the trust-region SSQP method developed in \cite{Fang2024Fully} sets $\Delta_k = \eta_k\alpha_k\|\bar{\nabla}\L_k\|$ with $\|\bar{\nabla}\L_k\|$ denoting the estimated KKT residual in \cite{Fang2024Fully}, we normalize it by $\|\bar{\nabla}\L_k\|$, resulting in a radius of order~$\mathcal{O}(\alpha_k)$ (cf.~\eqref{eq:tr_radius}). This design aligns with the standard normalization practice in SGD.
\end{remark}

\begin{remark}\label{remark: projection}
Before constructing the SSQP subproblem \eqref{def:SQPsubproblem_1} and computing the search step, we project the momentum estimates onto bounded balls (cf. \eqref{eq:proj_momentum}). This projection technique is also adopted in \cite{Lu2026Variance} for a penalty method. We stress that its purpose here is not to handle heavy-tailed noise, which is addressed by momentum and normalization. Instead, the projection is introduced to keep the estimates bounded, which yields a deterministic upper bound on the merit parameter (cf. Lemma~\ref{lemma: mu_stabilize}).

Such a bound on the merit parameter is a standard requirement for the convergence analysis of both deterministic and stochastic SQP methods \citep{Byrd1987Trust,Byrd2000Trust,Fang2024Fully,Fang2024Trust,Fang2026Trust,Berahas2021Sequential,Berahas2024Stochastic}. In the existing SSQP literature, this bound is typically obtained by assuming bounded stochastic noise. However, that assumption would exclude the infinite-variance regime considered in this paper, since bounded noise necessarily has bounded variance. To reconcile the need for a deterministic merit-parameter bound with our heavy-tailed noise assumptions, we introduce the projection step.

\end{remark}

\vskip-0.3cm
We conclude this section by formalizing the randomness in the algorithm. Let $\F_{-1}=\sigma(\bx_0,\bs_0)$ and, for each $k\ge0$, let $\F_{k}$ be the $\sigma$-algebra generated by $\F_{-1}$, the samples $\{\xi^g_j, \xi^c_j , \xi^h_j, \xi^G_j, \xi^J_j\}_{j=0}^{k}$, and any additional randomness used to construct $\{\barH_j\}_{j=0}^{k}$. Then $\F_{-1}\subseteq\F_0\subseteq\F_1\subseteq\ldots$ is a filtration with $\F_{k-1}$ containing all randomness generated prior to iteration $k$. We have for all $k\ge0$, $\sigma(\bx_k,\bs_k)\subseteq \F_{k-1}$ and \mbox{$\sigma(\eta_{k}, \alpha_k,\Delta\bx_k,\Delta\bs_k,\barmu_k)\subseteq\F_{k}$}.
The randomness of $\delta_k$ depends on the Hessian approximation $\barH_k$. Specifically, if $\sigma(\barH_k)\subseteq \F_{k-1}$, then  $\sigma(\delta_k)\subseteq \F_{k-1}$, while if $\sigma(\barH_k)\subseteq \F_{k}$, then  $\sigma(\delta_k)\subseteq \F_{k}$.

\section{Convergence Analysis} \label{sec:4}

We study both asymptotic and non-asymptotic convergence guarantees of the proposed algorithm. In the analysis, we adopt an $\ell_2$ merit function to balance the reduction in the objective function and the constraint violation, where the log-barrier term is also~included:\vskip-0.3cm
\begin{equation}\label{merit_func}
\L_{\barmu, \phi}(\bx,\bs) = f(\bx) - \phi \sum_{i=1}^n\ln(\bs^{(i)}) + \barmu \|(c(\bx); h(\bx)+\bs)\|.
\end{equation}\vskip-0.2cm
\noindent At the $k$-th iteration, the reduction achieved by $(\Delta\bx_k,\Delta\bs_k)$ is defined as\vspace{-0.3cm}
\begin{multline}\label{def:Ared_k}
\L_{\barmu_k,\phi_k}^{k+1}-\L_{\barmu_k,\phi_k}^k  = f_{k+1} - f_k- \phi_k\sum_{i=1}^n \left\{\ln(\bs_{k+1}^{(i)})-\ln(\bs_k^{(i)})\right\} \\ +\barmu_k(\|(c_{k+1} ; h_{k+1}+\bs_{k+1})\|-\|(c_k ; h_k+\bs_k)\|),
\end{multline}\vskip-0.3cm
\noindent where $\L_{\barmu,\phi}^{k}\coloneqq\L_{\barmu,\phi}(\bx_k,\bs_k)$ and $\barmu_k$ is the merit parameter after being updated in the $k$-th iteration. As our algorithm is objective-value-free, the reduction \eqref{def:Ared_k} is only defined for analysis and never computed in implementation. 

Next, we state the assumptions.

\begin{assumption}\label{assump1}
There exists an open convex set $\Omega$ such that the generated iterates satisfy $\bx_k\in \Omega$, $\forall k\geq 0$. Over the set $\Omega$, the following hold:
\begin{enumerate}[label=(\arabic*),topsep=0pt]
\setlength\itemsep{0.0em}
\item The objective function $f(\bx)$ is continuously differentiable and bounded below by~$f_{\inf}$. Its gradient $\nabla f(\bx)$ is Lipschitz continuous on $\Omega$ with constant $L_{\nabla f}$, so that the Lipschitz constant $L_{\nabla f,k}$ at $\bx_k$ satisfies $L_{\nabla f,k} \leq L_{\nabla f}$, $\forall k\geq 0$. 
\item The constraints $c(\bx),h(\bx)$ are continuously differentiable, and their respective Jacobians $G(\bx),J(\bx)$ are Lipschitz continuous on $\Omega$ with constants $L_G,L_J$, respectively, so that the Lipschitz constants $L_{G,k},L_{J,k}$ at $\bx_k$ satisfy $L_{G,k} \leq L_G, L_{J,k} \leq L_J$, $\forall k\geq 0$. 
\item The projection radii $\kappa_{\nabla f}$, $\kappa_c$, $\kappa_h$, $\kappa_G$, $\kappa_J>0$ in \eqref{eq:proj_momentum} satisfy $\|\nabla f_k\| \leq \kappa_{\nabla f}$, $\|c_k\| \leq \kappa_{c}$, $\|h_k\| \leq \kappa_{h}$, $\|G_k\| \leq \kappa_G$, $\|J_k\|\leq \kappa_J$ for all $k \geq 0$.
\item There exist $\kappa_{1,A}, \kappa_H, \kappa_S>0$ such that $\kappa_{1,A}\cdot I \preceq A_kA_k^{\top}$, $\kappa_{1,A}\cdot I \preceq \widehat{A}_k\widehat{A}_k^{\top}$, $\|\barH_k\| \leq \kappa_H $, and $\|S_k\|\leq \kappa_S$ for all $k\geq 0$. 
\item There exists $\tau^{\max}>0$ such that $\phi_k/\bs_k^{\min} \leq \tau^{\max}$, $\forall k\geq 0$. 
\end{enumerate}
\end{assumption}

Assumption~\ref{assump1} is standard in both the deterministic and stochastic SQP literature \citep{Byrd1987Trust, Powell1990trust, ElAlem1991Global, Conn2000Trust, Byrd1999Interior,Byrd2000Trust, Berahas2021Sequential, Curtis2024Stochastic, Fang2024Fully,Fang2024Trust,Fang2026Trust,Fang2026High}. The lower bound condition on the constraint Jacobians $A_kA_k^{\top}$ and $\widehat{A}_k\widehat{A}_k^{\top}$ is also adopted in \cite{Shen2025Sequential} and is crucial for ensuring the well-posedness of the SQP subproblem \eqref{def:SQPsubproblem2}. In addition, condition (3), together with the projection in \eqref{eq:proj_momentum}, implies $A_kA_k^{\top} \preceq \kappa_{2,A}\cdot I $ and $\widehat{A}_k\widehat{A}_k^{\top} \preceq \kappa_{2,A}\cdot I $ with $\kappa_{2,A} = \kappa_G^2+\kappa_J^2+1$. Condition (4) implies that $\|\widehat{A}_k^{\top}[\widehat{A}_k\widehat{A}_k^{\top}]^{-1}\|\leq 1/\sqrt{\kappa_{1,A}}$, $G_k$ has full row rank with $\|G_k^{\top}[G_kG_k^{\top}]^{-1}\| \leq 1 /\sqrt{\kappa_{1,A}}$,
and $\|\bs_k\|\leq \sqrt{n} \cdot \kappa_{S} \eqqcolon \Upsilon_s$. 
Furthermore, since the true Lagrange multiplier associated with the inequality constraints is $\btau_k = \phi_k S_k^{-1}\boldsymbol{e}$ (cf. \eqref{def:true_Lag_para}), the condition (5) that imposes an upper bound on $\phi_k/\bs_k^{\min}$ is equivalent to assuming a uniform upper bound $\tau^{\max}$ on $\btau_k$. By the definition of $\blambda_k$ in \eqref{def:true_Lag_para}, we also know that the Lagrange multiplier $\blambda_k$ associated with the nonlinear equality constraint is uniformly bounded. The assumption of uniformly bounded Lagrange multipliers is widely imposed in the analysis of constrained optimization problems \citep{Gauvin1977Necessary,Byrd2000Trust,Waechter2005Implementation}.

For all $k \geq 0$, we define the conditional expectation $\mE_k[\cdot] = \mE[\cdot \mid \mathcal{F}_{k-1}]$ and further impose the following assumptions on the stochastic estimates of the gradient, constraint values, and constraint Jacobians.

\begin{assumption}\label{assump2}
There exist constants $\sigma_g,\sigma_c,\sigma_h,\sigma_G,\sigma_J \geq 0$ such that the stochastic estimates $\barg_k$, $\bar{c}_k$, $\bar{h}_k$, $\bar{G}_k$, and $\bar{J}_k$ satisfy
\begin{equation*}
\mE_k[\barg_k] = \nabla f_k, \quad \mE_k[\bar{c}_k] = c_k, \quad \mE_k[\bar{h}_k] = h_k, \quad \mE_k[\bar{G}_k] = G_k, \quad \mE_k[\bar{J}_k] = J_k,	
\end{equation*}
and have bounded $p$-th moments for some $p\in(1,2]$:
\begin{align*}
& \mE_k[\|\barg_k-\nabla f_k\|^p] \le \sigma_g^p, \qquad \mE_k[\|\bar{c}_k-c_k\|^p] \le \sigma_c^p, \qquad \mE_k[\|\bar{h}_k-h_k\|^p] \le \sigma_h^p, \\
& \mE_k[\|\bar{G}_k-G_k\|_F^p] \le \sigma_G^p, \qquad \mE_k[\|\bar{J}_k-J_k\|_F^p] \le \sigma_J^p.	
\end{align*}	
\end{assumption}

Assumption~\ref{assump2} is standard in SGD-based methods under heavy-tailed noise \citep[see, for example,][]{Zhang2020Why,Cutkosky2021High,Fang2026Why}. Here, we further extend the heavy-tailed assumption to the estimates of constraint values and Jacobians. A similar bounded-variance assumption ($p=2$) is also adopted in \cite{Shen2025Sequential} for SSQP methods with expectation equality constraints.

With the $\ell_2$ merit function and assumptions outlined above, we are ready for the algorithm analysis. We first present fundamental lemmas.

\subsection{Fundamental lemmas}\label{subsec:4.1}

In the first lemma, we investigate the difference between the actual merit function reduction $\L_{\barmu_{k},\phi_k}^{k+1}-\L_{\barmu_{k},\phi_k}^{k}$ defined in \eqref{def:Ared_k} and the predicted reduction $\text{Pred}_k$ in \eqref{def:Pred_k}.

\begin{lemma}\label{lemma:diff_ared_pred_wo_corr_step1}
Under Assumption~\ref{assump1}, for all $k \geq 0$, we have
\begin{align*}
\L_{\barmu_k,\phi_k}^{k+1}-\L_{\barmu_k,\phi_k}^{k}-\text{Pred}_k &
 \leq \|\nabla f_k-\widehat{g}_k\| \Delta_k + 2 \barmu_{k}\bargamma_k \| c_k - \widehat{c}_k \| + 2\barmu_{k}\bargamma_k \| h_k - \widehat{h}_k \| \\
& \quad +  \barmu_{k} \|G_k - \widehat{G}_k\| \Delta_k + \barmu_{k}\|J_k - \widehat{J}_k\| \Delta_k +\frac{1}{2}\bar{\delta}_k \Delta_k^2 ,
\end{align*}
where $\bar{\delta}_k = L_{\nabla f , k}+\|\barH_k\| + \barmu_{k}(L_{G,k}+L_{J,k}) + \phi_k\left(\frac{2}{1-\epsilon_s}+ 1 \right)$.
\end{lemma}

\begin{proof}
See Appendix~\ref{proof_lemma:diff_ared_pred_wo_corr_step1}.
\end{proof}

Next, we use the upper bound of $\text{Pred}_k$ in \eqref{eq:pred_threshold} and connect the actual merit function reduction $\L_{\barmu_{k},\phi_k}^{k+1}-\L_{\barmu_{k},\phi_k}^{k}$ with the deterministic stationarity measure $\|Q_k\|$.

\begin{lemma}\label{lemma:diff_ared_pred_wo_corr_step2}
Under Assumption~\ref{assump1}, for all $k \geq 0$, we have
\begin{align*}
\L_{\barmu_k,\phi_k}^{k+1}-\L_{\barmu_k,\phi_k}^{k} & \leq - \kappa_{fcd} \| Q_k \| \frac{\min\{\Delta_k,\epsilon_s\}}{\|R_k\|} + \| Q_k -\widehat{Q}_k \| \frac{ \Delta_k }{\|R_k\|}  + \|\nabla f_k-\widehat{g}_k\| \Delta_k \notag \\
& \quad + 2 \barmu_{k}\bargamma_k \| c_k - \widehat{c}_k \| + 2\barmu_{k}\bargamma_k \| h_k - \widehat{h}_k \|  +  \barmu_{k} \|G_k - \widehat{G}_k\| \Delta_k + \barmu_{k}\|J_k - \widehat{J}_k\| \Delta_k  +\frac{1}{2}\tilde{\delta}_k \Delta_k^2 ,
\end{align*}
where $\tilde{\delta}_k = L_{\nabla f , k }+ 2 \|\barH_k\| + \barmu_{k}(L_{G,k} + L_{J,k}) + \phi_k\left(\frac{2}{1-\epsilon_s} + 2 \right) $.
\end{lemma}

\begin{proof}
See Appendix~\ref{proof_lemma:diff_ared_pred_wo_corr_step2}.
\end{proof}

In the next lemma, we investigate the error term $\| Q_k -\widehat{Q}_k\|$ and demonstrate that~it is upper bounded by the estimation errors of $\nabla f_k$, $c_k$, $h_k$, $G_k$, and $J_k$.

\begin{lemma} \label{lemma:P_k-hatP_k}
Under Assumption~\ref{assump1}, for all $k\geq 0$, we have
\begin{equation*}
\| Q_k -\widehat{Q}_k \|  \leq \frac{\kappa_{\nabla f} + \tau^{\max}  \sqrt{n}}{\sqrt{\kappa_{1,A}}} (\|G_k - \widehat{G}_k\| + \|J_k - \widehat{J}_k\|)   + \|\nabla f_k - \widehat{g}_k\| + \|c_k -\widehat{c}_k\| + \| h_k - \widehat{h}_k\|.
\end{equation*}
\end{lemma}

\begin{proof}
By the definition of $Q_k$ and $\widehat{Q}_k$ in \eqref{def:true_KKT_measure} and \eqref{def:Qk}, we have 
\begin{align*}
\| Q_k -\widehat{Q}_k \| & \leq \|P_k\psi_k - \widehat{P}_k\widehat{\psi}_k \| + \|\vartheta_k - \widehat{\vartheta}_k \|  = \| P_k\psi_k - \widehat{P}_k \psi_k + \widehat{P}_k \psi_k - \widehat{P}_k\widehat{\psi}_k \| + \|\vartheta_k - \widehat{\vartheta}_k \| \\
& \leq \|P_k - \widehat{P}_k \| \|\psi_k \| + \|\widehat{P}_k\| \|\psi_k - \widehat{\psi}_k\| + \|c_k -\widehat{c}_k\| + \| h_k - \widehat{h}_k\|.
\end{align*}
Since $\|\widehat{P}_k\| \leq 1$, $\|\psi_k \| \leq \|\nabla f_k\| + \phi_k\|S_k^{-1}\boldsymbol{e}\| \leq \kappa_{\nabla f} + \tau^{\max} \sqrt{n}$ (by Assumption~\ref{assump1}), and $\|\psi_k - \widehat{\psi}_k\| = \|\nabla f_k - \widehat{g}_k\|$, we have
\begin{equation}\label{eq:lemma2eq1}
\| Q_k -\widehat{Q}_k \|  \leq \|P_k - \widehat{P}_k \| (\kappa_{\nabla f} + \tau^{\max}  \sqrt{n}) + \|\nabla f_k - \widehat{g}_k\| + \|c_k -\widehat{c}_k\| + \| h_k - \widehat{h}_k\|.
\end{equation}
Since $ P_k = I - A_k^{\top}[A_kA_k^{\top}]^{-1}A_k$ and $\widehat{P}_k = I - \widehat{A}_k^{\top}[\widehat{A}_k\widehat{A}_k^{\top}]^{-1}\widehat{A}_k$, we have $\|P_k - \widehat{P}_k\| = \| A_k^{\top}[A_kA_k^{\top}]^{-1}A_k - \widehat{A}_k^{\top}[\widehat{A}_k\widehat{A}_k^{\top}]^{-1}\widehat{A}_k\|$.
By Assumption~\ref{assump1}, we know both $A_k$ and $\widehat{A}_k$ have full row rank. Applying the Wedin $\sin\Theta$ theorem in \citet[Section 3]{Wedin1972Perturbation} and \citet[Theorem I.5.5]{Stewart1990Matrix}, we have
\begin{align}\label{eq:lemma2eq2}
\|P_k - \widehat{P}_k\| & = \| A_k^{\top}[A_kA_k^{\top}]^{-1}A_k - \widehat{A}_k^{\top}[\widehat{A}_k\widehat{A}_k^{\top}]^{-1}\widehat{A}_k\| \notag \\
& \leq \sin \theta \left( \text{im}(A_k^{\top}), \text{im}(\widehat{A}_k^{\top}) \right) \leq \frac{\| A_k - \widehat{A}_k \|}{\sqrt{\kappa_{1,A}}}  \leq \frac{1}{\sqrt{\kappa_{1,A}}}(\|G_k - \widehat{G}_k\| + \|J_k - \widehat{J}_k\|).
\end{align}
Here, $\sin \theta(\cdot,\cdot)$ denotes the sine of the largest principal angle between two subspaces. We complete the proof by combining \eqref{eq:lemma2eq1} with \eqref{eq:lemma2eq2}.		
\end{proof}

Combining the above two lemmas directly leads to the following result, which upper bounds the reduction in the merit function $\L_{\barmu_k,\phi_k}^{k+1}-\L_{\barmu_k,\phi_k}^{k}$ by a term proportional~to~$\|Q_k\|$, along with additional error terms.

\begin{lemma}\label{lemma:combination}
Under Assumption~\ref{assump1}, for all $k \geq 0$, we have
\begin{align*}
\L_{\barmu_k,\phi_k}^{k+1}-\L_{\barmu_k,\phi_k}^{k} 
& \leq -  \kappa_{fcd} \| Q_k \| \frac{\min\{\Delta_k,\epsilon_s\}}{\|R_k\| }  +  \left(\Delta_k + \frac{\Delta_k}{\|R_k\|}\right) \|\nabla f_k - \widehat{g}_k\| \\
& \quad +  \left(\barmu_{k} \Delta_k + \frac{\kappa_{\nabla f} + \tau^{\max}\sqrt{n}}{\sqrt{\kappa_{1,A}}}\frac{\Delta_k}{\|R_k\|}\right) \left\{ \|G_k - \widehat{G}_k\| + \|J_k - \widehat{J}_k\| \right\}   \notag \\
& \quad + \left( 2 \barmu_{k}\bargamma_k + \frac{\Delta_k}{\|R_k\|} \right) \left\{ \| c_k - \widehat{c}_k \| + \| h_k - \widehat{h}_k \|\right\} +\frac{1}{2}\tilde{\delta}_k \Delta_k^2 .
\end{align*}		
\end{lemma}

Next, we investigate the control parameters in \eqref{def:control_para}. We show that the parameter $\eta_k$ has a lower bound and an upper bound, while $\delta_k$ and $\tilde{\delta}_k$ (cf. Lemma~\ref{lemma:diff_ared_pred_wo_corr_step2}) have upper~bounds.

\begin{lemma}\label{lemma:eta_and_delta}
Under Assumption~\ref{assump1},  \\
(a) there exist constants $\eta_{\min}, \eta_{\max}>0$ such that $\eta_{\min}  \leq \eta_{k} \leq \eta_{\max}$, $\forall k\geq 0$; \\
(b) there exist constants $\delta_{\max,1}, \delta_{\max,2}>0$ such that
$\delta_k \leq \tilde{\delta}_k \leq  \delta_{\max,1}+\delta_{\max,2}\cdot\barmu_{k}$,~$\forall k\geq 0$.
\end{lemma}	

\begin{proof}
(a) By Assumption~\ref{assump1} and the formula of $\bv_k$ (cf. \eqref{eq:Sto_compute_v_k}), we have
\begin{align*}
\eta_{k} &  = \zeta\cdot \frac{\|\bv_k\|}{ \|\widehat{\vartheta}_k\| } = \zeta \cdot \frac{\|\widehat{A}_k^{\top}[\widehat{A}_k\widehat{A}_k^{\top}]^{-1}\widehat{\vartheta}_k\|}{\|\widehat{\vartheta}_k\|} \leq \zeta \cdot \frac{\|\widehat{A}_k^{\top}[\widehat{A}_k\widehat{A}_k^{\top}]^{-1}\| \|\widehat{\vartheta}_k\|}{\|\widehat{\vartheta}_k\|} = \zeta \cdot \|\widehat{A}_k^{\top}[\widehat{A}_k\widehat{A}_k^{\top}]^{-1}\| \leq \frac{\zeta}{\sqrt{\kappa_{1,A}}} \eqqcolon \eta_{\max}.
\end{align*}
On the other hand, noting that $\widehat{\vartheta}_k = -\widehat{A}_k\bv_k $, we have
\begin{align*}
\eta_{k} &  = \zeta\cdot \frac{\|\bv_k\|}{ \|\widehat{\vartheta}_k\| } =  \zeta\cdot \frac{\|\bv_k\|}{ \|\widehat{A}_k\bv_k\| } \geq  \zeta\cdot \frac{\|\bv_k\|}{ \| \widehat{A}_k \| \| \bv_k \| } \geq \frac{\zeta}{\sqrt{\kappa_{2,A}}} \eqqcolon \eta_{\min},
\end{align*}
where the last inequality follows from $\|\widehat{A}_k\|\leq\sqrt{\kappa_{2,A}}$ (see the discussion following Assumption~\ref{assump1}).

(b) By Assumption~\ref{assump1} and the fact that $\barmu_{k-1}\leq \barmu_k$ and $\phi_k\leq\phi_0$, we know
\begin{align*}
\delta_k \leq \tilde{\delta}_k & = L_{\nabla f , k }+ 2 \|\barH_k\| + \barmu_{k}(L_{G,k} + L_{J,k}) + \phi_k\left(\frac{2}{1-\epsilon_s} + 2 \right) \\
& \leq L_{\nabla f }+ 2 \kappa_H + \phi_0\left(\frac{2}{1-\epsilon_s} + 2 \right) + \barmu_{k} (L_{G} + L_{J}) \eqqcolon \delta_{\max,1}+\delta_{\max,2}\cdot\barmu_{k}.
\end{align*}
We complete the proof.		
\end{proof}

In the next lemma, we investigate the behavior of the merit parameter $\barmu_k$ and demonstrate that it is upper bounded deterministically by a constant $\hatmu$.

\begin{lemma}\label{lemma: mu_stabilize}
Under Assumption~\ref{assump1}, at any iteration $k\geq 0$, condition \eqref{eq:pred_threshold} is satisfied after finitely many updates of $\barmu_k$. Furthermore, there exists a deterministic constant $\hat{\mu}>0$ such that $\barmu_k \leq \hatmu$ for all $k \geq 0$.
\end{lemma}

\begin{proof}
See Appendix~\ref{proof_mu_stabilize}.
\end{proof}

It is standard and essentially unavoidable in the convergence analysis of SSQP methods to require the existence of $\hatmu$. In asymptotic analysis, it is conventional to assume that the merit parameter stabilizes at a finite value that is deterministically upper bounded after a finite number of iterations \citep{Fang2024Fully,Fang2024Trust,Fang2026Trust,Berahas2021Sequential,Berahas2024Stochastic,Na2022adaptive,Na2023Inequality}. In non-asymptotic settings, a uniform upper bound on the merit parameter is likewise standard \citep{Fang2026High,Berahas2025Sequential,Shen2025Sequential}. In both regimes, stabilization follows from the existence of $\hat{\mu}$ and the update rule for the merit parameter.

In addition, combining Lemmas~\ref{lemma:eta_and_delta} and \ref{lemma: mu_stabilize} leads to the uniform upper bound
\begin{equation}\label{eq:delta_max}
\delta_k\leq \tilde{\delta}_k\leq \delta_{\max,1} + \delta_{\max,2}\hat{\mu} \eqqcolon \delta_{\max},
\end{equation}
which is an extension of Lemma~\ref{lemma:eta_and_delta}(b).

To proceed with the convergence analysis, we introduce the rescaled $\ell_2$ merit function associated with \eqref{merit_func}:
\begin{align}\label{def:rescaled_merit_func}
\Phi_{\barmu,\phi}(\bx,\bs) & \coloneqq \frac{f(\bx)-f_{\inf}}{\barmu} - \frac{\phi}{\barmu} \sum_{i=1}^n \ln\left(\frac{\bs^{(i)}}{\Upsilon_s}\right) + \|(c(\bx);h(\bx)+\bs)\|,	
\end{align}
where we recall from the discussion following Assumption~\ref{assump1} that $\Upsilon_s = \sqrt{n}\kappa_{S}$. A key feature of this rescaled merit function is that it is nonincreasing with respect to the merit parameter $\barmu$, and nondecreasing with respect to the barrier parameter $\phi$. This property is formalized in the following lemma.

\begin{lemma}\label{lemma:monotone_decreasing}
Under Assumption~\ref{assump1}, for all $k \geq 0$, we have
\begin{equation*}
\Phi_{\barmu_{k+1},\phi_{k+1}}(\bx_{k+1},\bs_{k+1}) \leq \Phi_{\barmu_k,\phi_k}(\bx_{k+1},\bs_{k+1}),
\end{equation*}
where $\phi_k$ and $\phi_{k+1}$ denote the barrier parameters at iterations $k$ and $k+1$, respectively, and $\barmu_k$ and $\barmu_{k+1}$ denote the merit parameters after being updated at iterations $k$ and $k+1$, respectively.	
\end{lemma}

\begin{proof}
By the definition of $\Phi_{\barmu,\phi}(\bx,\bs)$, we have
\begin{align*}
\Phi_{\barmu_{k+1},\phi_{k+1}}&(\bx_{k+1},\bs_{k+1}) - \Phi_{\barmu_k,\phi_k}(\bx_{k+1},\bs_{k+1}) \\
& = \left[\frac{f_{k+1} - f_{\inf}}{\barmu_{k+1}}  - \frac{\phi_{k+1}}{\barmu_{k+1}}\sum_{i=1}^n \ln\left(\frac{\bs_{k+1}^{(i)}}{\Upsilon_s}\right) +  \|(c_{k+1}; h_{k+1} + \bs_{k+1})\|\right] \\
& \quad - \left[\frac{f_{k+1} - f_{\inf}}{\barmu_{k}} - \frac{\phi_{k}}{\barmu_{k}}\sum_{i=1}^n \ln\left(\frac{\bs_{k+1}^{(i)}}{\Upsilon_s}\right) +  \|(c_{k+1}; h_{k+1} + \bs_{k+1})\|\right] \\
& = \left[\frac{1}{\barmu_{k+1}} - \frac{1}{\barmu_{k}} \right](f_{k+1} - f_{\inf}) + \left[\frac{\phi_{k}}{\barmu_{k}}- \frac{\phi_{k+1}}{\barmu_{k+1}} \right]\sum_{i=1}^n \ln\left(\frac{\bs_{k+1}^{(i)}}{\Upsilon_s}\right) .
\end{align*}  
By Assumption~\ref{assump1}, $f_{k+1} - f_{\inf} \geq 0$,  and $\sum_{i=1}^n \ln(\bs_{k+1}^{(i)}/\Upsilon_s)\leq 0$. Since the algorithm design implies $\barmu_{k+1}\geq \barmu_k$ and $\phi_{k+1}\leq \phi_k$, we have $\frac{1}{\barmu_{k+1}} - \frac{1}{\barmu_{k}}\leq 0$, and $\frac{\phi_{k}}{\barmu_{k}}- \frac{\phi_{k+1}}{\barmu_{k+1}} \geq 0$. Therefore, we have $\Phi_{\barmu_{k+1},\phi_{k+1}}(\bx_{k+1},\bs_{k+1}) - \Phi_{\barmu_k,\phi_k}(\bx_{k+1},\bs_{k+1})\leq 0$.		
\end{proof}

For notational convenience, we write $\Phi_{\barmu,\phi}^{k} \coloneqq \Phi_{\barmu,\phi}(\bx_{k},\bs_{k})$ for $k\geq 0$ throughout the subsequent analysis. For instance, $\Phi_{\barmu_k,\phi_k}^{k+1} = \Phi_{\barmu_k,\phi_k}(\bx_{k+1},\bs_{k+1})$. The following lemma integrates the results in Lemmas~\ref{lemma:combination}--\ref{lemma: mu_stabilize} to show that the quantity $\phi_k\beta_k\|Q_k\|$ can be bounded above by the decrease in the rescaled merit function $\Phi_{\barmu_k,\phi_k}^{k}-\Phi_{\barmu_k,\phi_k}^{k+1}$, up to multiplicative constants and additional error terms.

\begin{lemma}\label{lemma:4.10}
Under Assumption~\ref{assump1}, for all $k\geq 0$, we have
\begin{align}\label{lemma:4.9_conclusion}
\phi_k \beta_k \| Q_k \|  &  \leq \Upsilon_1 (\Phi_{\barmu_{k},\phi_k}^{k} - \Phi_{\barmu_{k},\phi_k}^{k+1} ) +  \Upsilon_2 \beta_k \|\nabla f_k - \widehat{g}_k\|  + \Upsilon_3 \{ \beta_k \| c_k - \widehat{c}_k \| + \beta_k \| h_k - \widehat{h}_k \|\} \notag \\
& \quad +  \Upsilon_4 \{ \beta_k \|G_k - \widehat{G}_k\| + \beta_k \|J_k - \widehat{J}_k\|\} + \Upsilon_5 \beta_k^2 ,
\end{align}
where $\Upsilon_1 =  (1+\kappa_S)\tau^{\max} \hatmu/ (\kappa_{fcd} \min\{\frac{\eta_{\min} }{\eta_{\max}\sqrt{\delta_{\max}} + \zeta },  \frac{\epsilon_s}{\beta_{\max}}\}), \Upsilon_2 = \Upsilon_1 (1 + \kappa_S ) \frac{\eta_{\max} }{\zeta \barmu_{-1}} , 
\Upsilon_3 = \Upsilon_1 ( 2 \tilde{\zeta} + \frac{\kappa_S}{\barmu_{-1}} ) \frac{\eta_{\max} }{ \zeta },\\ 
\Upsilon_4 = \Upsilon_1 (1 + \frac{\kappa_{\nabla f} + \tau^{\max}\sqrt{n}}{\barmu_{-1} \sqrt{\kappa_{1,A}}}\kappa_S ) \frac{\eta_{\max} }{ \zeta}, \Upsilon_5 = \frac{\Upsilon_1 }{ 2\barmu_{-1}}$.
\end{lemma}

\begin{proof}
See Appendix~\ref{proof_lemma:4.10}.
\end{proof}

In the next lemma, we study the weighted sum of $ \mE[ \|Q_k\| ]$ with weights $\phi_k\beta_k$. 

\begin{lemma}\label{lemma:4.11}
Under Assumption~\ref{assump1}, for any $T\geq 1$, we have
\begin{align*}
\sum_{k=0}^{T-1} \phi_k \beta_k \mE[ \| Q_k \|] 
& \leq \Upsilon_1 \Upsilon_0   +  \Upsilon_2   \sum_{k=0}^{T-1} \beta_k \mE[\|\nabla f_k - \widehat{g}_k\|]  + \Upsilon_3 \left\{ \sum_{k=0}^{T-1} \beta_k \mE[\| c_k - \widehat{c}_k \|] +   \sum_{k=0}^{T-1} \beta_k \mE[\| h_k - \widehat{h}_k \|] \right\} \notag \\
& \quad +  \Upsilon_4 \left\{   \sum_{k=0}^{T-1}\beta_k \mE[\|G_k - \widehat{G}_k\|] +  \sum_{k=0}^{T-1} \beta_k \mE[\|J_k - \widehat{J}_k\|] \right\}  + \Upsilon_5 \sum_{k=0}^{T-1} \beta_k^2,	
\end{align*}
where $\Upsilon_0 = \frac{f(\bx_{0}) - f_{\inf}}{\barmu_{-1}} - \frac{\phi_{0}}{\barmu_{-1}}\sum_{i=1}^n \ln\left(\frac{\bs_{0}^{(i)}}{\Upsilon_s}\right) +  \|(c(\bx_{0}); h(\bx_{0}) + \bs_{0})\| $.	
\end{lemma}

\begin{proof}
Taking expectations in \eqref{lemma:4.9_conclusion} and summing over $0 \leq k \leq T-1$ for any $T\geq 1$,~we~have
\begin{align}\label{eq:lemma9eq4}
\sum_{k=0}^{T-1} \phi_k \beta_k  \mE[\| Q_k \|] 
& \leq \Upsilon_1 \sum_{k=0}^{T-1} \left(\mE[ \Phi_{\barmu_{k},\phi_k}^{k}] - \mE[ \Phi_{\barmu_{k},\phi_k}^{k+1} ] \right) +  \Upsilon_2 \sum_{k=0}^{T-1} \beta_k \mE[ \|\nabla f_k - \widehat{g}_k\| ] \notag \\
& \quad + \Upsilon_3 \left\{ \sum_{k=0}^{T-1} \beta_k \mE[ \| c_k - \widehat{c}_k \| ] + \sum_{k=0}^{T-1}\beta_k  \mE[ \| h_k - \widehat{h}_k \|] \right\} \notag \\
& \quad +  \Upsilon_4 \left\{ \sum_{k=0}^{T-1} \beta_k \mE[ \|G_k - \widehat{G}_k\|]  + \sum_{k=0}^{T-1}\beta_k \mE[ \|J_k - \widehat{J}_k\| ] \right\}  + \Upsilon_5 \sum_{k=0}^{T-1} \beta_k^2.	
\end{align}
Now we investigate the term $\sum_{k=0}^{T-1} (\mE[ \Phi_{\barmu_{k},\phi_k}^{k}] - \mE[ \Phi_{\barmu_{k},\phi_k}^{k+1} ] )$. For any finite $T\geq 1$, by the nonincreasing property in Lemma~\ref{lemma:monotone_decreasing}, we have
\begin{equation*}
\sum_{k=0}^{T-1} \left(\mE[ \Phi_{\barmu_{k},\phi_k}^{k}] - \mE[ \Phi_{\barmu_{k},\phi_k}^{k+1} ] \right) \leq \mE[ \Phi_{\barmu_{0},\phi_0}^{0}] - \mE[ \Phi_{\barmu_{T-1},\phi_{T-1}}^{T} ] .
\end{equation*}
Noting that by Assumption~\ref{assump1},
\begin{equation*}
\mathbb{E}[\Phi_{\barmu_{T-1},\phi_{T-1}}^{T} ] = \mathbb{E}\left[\frac{f(\bx_{T}) - f_{\inf}}{\barmu_{T-1}} - \frac{\phi_{T-1}}{\barmu_{T-1}}\sum_{i=1}^n \ln\left(\frac{\bs_{T}^{(i)}}{\Upsilon_s}\right) +  \|(c(\bx_{T}); h(\bx_{T}) + \bs_{T})\| \right] \geq 0,
\end{equation*} 
we have $\mE [\Phi_{\barmu_{0},\phi_0}^{0}   ] - \mE[ \Phi_{\barmu_{T-1},\phi_{T-1}}^{T}   ] \leq \mE [\Phi_{\barmu_{0},\phi_0}^{0}]$. Furthermore, since $\barmu_{-1}\leq \barmu_{0}$, we have
\begin{align*}
\mathbb{E}[\Phi_{\barmu_{0},\phi_{0}}^0  ] & = \mathbb{E}\left[\frac{f(\bx_{0}) - f_{\inf}}{\barmu_{0}} - \frac{\phi_{0}}{\barmu_{0}}\sum_{i=1}^n \ln\left(\frac{\bs_{0}^{(i)}}{\Upsilon_s}\right) +  \|(c(\bx_{0}); h(\bx_{0}) + \bs_{0})\|   \right]  \\
& \leq \frac{f(\bx_{0}) - f_{\inf}}{\barmu_{-1}} - \frac{\phi_{0}}{\barmu_{-1}}\sum_{i=1}^n \ln\left(\frac{\bs_{0}^{(i)}}{\Upsilon_s}\right) +  \|(c(\bx_{0}); h(\bx_{0}) + \bs_{0})\| \eqqcolon \Upsilon_0.	
\end{align*}
Thus, $\mE [\Phi_{\barmu_{0},\phi_0}^{0}   ] - \mE[ \Phi_{\barmu_{T-1},\phi_{T-1}}^{T}   ] \leq \Upsilon_0$. Combining this result with \eqref{eq:lemma9eq4}, we complete the proof.	
\end{proof}

Next, we investigate the expectation of the errors of the momentum estimates. To this end, we employ the vector- and matrix-valued Burkholder-type inequalities stated in Lemmas~\ref{append_B:lemma2} and \ref{append_B:lemma3}, respectively.

\begin{lemma}\label{lemma:4.12}
Under Assumptions~\ref{assump1} and \ref{assump2}, for all $k \geq 0$, we have
\begin{align*}
\mE [ \|\nabla f_k-\widehat{g}_k \| ] & \leq  \Pi_{1:k} \sigma_g  + \sqrt{L_{\nabla f}}\sum_{t=1}^k \Pi_{t:k} \beta_{t-1} + 2^{\frac{2}{p}-1} \sigma_g \Big( \sum_{t=1}^k \theta_t^p  \Pi_{t+1:k}^p\Big)^{1/p}, \\
\mE[\|c_k-\widehat{c}_k\|   ] & \leq \Pi_{1:k} \sigma_c  + \Upsilon_6 \sum_{t=1}^k \Pi_{t:k} \beta_{t-1}   + 2^{\frac{2}{p}-1} \sigma_c \Big( \sum_{t=1}^k \theta_t^p  \Pi_{t+1:k}^p\Big)^{1/p}, \\
\mE[\|h_k-\widehat{h}_k\|   ] & \leq \Pi_{1:k} \sigma_h  + \Upsilon_6 \sum_{t=1}^k \Pi_{t:k} \beta_{t-1}   + 2^{\frac{2}{p}-1} \sigma_h \Big( \sum_{t=1}^k \theta_t^p  \Pi_{t+1:k}^p\Big)^{1/p},  \\
\mE[\|G_k-\widehat{G}_k\|  ] & \leq 2\Pi_{1:k} \sigma_G +  \frac{2\sqrt{L_G}}{\sqrt{\barmu_{-1}}} \sum_{t=1}^k \Pi_{t:k} \beta_{t-1} + 2^{\frac{2}{p}} \sigma_G \Big( \sum_{t=1}^k\theta_t^p \Pi_{t+1:k}^p \Big)^{1/p}, \\
\mE[\|J_k-\widehat{J}_k\|  ] & \leq 2\Pi_{1:k} \sigma_J +  \frac{2\sqrt{L_J}}{\sqrt{\barmu_{-1}}} \sum_{t=1}^k \Pi_{t:k} \beta_{t-1} + 2^{\frac{2}{p}} \sigma_J \Big( \sum_{t=1}^k\theta_t^p \Pi_{t+1:k}^p \Big)^{1/p} ,
\end{align*}
where $\Upsilon_6 = \frac{\eta_{\max}\sqrt{\kappa_{2,A}} }{\zeta} + \frac{ \beta_{\max} }{2 \barmu_{-1} }$ and $\Pi_{t:k} = \prod_{j=t}^{k}(1-\theta_j)$ for $t\leq k$ with the convention $\Pi_{t:k}= 1$ for $t > k$.		
\end{lemma}

\begin{proof}
See Appendix~\ref{proof_lemma:4.12}.
\end{proof}

Combining the conclusions of Lemma~\ref{lemma:4.11} and Lemma~\ref{lemma:4.12}, we directly have the following result.

\begin{corollary}\label{coro1}
Under Assumptions~\ref{assump1} and \ref{assump2}, for any $T\geq 1$, we have
\begin{align}\label{eq21}
\sum_{k=0}^{T-1} \phi_k \beta_k \mE[ \| Q_k \|] 
& \leq \Upsilon_0 \Upsilon_1   +  \Upsilon_7 \sigma \sum_{k=0}^{T-1} \beta_k  \Pi_{1:k} + \Upsilon_8 \sum_{k=0}^{T-1} \beta_k \sum_{t=1}^k \Pi_{t:k} \beta_{t-1} \notag \\
& \quad + \Upsilon_7 \sigma 2^{\frac{2}{p}-1}  \sum_{k=0}^{T-1} \beta_k  \left( \sum_{t=1}^k \theta_t^p  \Pi_{t+1:k}^p\right)^{1/p} + \Upsilon_5 \sum_{k=0}^{T-1} \beta_k^2,	
\end{align}
where $\sigma = \sigma_g +  \sigma_c +  \sigma_h +   \sigma_G +  \sigma_J$, $\Upsilon_7 = \max\{\Upsilon_2,\Upsilon_3,2\Upsilon_4\}$, and $\Upsilon_8 = \Upsilon_2   \sqrt{L_{\nabla f}} + 2 \Upsilon_3  \Upsilon_6   +  2\Upsilon_4  \frac{\sqrt{L_G} + \sqrt{L_J}}{\sqrt{\barmu_{-1}}} $.	
\end{corollary}

After presenting the fundamental lemmas, in the next two subsections, we conduct the asymptotic and non-asymptotic analysis of the proposed algorithm, respectively.

\subsection{Asymptotic convergence analysis}\label{subsec:asymptotic}

In this subsection, our goal is to establish a liminf-type almost-sure convergence result. Specifically, we show that there exists a subsequence of iterates whose accumulation points in $\Omega$ satisfy the KKT conditions of Problem~\eqref{Intro_StoProb} with probability one.

Throughout this subsection, we consider the parameter schedules
\begin{equation}\label{parameters1}
\beta_k = \beta_0(k+1)^{-a_{\beta}}, \qquad
\theta_k = \theta_0(k+1)^{-a_{\theta}}, \qquad
\phi_k = \phi_0(k+1)^{-a_{\phi}},	
\end{equation}
where $\beta_0\in(0,\beta_{\max}]$, $\theta_0\in(0,1]$, $\phi_0>0$, and the exponents satisfy
\begin{equation}\label{parameters2}
a_{\beta} \in \left( \frac{2p-1}{3p-2}, 1 \right), \quad
a_{\theta} \in \left( \frac{p(1 - a_{\beta})}{p-1}, 2a_{\beta} - 1 \right), \quad
a_{\phi} \in \left( 0, 1 - a_{\beta} \right].
\end{equation}
The condition in \eqref{parameters2} shows that the radius-related sequence $\{\beta_k\}$ and the moment order $p$ jointly determine the admissible decay rates of the momentum sequence $\{\theta_k\}$ and the barrier sequence $\{\phi_k\}$. The requirement on $a_\beta$ becomes more restrictive as $p$ approaches 1, so heavier-tailed noise (smaller $p$) requires a faster decay of the trust-region radius, while lighter-tailed noise allows $\beta_k$ to decay more slowly. For a fixed $p$, increasing $a_\beta$ widens the admissible range of $a_\theta$ while narrowing that of $a_\phi$. Thus, a faster-decaying trust-region radius allows greater flexibility in choosing the momentum decay rate but requires a more slowly decaying barrier parameter. Moreover, as $p\downarrow1$, the admissible rates satisfy $a_\beta\to1$ and $a_\phi\to0$, corresponding to faster decay of $\beta_k$ and slower decay of $\phi_k$, respectively. If, in addition, $a_\beta$ is chosen near its smallest admissible value, then $a_\theta$ is restricted near $\frac{p}{3p-2}\to1$. Thus, increasingly heavy-tailed noise calls for a more persistent barrier effect and, with such small $a_\beta$, greater reliance on information~accumulated from past iterations in the momentum estimates.

With the parameter condition \eqref{parameters2}, we begin by establishing that $\liminf_{k\to\infty}\|Q_k\| = 0$ almost surely. A key ingredient in the proof is Lemma~\ref{lem:polynomial_product_rate}, which characterizes the asymptotic behavior of the polynomial decay parameter sequences in \eqref{parameters1}.

\begin{lemma}\label{lemma:Q_k}
Under Assumptions~\ref{assump1} and \ref{assump2}, with $\{\beta_k, \theta_k, \phi_k\}$ selected following \eqref{parameters1}--\eqref{parameters2}, we have
\begin{equation*}
\liminf_{k \rightarrow \infty} \| Q_k \| =0\quad \text{almost surely}.
\end{equation*}
\end{lemma}

\begin{proof}

To show the result, we first demonstrate $ \sum_{k=0}^{\infty} \phi_k \beta_k \mE[ \| Q_k \|] <\infty$. We consider the latter four terms of \eqref{eq21} separately.

\noindent $\bullet$ \textbf{Term 1:} $\sum_{k=0}^{T-1} \beta_k  \Pi_{1:k}$. 
With $\theta_k = \theta_0(k+1)^{-a_\theta}$ and $a_\theta\in (0,1)$, we have
\begin{equation*}
\Pi_{1:k} = \prod_{j=1}^{k}(1-\theta_j) \leq \exp\left(-\sum_{j=1}^{k}\theta_j\right) \leq \exp\left(-C_{1}(k+1)^{1-a_\theta}\right)
\end{equation*}
for $C_{1}=\theta_0/2$ and all $k\geq 1$, since $\sum_{j=1}^{k}\theta_j\geq \theta_0 k(k+1)^{-a_\theta}\geq \frac{\theta_0}{2}(k+1)^{1-a_\theta}$. Since $\beta_k = \beta_0 (k+1)^{-a_\beta}$, we have
\begin{equation*}
\sum_{k=0}^{\infty} \beta_k \Pi_{1:k} = \beta_0  \sum_{k=0}^{\infty} (k+1)^{-a_{\beta}} \Pi_{1:k} \leq  \beta_0 \mathbin{+} \beta_0  \sum_{k=1}^{\infty} (k+1)^{-a_{\beta}} \exp\left(-C_{1}(k+1)^{1-a_\theta}\right) < \infty.
\end{equation*}
\noindent $\bullet$ \textbf{Term 2:} $\sum_{k=0}^{T-1} \beta_k \sum_{t=1}^k \Pi_{t:k} \beta_{t-1}$. We define $ A_k^{\mathrm{drift}} \coloneqq \sum_{t=1}^{k}\Pi_{t:k}\beta_{t-1}$, which satisfies the recursion
\begin{equation*}
A_k^{\mathrm{drift}} = (1-\theta_k)A_{k-1}^{\mathrm{drift}} + (1-\theta_k)\beta_{k-1}.
\end{equation*}
Let $ q_{\mathrm{drift}} \coloneqq (a_{\beta}-a_{\theta})/a_{\theta}$ and $ \varepsilon_k^{\mathrm{drift}} \coloneqq (1-\theta_k)\beta_{k-1}/\theta_k^{q_{\mathrm{drift}}+1}$.
Then as $0 < a_{\theta} < 2a_{\beta}-1$ and $a_{\beta}< 1$, we have $a_{\beta} - a_{\theta} > 1 -  a_{\beta} > 0 $, which leads to $q_{\mathrm{drift}} > 0$. Moreover, since 
\begin{equation*}
\theta_k^{q_{\mathrm{drift}}+1} = (\theta_0(k+1)^{-a_{\theta}})^{\frac{a_{\beta}}{a_{\theta}}}   = \theta_0^{\frac{a_{\beta}}{a_{\theta}}} (k+1)^{-a_{\beta}} ,
\end{equation*}
we have
\begin{equation*}
\varepsilon_k^{\mathrm{drift}}= \frac{(1-\theta_k)\beta_{0}k^{-a_{\beta}}}{\theta_k^{q_{\mathrm{drift}}+1}} = \frac{(1-\theta_k)\beta_{0}k^{-a_{\beta}}}{\theta_0^{\frac{a_{\beta}}{a_{\theta}}} (k+1)^{-a_{\beta}}} = \frac{(1-\theta_k)\beta_{0}}{\theta_0^{\frac{a_{\beta}}{a_{\theta}}}} \left(\frac{k+1}{k}\right)^{a_{\beta}}.
\end{equation*}
Noting that $(1-\theta_k)\beta_{0}\leq \beta_0$ and $\left(\frac{k+1}{k}\right)^{a_{\beta}}\mathrel{\leq}2^{a_{\beta}}$, we find
\begin{equation*}
\limsup_{k\rightarrow\infty}\varepsilon_k^{\mathrm{drift}}<\infty.
\end{equation*}
Applying Lemma~\ref{lem:polynomial_product_rate} with $\nu_k=\theta_k$, $\lambda=1$, $m=1$, $q=q_{\mathrm{drift}}$, and $\varepsilon_k=\varepsilon_k^{\mathrm{drift}}$ yields
\begin{equation*}
A_k^{\mathrm{drift}} = \mathcal{O}\left( \theta_k^{q_{\mathrm{drift}}} \right) = \mathcal{O}\left(\theta_k^{\frac{a_{\beta}}{a_{\theta}}-1}\right) = \mathcal{O}\left( \frac{\theta_0^{\frac{a_{\beta}}{a_{\theta}}} (k+1)^{-a_{\beta}}}{\theta_k} \right) = \mathcal{O}\left(\frac{\beta_k}{\theta_k} \right),
\end{equation*}
where we use $\beta_k = \beta_0(k+1)^{-a_{\beta}}$ in the last equality.
As a result, we can conclude that
\begin{equation*}
\sum_{k=1}^{\infty}\beta_k \sum_{t=1}^{k}\Pi_{t:k}\beta_{t-1}  =  \sum_{k=1}^{\infty}\beta_k A_k^{\mathrm{drift}} = \mathcal{O}\left( \sum_{k=1}^{\infty}\frac{\beta_k^2}{\theta_k} \right) = \mathcal{O}\left( \sum_{k=1}^{\infty} (k+1)^{-2a_{\beta} + a_{\theta}} \right) < \infty,
\end{equation*}
where the last inequality is due to $2a_{\beta} - a_{\theta} > 1$. 

\noindent $\bullet$ \textbf{Term 3:} $\sum_{k=0}^{T-1} \beta_k  ( \sum_{t=1}^k \theta_t^p  \Pi_{t+1:k}^p)^{1/p}$. We denote $A_k^{\mathrm{noise}} \coloneqq \sum_{t=1}^{k} \theta_t^p\Pi_{t+1:k}^p$, which satisfies the recursion
\begin{equation*}
A_k^{\mathrm{noise}} = (1-\theta_k)^p A_{k-1}^{\mathrm{noise}} +  \theta_k^p.
\end{equation*}
Let $q_{\mathrm{noise}} \coloneqq p-1$ and $\varepsilon_k^{\mathrm{noise}} \coloneqq \theta_k^p/ \theta_k^{q_{\mathrm{noise}}+1}$. Since $\theta_k^p = \theta_k^{q_{\mathrm{noise}}+1}$, we have
\begin{equation*}
\limsup_{k\rightarrow\infty}\varepsilon_k^{\mathrm{noise}}= 1 <\infty.
\end{equation*}
Applying Lemma~\ref{lem:polynomial_product_rate} with $\nu_k=\theta_k$, $\lambda=1$, $m=p$, $q=q_{\mathrm{noise}}$, and $\varepsilon_k=\varepsilon_k^{\mathrm{noise}}$ leads to
\begin{equation*}
A_k^{\mathrm{noise}} = \mathcal{O}\left( \theta_k^{q_{\mathrm{noise}}} \right) = \mathcal{O} ( \theta_k^{p-1}).
\end{equation*}
Therefore, we have
\begin{equation*}
\left(\sum_{t=1}^{k} \theta_{t}^p\Pi_{t+1:k}^p \right)^{\frac{1}{p}} = \left(A_k^{\mathrm{noise}}\right)^{\frac{1}{p}} = \mathcal{O}\big( \theta_k^{\frac{p-1}{p}} \big).
\end{equation*}
Consequently, we obtain 
\begin{equation*}
\sum_{k=0}^{\infty} \beta_k\left(\sum_{t=1}^{k} \theta_{t}^p\Pi_{t+1:k}^p\right)^{\frac{1}{p}} = \mathcal{O}\left( \sum_{k=1}^{\infty}\beta_k \theta_k^{\frac{p-1}{p}} \right) = \mathcal{O}\left( \sum_{k=1}^{\infty} (k+1)^{-a_{\beta} - a_{\theta}\frac{p-1}{p}} \right) < \infty ,
\end{equation*}
where the last inequality is by the condition $ a_{\beta}+ a_{\theta} \frac{p-1}{p}>1$.

\noindent $\bullet$ \textbf{Term 4:} $\sum_{k=0}^{T-1} \beta_k^2$. By $a_{\beta}>0.5$, we directly obtain $\sum_{k=0}^{\infty} \beta_k^2<\infty$.

Combining the above analysis for Terms 1--4, and taking $T\rightarrow\infty$ in \eqref{eq21}, we have shown that
\begin{equation*}
\sum_{k=0}^{\infty} \phi_k \beta_k \mE[ \| Q_k \|] <\infty.
\end{equation*}
Since $\phi_k ,\beta_k ,\| Q_k \|$ are all nonnegative, by Tonelli's theorem, we have
\begin{equation*}
\sum_{k=0}^{\infty} \phi_k \beta_k \| Q_k \| <\infty \quad \text{almost surely}.
\end{equation*}
Since $\phi_k=\phi_0(k+1)^{-a_{\phi}} $, $ \beta_k = \beta_0 (k+1)^{-a_{\beta}} $, and $a_{\beta} + a_{\phi} \leq 1$, we have $\sum_{k=0}^{\infty} \phi_k \beta_k = \infty$, which implies 
\begin{equation*}
\liminf_{k\rightarrow \infty} \| Q_k \| =0\quad \text{almost surely}.
\end{equation*}
This completes the proof.
\end{proof}

In the next theorem, we bridge the convergence property of $\|Q_k\|$ with that of $\| \nabla \L_{\phi_k} \|$, the KKT residual of the barrier problem \eqref{BarrierProblem}. Based on this, we further establish the liminf-type almost-sure convergence property of the algorithm for the original Problem~\eqref{Intro_StoProb}.

\begin{theorem}\label{theorem_1}
Under Assumption~\ref{assump1}, we have $\|\nabla\L_{\phi_k}\| \leq \Upsilon_L \|Q_k\|$ for all $k\geq 0$, where $\Upsilon_L = 1+\sqrt{\kappa_{2,A}}$. Furthermore, under Assumptions~\ref{assump1}  and \ref{assump2}, with $\{\beta_k, \theta_k, \phi_k\}$ selected following \eqref{parameters1}--\eqref{parameters2}, we have
\begin{equation*}
\liminf_{k\rightarrow \infty} \| \nabla \L_{\phi_k} \| =0\quad \text{almost surely}.
\end{equation*}
Moreover, for any subsequence $\{k_l\}$ with $\|\nabla\L_{\phi_{k_l}}\| \rightarrow  0$ as $l\rightarrow\infty$, any limit point $\bx_*\mathrel{\in}\Omega$ of $\{\bx_{k_l}\}_l$ is a KKT point of Problem~\eqref{Intro_StoProb}. In particular, there exists a pair of Lagrange multipliers $(\blambda_*,\btau_*)\in \mathbb{R}^m\times \mathbb{R}^n$ such that $(\bx_*,\blambda_*,\btau_*)$ satisfies \eqref{KKT1}.
\end{theorem}

\begin{proof}
We first show $\|\nabla\L_{\phi_k}\| \leq \Upsilon_L\|Q_k\|$. Note that the definition of $\btau_k = \phi_kS_k^{-1}\boldsymbol{e}$ (cf. \eqref{def:true_Lag_para}) implies $-\phi_k S_k^{-1}\boldsymbol{e} + \btau_k=\b0$. Since
\begin{equation}\label{eq:thm_eq1}
\nabla\L_{\phi_k} = \begin{pmatrix}
\nabla f_k + G_k^{\top}\blambda_k + J_k^{\top}\btau_k ;
-\phi_k S_k^{-1}\boldsymbol{e} + \btau_k ;
c_k;
h_k+\bs_k
\end{pmatrix},\quad  Q_k = \begin{pmatrix}
P_k\psi_k;
c_k;
h_k+\bs_k
\end{pmatrix}, 	
\end{equation}
it suffices to show that $\| \nabla f_k + G_k^{\top}\blambda_k + J_k^{\top}\btau_k \| \leq \Upsilon_L \|P_k\psi_k \|$ (note that $\Upsilon_L\geq 1$). 		
By the definitions in \eqref{def:true_Lag_para} and recalling $\psi_k = (\nabla f_k; -\phi_kS_k^{-1}\be)$, we can define $P_{G,k} = I - G_k^{\top}[G_kG_k^{\top}]^{-1}G_k$ and have $\nabla f_k + G_k^{\top}\blambda_k + J_k^{\top}\btau_k = (P_{G,k}\;\; \mathord-P_{G,k} J_k^{\top})\psi_k$. Since $(P_{G,k}\;\; \mathord-P_{G,k} J_k^{\top})A_k^{\top}=\b0$, recalling $P_k=I - A_k^{\top}[A_kA_k^{\top}]^{-1}A_k$ leads to $(P_{G,k}\;\; \mathord-P_{G,k} J_k^{\top})P_k =(P_{G,k}\;\; \mathord-P_{G,k} J_k^{\top})$. Consequently, we have
\begin{equation*}
\nabla f_k+G_k^\top\blambda_k+J_k^\top\btau_k =(P_{G,k}\;\; \mathord-P_{G,k} J_k^{\top})\psi_k=(P_{G,k}\;\; \mathord-P_{G,k} J_k^{\top})P_k\psi_k.  
\end{equation*}
This leads to
\begin{multline*}
\| \nabla f_k  + G_k^{\top}\blambda_k + J_k^{\top}\btau_k \| \leq \| \begin{pmatrix}
P_{G,k} & -P_{G,k} J_k^{\top}   
\end{pmatrix}\| \|P_k \psi_k\| \\
\leq (\|P_{G,k}\| + \|P_{G,k} J_k^{\top} \| ) \|P_k \psi_k \|  \leq \underbrace{\left(1 + \sqrt{\kappa_{2,A}} \right)}_{\Upsilon_L}\|P_k\psi_k \|,
\end{multline*}
where the last inequality follows from $\|P_{G,k}\|\leq 1$ and $\|J_k\|\leq \kappa_J\leq \sqrt{\kappa_{2,A}}$ (cf. Assumption~\ref{assump1}). This result, together with $\liminf_{k\rightarrow\infty} \|Q_k\| = 0$ from Lemma~\ref{lemma:Q_k}, implies $\liminf_{k\rightarrow\infty} \|\nabla \L_{\phi_k}\| = 0$ almost surely.		
	
Now we fix a subsequence $\{k_l\}$ with $\|\nabla\L_{\phi_{k_l}}\|\to0$ and a limit point $\bx_*\in\Omega$ of $\{\bx_{k_l}\}_l$. Considering a further subsequence if necessary, we assume $\bx_{k_l}\to\bx_*$. Since $c_{k_l}\to\b0$ and $h_{k_l}+\bs_{k_l}\to\b0$, by continuity we have $c(\bx_*)=\b0$ and $\bs_{k_l}\to-h(\bx_*)$, and $\bs_{k_l}>\b0$ further implies $h(\bx_*)\le\b0$. As discussed after Assumption~\ref{assump1}, $\{(\blambda_{k},\btau_{k})\}$ is bounded, so along a further subsequence $(\blambda_{k_l},\btau_{k_l})\to(\blambda_*,\btau_*)$ with $\btau_*\ge\b0$. For any $i$ with $h^{(i)}(\bx_*)<0$, we have $\bs^{(i)}_{k_l}\to-h^{(i)}(\bx_*)>0$ and $\phi_{k_l}\to0$, so $\btau_*^{(i)}=0$. Hence, $\btau_*^{(i)}h^{(i)}(\bx_*)=0$ for all $i$. Finally, letting $l\to\infty$ in $\nabla f_{k_l}+G_{k_l}^{\top}\blambda_{k_l}+J_{k_l}^{\top}\btau_{k_l}\to\b0$ implies $(\bx_*,\blambda_*,\btau_*)$ satisfies \eqref{KKT1}.
\end{proof}

\subsection{Non-asymptotic convergence analysis}\label{subsec:non-asymptotic}

In the non-asymptotic setting, we consider a finite horizon of $T$ iterations. We set 
\begin{equation*}
\beta_k=\beta, \qquad\qquad \theta_k=\theta,
\end{equation*}
where $\beta$ and $\theta$ are constants that depend on $T$. We set the barrier parameter sequence $\{\phi_k\}$ as a positive nonincreasing sequence, whose choice is to be specified later. As $\phi_0$ might also depend on $T$, we require $\phi_0\leq \phi_{\max}$ for some constant  $\phi_{\max}>0$ independent of $T$. The barrier parameter enters $\Upsilon_0,\ldots,\Upsilon_8$ only through $\Upsilon_0$ (cf. Lemma~\ref{lemma:4.11}) and, via $\delta_{\max}$, through $\delta_{\max,1}$ (cf. Lemma~\ref{lemma:eta_and_delta}). Since $\Upsilon_0$ and $\delta_{\max,1}$ are both nondecreasing in $\phi_0$, all results of Section~\ref{subsec:4.1} remain valid when $\phi_0$ is replaced by $\phi_{\max}$ in the definitions of $\Upsilon_0$ and $\delta_{\max,1}$, and we adopt this convention throughout this subsection. With this convention, $\Upsilon_0,\ldots,\Upsilon_8$ depend neither on $T$ nor on $\{\phi_k\}$. 

We first simplify the conclusion in Corollary~\ref{coro1} by setting $\beta_k=\beta$ and $\theta_k=\theta$.

\begin{corollary}\label{coro2}
Under Assumptions~\ref{assump1} and \ref{assump2}, for any $T\geq 1$ with $\beta_k=\beta\mathrel{\in}(0,\beta_{\max}]$ and $\theta_k = \theta\mathrel{\in}(0,1]$, we have
\begin{equation}\label{eq:const-beta-theta}
\sum_{k=0}^{T-1} \phi_k  \mE[ \| Q_k \|] \leq \frac{\Upsilon_0 \Upsilon_1 }{\beta}  +  \Upsilon_7 \frac{\sigma}{\theta} + \Upsilon_8 \frac{1-\theta}{\theta} \beta T   + \Upsilon_7 \sigma 2^{\frac{2}{p}-1} \theta^{1-\frac{1}{p}} T + \Upsilon_5  \beta T .
\end{equation}	
\end{corollary}

\begin{proof}
By setting $\beta_k = \beta$ and $\theta_k = \theta$ in the conclusion of Corollary~\ref{coro1}, we have
\begin{align*}
\beta \sum_{k=0}^{T-1} \phi_k  \mE[ \| Q_k \|] 
& \leq \Upsilon_0 \Upsilon_1   +  \Upsilon_7 \sigma \beta \sum_{k=0}^{T-1}  (1-\theta)^k + \Upsilon_8 \beta^2 \sum_{k=0}^{T-1} \sum_{t=1}^k (1-\theta)^{k-t+1}  \notag \\
& \quad + \Upsilon_7 \sigma 2^{\frac{2}{p}-1}  \beta  \theta \sum_{k=0}^{T-1}\left( \sum_{t=1}^k   (1-\theta)^{(k-t)p}\right)^{1/p} + \Upsilon_5  \beta^2 T \\
& \leq \Upsilon_0 \Upsilon_1   +  \Upsilon_7 \frac{\sigma }{\theta} \beta + \Upsilon_8 \frac{1-\theta}{\theta} \beta^2 T   + \Upsilon_7 \sigma 2^{\frac{2}{p}-1}  \beta  \theta^{1-\frac{1}{p}} T + \Upsilon_5  \beta^2 T ,	
\end{align*}
where we use $\sum_{k=0}^{T-1}  (1-\theta)^k \leq 1/\theta$ in the last inequality. We complete the proof by dividing both sides by $\beta$.	
\end{proof}

The right-hand side of \eqref{eq:const-beta-theta} does not involve $\{\phi_k\}$. We therefore first select $\beta$ and $\theta$ to make it as small as possible, and then select the barrier parameter. We start with the \textit{$p$-dependent} setting, in which the choice of $\beta$ and $\theta$ depends on the moment order $p$. This is the default setting in the stochastic optimization literature.

\begin{lemma}[$p$-dependent setting]\label{lemma:para_known}
Under Assumptions~\ref{assump1} and \ref{assump2}, we set
\begin{equation*}
\theta = \min\Big\{1,\max\Big\{T^{-\frac{p}{2p-1}},\Big(\frac{\Upsilon_{0} }{\sigma^2 T}\Big)^{\frac{p}{3p-2}}\Big\}\Big\},\qquad \beta = \sqrt{\frac{\theta \Upsilon_{0} }{ T}}
\end{equation*}
(with $\theta=1$ if $\sigma=0$). Then, for all $T \mathrel{\geq} \max\{1,\Upsilon_0/\beta_{\max}^2\}$, we have
\begin{align*}
\frac{\sum_{k=0}^{T-1} \phi_k \mathbb{E}[\|Q_k\| ]}{\sum_{k=0}^{T-1} \phi_k}
& \leq \frac{1}{\sum_{k=0}^{T-1} \phi_k}  \bigg[ (\Upsilon_1 + \Upsilon_5 + \Upsilon_8) \sqrt{\Upsilon_{0}  T} + \Upsilon_7 \sigma + (1+2^{\frac{2}{p}-1} )\Upsilon_7 \sigma T^{\frac{p}{2p-1}} \\
& \quad  + (\Upsilon_1 + \Upsilon_5 + \Upsilon_8 + \Upsilon_7 2^{\frac{2}{p}-1}) \Upsilon_{0}^{\frac{p-1}{3p-2}} \sigma^{\frac{p}{3p-2}} T^{\frac{2p-1}{3p-2}}   \bigg] \leq \frac{\Upsilon_9}{\sum_{k=0}^{T-1} \phi_k}T^{\frac{2p-1}{3p-2}} ,
\end{align*}	
where $\Upsilon_9 = (\Upsilon_1+\Upsilon_5+\Upsilon_8)\sqrt{\Upsilon_0}
+(\Upsilon_1+\Upsilon_5+\Upsilon_8+2^{\frac{2}{p}-1}\Upsilon_7)\Upsilon_0^{\frac{p-1}{3p-2}}\sigma^{\frac{p}{3p-2}}
+(2+2^{\frac{2}{p}-1})\Upsilon_7\sigma$.
\end{lemma}

\begin{proof}
The condition on $T$ ensures  $\beta\le\sqrt{\Upsilon_0/T}\le\beta_{\max}$, so the choice of $\beta$ is
admissible. Since $\theta\leq 1$, we have $\Upsilon_8 \frac{(1-\theta)\beta }{\theta} T \leq \Upsilon_8 \frac{\beta }{\theta} T$ and $\Upsilon_5 \beta T \leq \Upsilon_5 \frac{\beta }{\theta} T $. Thus, Corollary~\ref{coro2} implies
\begin{align}\label{eq:lemma17eq1}
\sum_{k=0}^{T-1} \phi_k  \mE[ \| Q_k \|] 
& \leq \frac{\Upsilon_0 \Upsilon_1 }{\beta}  +  \Upsilon_7  \frac{\sigma }{\theta} + \Upsilon_8 \frac{1-\theta}{\theta} \beta T   + \Upsilon_7 \sigma 2^{\frac{2}{p}-1} \theta^{1-\frac{1}{p}} T + \Upsilon_5  \beta T \notag \\
& \leq \frac{\Upsilon_0 \Upsilon_1 }{\beta}  +  \Upsilon_7  \frac{\sigma }{\theta} + \Upsilon_7 \sigma 2^{\frac{2}{p}-1} \theta^{1-\frac{1}{p}} T + ( \Upsilon_5 + \Upsilon_8) \frac{\beta T }{\theta} \notag \\
& = (\Upsilon_1 + \Upsilon_5 + \Upsilon_8) \sqrt{\frac{\Upsilon_0 T}{\theta}}  +  \Upsilon_7  \frac{\sigma}{\theta} + \Upsilon_7 \sigma 2^{\frac{2}{p}-1} \theta^{1-\frac{1}{p}} T ,
\end{align}	
where we use $\beta = \sqrt{\theta \Upsilon_{0}/ T }$ in the last equality. If $\sigma=0$, then $\theta=1$ and the claim follows directly from \eqref{eq:lemma17eq1}. Otherwise, let us denote $ U=T^{-\frac{p}{2p-1}}, W = (\frac{\Upsilon_{0}}{\sigma^2 T})^{\frac{p}{3p-2}}$, so that $\theta = \min\{1,\max\{U,W\}\}$. Since $1/\theta = \max\{1, 1/\max\{U,W\} \}\leq 1 + 1/\max\{U,W\}$,~we~have
\begin{align*}
\sum_{k=0}^{T-1} \phi_k \mathbb{E}[\|Q_k\|  ]
& \stackrel{\mathclap{\eqref{eq:lemma17eq1}}}{\leq} (\Upsilon_1 + \Upsilon_5 + \Upsilon_8)  \sqrt{\Upsilon_{0} T \left(1+\frac{1}{\max\{U,W\}}\right)} \\
& \quad + \Upsilon_7 \sigma  \left( 1 + \frac{1}{\max\{U,W\}}\right)  + \Upsilon_7 \sigma 2^{\frac{2}{p}-1} T \left(\max\{U,W\}\right)^{\frac{p-1}{p}} \\
& \leq  (\Upsilon_1 + \Upsilon_5 + \Upsilon_8)   \sqrt{\Upsilon_{0}  T \left(1+\frac{1}{W}\right)}  + \Upsilon_7 \sigma  \left( 1 + \frac{1}{U}\right) + \Upsilon_7 \sigma 2^{\frac{2}{p}-1} T \left(U^{\frac{p-1}{p}} + W^{\frac{p-1}{p}} \right) \\
& \leq (\Upsilon_1 + \Upsilon_5 + \Upsilon_8)  \sqrt{\Upsilon_{0}  T}  + (\Upsilon_1 + \Upsilon_5 + \Upsilon_8) \sqrt{\Upsilon_{0} T}\cdot W^{-\frac{1}{2}} \\
& \quad + \Upsilon_7 \sigma  + \Upsilon_7 \sigma  U^{-1}  + \Upsilon_7 \sigma 2^{\frac{2}{p}-1} T U^{\frac{p-1}{p}} + \Upsilon_7 \sigma 2^{\frac{2}{p}-1} T W^{\frac{p-1}{p}} .
\end{align*}
Combining the definitions of $U,W$ with the above display, we obtain
\begin{align*}
\sum_{k=0}^{T-1} \phi_k \mathbb{E}[\|Q_k\| ]
& \leq (\Upsilon_1 + \Upsilon_5 + \Upsilon_8) \sqrt{\Upsilon_{0}  T}  + (\Upsilon_1 + \Upsilon_5 + \Upsilon_8) \Upsilon_{0}^{\frac{p-1}{3p-2}} \sigma^{\frac{p}{3p-2}} T^{\frac{2p-1}{3p-2}} \\
& \quad + \Upsilon_7 \sigma + \Upsilon_7 \sigma T^{\frac{p}{2p-1}}  + \Upsilon_7 \sigma 2^{\frac{2}{p}-1} T^{\frac{p}{2p-1}} + \Upsilon_7 2^{\frac{2}{p}-1} \Upsilon_{0}^{\frac{p-1}{3p-2}} \sigma^{\frac{p}{3p-2}} T^{\frac{2p-1}{3p-2}} .
\end{align*}
For the
second inequality, note that for $p\in(1,2]$ and $T\ge1$ we have $1\le T^{\frac12}\le T^{\frac{2p-1}{3p-2}}$
and $T^{\frac{p}{2p-1}}\le T^{\frac{2p-1}{3p-2}}$.
Dividing both sides by $\sum_{k=0}^{T-1} \phi_k$, we complete the proof.		
\end{proof}

The choice of $\beta$ and $\theta$ in Lemma~\ref{lemma:para_known} involves $\Upsilon_0$ and $\sigma$, which are typically unknown in practice. The same order in $T$ is obtained with $\beta=T^{-\frac{2p-1}{3p-2}}$ and $\theta=T^{-\frac{p}{3p-2}}$ for all $T\geq\max\{1,\beta_{\max}^{-\frac{3p-2}{2p-1}}\}$, at the price of a worse dependence on these constants.

Now we study the \textit{$p$-independent} setting, in which the moment order $p$ is not involved in the choice of
$\beta$ and $\theta$. This situation is common in applications where estimating $p$ is intractable or
computationally prohibitive. The barrier parameter must still depend on $p$ to attain the stated rate
(see Remark~\ref{remark:4.24}(a)).

\begin{lemma}[$p$-independent setting]\label{lemma:para_unknown}
Under Assumptions~\ref{assump1} and \ref{assump2}, we set $\beta = T^{-\frac{3}{4}}$, $\theta = T^{-\frac{1}{2}}$. Then, for any $T\ge\max\{1,\beta_{\max}^{-4/3}\}$, we have
\begin{align*}
\frac{\sum_{k=0}^{T-1} \phi_k \mathbb{E}[\|Q_k\| ]}{\sum_{k=0}^{T-1} \phi_k}
& \leq \frac{1}{\sum_{k=0}^{T-1} \phi_k}  \bigg[\Upsilon_7 \sigma \sqrt{T} + (\Upsilon_0 \Upsilon_1 + \Upsilon_5 + \Upsilon_8 ) T^{\frac{3}{4}} + \Upsilon_7 \sigma 2^{\frac{2}{p}-1} T^{\frac{p+1}{2p}} \bigg]  \leq \frac{1}{\sum_{k=0}^{T-1} \phi_k} \Upsilon_{10}T^{\frac{p+1}{2p}} ,
\end{align*}	
where $\Upsilon_{10} =\Upsilon_0\Upsilon_1+\Upsilon_5+\Upsilon_8+(1+2^{\frac{2}{p}-1})\Upsilon_7\sigma$.
\end{lemma}

\begin{proof}
The condition on $T$ guarantees $\beta\le\beta_{\max}$. By Corollary~\ref{coro2}, we have
\begin{align*}
\sum_{k=0}^{T-1} \phi_k  \mE[ \| Q_k \|] 
& \leq \frac{\Upsilon_0 \Upsilon_1 }{\beta}  +  \Upsilon_7 \frac{\sigma }{\theta} + \Upsilon_8 \frac{1-\theta}{\theta} \beta T   + \Upsilon_7 \sigma 2^{\frac{2}{p}-1} \theta^{1-\frac{1}{p}} T + \Upsilon_5  \beta T \\
& \leq \Upsilon_0 \Upsilon_1 T^{\frac{3}{4}} +  \Upsilon_7  \frac{\sigma}{\theta} + \frac{\Upsilon_5 + \Upsilon_8}{\theta}  T^{\frac{1}{4}}   + \Upsilon_7 \sigma 2^{\frac{2}{p}-1} \theta^{1-\frac{1}{p}} T ,
\end{align*}
where we use $\beta = T^{-\frac{3}{4}}$, $\theta\leq 1$, and $(1-\theta)/\theta<1/\theta$. Setting $\theta = T^{-\frac{1}{2}}$ further leads to		
\begin{equation*}
\sum_{k=0}^{T-1} \phi_k \mE [\|Q_k\|  ]  \leq \Upsilon_7 \sigma \sqrt{T} + ( \Upsilon_0 \Upsilon_1 + \Upsilon_5 + \Upsilon_8) T^{\frac{3}{4}}   + \Upsilon_7 \sigma 2^{\frac{2}{p}-1} T^{\frac{p+1}{2p}} .
\end{equation*}
The second inequality follows
from $T^{\frac12}\le T^{\frac34}\le T^{\frac{p+1}{2p}}$, which holds for $T\ge1$ and $p\in(1,2]$.
Dividing both sides by $\sum_{k=0}^{T-1} \phi_k$ completes the proof.		
\end{proof}

The next lemma establishes the convergence rate of $\|\nabla\L_{\phi_k}\|$ (cf. \eqref{eq:thm_eq1}) by utilizing the relationship  $\|\nabla\L_{\phi_k}\| \leq \Upsilon_L \|Q_k\|$ derived in Theorem~\ref{theorem_1}.

\begin{lemma}\label{lemma:4.19}
Under Assumptions~\ref{assump1} and \ref{assump2},  \\
(a) in the $p$-dependent setting, where we set $\beta, \theta$ following Lemma~\ref{lemma:para_known}, for all
$T\ge\max\{1,\Upsilon_0/\beta_{\max}^2\}$,
\begin{align*}
\frac{\sum_{k=0}^{T-1} \phi_k \mathbb{E}[ \|\nabla\L_{\phi_k}\| ]}{\sum_{k=0}^{T-1} \phi_k}
& \leq   \frac{1}{\sum_{k=0}^{T-1} \phi_k} \Upsilon_L\Upsilon_9T^{\frac{2p-1}{3p-2}};	
\end{align*}
(b) in the $p$-independent setting, where we set $\beta, \theta $ following Lemma~\ref{lemma:para_unknown}, for all
$T\ge\max\{1,\beta_{\max}^{-4/3}\}$,
\begin{equation*}
\frac{\sum_{k=0}^{T-1} \phi_k \mathbb{E}[ \|\nabla\L_{\phi_k}\| ]}{\sum_{k=0}^{T-1} \phi_k}
\leq \frac{ 1 }{ \sum_{k=0}^{T-1} \phi_k} \Upsilon_L \Upsilon_{10}T^{\frac{p+1}{2p}},	
\end{equation*}
where $\Upsilon_L = 1+\sqrt{\kappa_{2,A}}$.	
\end{lemma}

\begin{proof}
Both cases follow from combining the relation $\|\nabla\L_{\phi_k}\| \leq \Upsilon_L\|Q_k\|$ established in Theorem~\ref{theorem_1} and the conclusions of Lemmas~\ref{lemma:para_known} and \ref{lemma:para_unknown}.
\end{proof}

In the next theorem, we further establish the relation between  $\|\nabla\L_{\phi_k}\|$ and $\|V_k\|$ (cf.~\eqref{def:KKT}) by showing $ \|V_k\| \leq \tilde{\Upsilon}_L \|\nabla\L_{\phi_k}\| + \sqrt{n} \phi_k$ for some constant $\tilde{\Upsilon}_L>0$. Combining this relation with the conclusion of Lemma~\ref{lemma:4.19}, we can derive the convergence rate of $\|V_{k}\|$.

\begin{theorem}\label{theorem}
Under Assumptions~\ref{assump1} and \ref{assump2},  \\
(a) in the $p$-dependent setting, where we set $\beta, \theta$ following Lemma~\ref{lemma:para_known},  for all
$T\ge\max\{1,\Upsilon_0/\beta_{\max}^2\}$,
\begin{equation}\label{eq30}
\frac{\sum_{k=0}^{T-1} \phi_k \mathbb{E}[ \|V_k \| ]}{\sum_{k=0}^{T-1} \phi_k} 
 \leq   \frac{\Upsilon_L\tilde{\Upsilon}_L \Upsilon_9 }{\sum_{k=0}^{T-1} \phi_k} T^{\frac{2p-1}{3p-2}} + \frac{\sqrt{n} \sum_{k=0}^{T-1} \phi_k^2 }{\sum_{k=0}^{T-1} \phi_k};
\end{equation}
(b) in the $p$-independent setting, where we set $\beta, \theta $ following Lemma~\ref{lemma:para_unknown}, for all
$T\ge\max\{1,\beta_{\max}^{-4/3}\}$,
\begin{equation}\label{eq31}
\frac{\sum_{k=0}^{T-1} \phi_k \mathbb{E}[ \|V_k\| ]}{\sum_{k=0}^{T-1} \phi_k} 
\leq \frac{ \Upsilon_L \tilde{\Upsilon}_L \Upsilon_{10}}{\sum_{k=0}^{T-1} \phi_k} T^{\frac{p+1}{2p}}  + \frac{\sqrt{n} \sum_{k=0}^{T-1} \phi_k^2 }{ \sum_{k=0}^{T-1} \phi_k} ,
\end{equation}
where $\tilde{\Upsilon}_L = 2 + \tau^{\max} $.		
\end{theorem}

\begin{proof}
The definition of $V_k$ in \eqref{def:KKT} implies
\begin{equation*}
\|V_k\| \leq \|(\nabla f_k + G_k^{\top}\blambda_k + J_k^{\top}\btau_k; c_k)\| + \| \max\{h_k,\0\} \| + \|h_k \circ \btau_k\|.
\end{equation*}
We will show that $\|(\nabla f_k + G_k^{\top}\blambda_k + J_k^{\top}\btau_k; c_k)\| \leq \tilde\Upsilon_{L,1}\|\nabla\L_{\phi_k}\|$, $\| \max\{h_k,\0\} \| \leq \tilde\Upsilon_{L,2} \|\nabla\L_{\phi_k}\|$, and $\|h_k \circ \btau_k\| \leq \tilde\Upsilon_{L,3} \|\nabla\L_{\phi_k}\| + \sqrt{n}\phi_k$ for some constants $\tilde\Upsilon_{L,1},\tilde\Upsilon_{L,2},\tilde\Upsilon_{L,3}>0$. Then we can set $\tilde{\Upsilon}_L = \tilde\Upsilon_{L,1} + \tilde\Upsilon_{L,2} + \tilde\Upsilon_{L,3}$.

Since the definition of $\nabla\L_{\phi_k}$ in \eqref{eq:thm_eq1} implies $\|(\nabla f_k + G_k^{\top}\blambda_k + J_k^{\top}\btau_k; c_k)\| \leq \|\nabla\L_{\phi_k}\| $, we have $\tilde\Upsilon_{L,1}=1$. Furthermore, as the maximum operation is conducted elementwise, we consider the $i$-th entry. Since $\bs_k^{(i)}>0$, we have $\max\{h_k^{(i)},0\}= \max\{-\bs_k^{(i)} + ( h_k^{(i)} + \bs_k^{(i)}) ,0\} \leq | h_k^{(i)} + \bs_k^{(i)}|$.
Thus $\| \max\{h_k,\0\} \| \leq \| h_k + \bs_k \| \leq \|\nabla\L_{\phi_k}\|$, and we have $\tilde\Upsilon_{L,2} = 1$. To derive the value of $\tilde\Upsilon_{L,3}$, we consider the $i$-th entry of $h_k \circ \btau_k$ and obtain
\begin{equation*}
| h_k^{(i)} \btau_k^{(i)} | = \left| \frac{\phi_k}{\bs_k^{(i)}} (-\bs_k^{(i)} + ( h_k^{(i)} + \bs_k^{(i)})) \right|  \leq \phi_k + \frac{\phi_k}{\bs_k^{(i)}} | h_k^{(i)} + \bs_k^{(i)} | \leq \phi_k + \tau^{\max} | h_k^{(i)} + \bs_k^{(i)} |,
\end{equation*}
where the last inequality follows from Assumption~\ref{assump1}.
This implies
\begin{equation*}
\| h_k \circ \btau_k \| \leq \tau^{\max}  \| h_k + \bs_k \| + \sqrt{n} \phi_k \stackrel{\mathclap{\eqref{eq:thm_eq1}}}{\leq} \tau^{\max} \| \nabla \L_{\phi_k} \| + \sqrt{n} \phi_k 
\end{equation*}
and we have $\tilde\Upsilon_{L,3}=\tau^{\max} $. Thus, we obtain $\| V_k\| \leq \tilde{\Upsilon}_L  \| \nabla \L_{\phi_k} \| + \sqrt{n} \phi_k$, where $\tilde{\Upsilon}_L =  2 + \tau^{\max} $. This leads to
$\sum_{k=0}^{T-1} \phi_k \| V_k\| \leq \tilde{\Upsilon}_L \sum_{k=0}^{T-1} \phi_k  \| \nabla \L_{\phi_k} \| + \sqrt{n}\sum_{k=0}^{T-1} \phi_k^2$.
Taking expectation, applying Lemma~\ref{lemma:4.19}, and dividing both sides by $\sum_{k=0}^{T-1} \phi_k$, we complete the proof. 	
\end{proof}

To derive the non-asymptotic convergence rates of the proposed algorithm, it remains to choose $\{\phi_k\}$. For a fixed value of $\sum_{k=0}^{T-1}\phi_k$, the Cauchy--Schwarz
inequality $\sum_{k=0}^{T-1}\phi_k^2\ge\frac{1}{T}(\sum_{k=0}^{T-1}\phi_k)^2$ shows that the second term on the right-hand side of \eqref{eq30} and \eqref{eq31} is smallest when $\phi_k$ is constant over the horizon. This suggests a constant barrier parameter whose
value depends on $T$. We first consider this choice.

\begin{corollary}[Constant barrier parameter]\label{cor:const-phi}
Under Assumptions~\ref{assump1} and \ref{assump2}, we set $\phi_k=\phi$ for $0\le k\le T-1$ and let $\widehat{T}$ be drawn uniformly from $\{0,\ldots,T-1\}$, independently of the iterates.
\begin{enumerate}[label=(\alph*)]
\item In the $p$-dependent setting, we set $\beta,\theta$ following Lemma~\ref{lemma:para_known} and
$\phi=\alpha T^{-\frac{p-1}{6p-4}}$ with $\alpha \in(0,\phi_{\max}]$. Then for all
$T\ge\max\{1,\Upsilon_0/\beta_{\max}^2\}$,
\begin{equation}\label{eq:const-phi-p-dep}
\mathbb{E}[\|V_{\widehat{T}}\|]\le\Big(\frac{\Upsilon_L\tilde{\Upsilon}_L\Upsilon_9}{\alpha }+\sqrt{n}\alpha \Big)T^{-\frac{p-1}{6p-4}}.
\end{equation}
\item In the $p$-independent setting, we set $\beta,\theta$ following Lemma~\ref{lemma:para_unknown} and
$\phi=\alpha T^{-\frac{p-1}{4p}}$ with $\alpha \in(0,\phi_{\max}]$. Then for all
$T\ge\max\{1,\beta_{\max}^{-4/3}\}$,
\begin{equation}\label{eq:const-phi-p-indep}
\mathbb{E}[\|V_{\widehat{T}}\|]\le\Big(\frac{\Upsilon_L\tilde{\Upsilon}_L\Upsilon_{10}}{\alpha }+\sqrt{n}\alpha \Big)T^{-\frac{p-1}{4p}}.
\end{equation}
\end{enumerate}
In particular, if $\phi_{\max}\ge(\Upsilon_L\tilde{\Upsilon}_L\Upsilon_9/\sqrt{n})^{1/2}$, choosing
$\alpha  =(\Upsilon_L\tilde{\Upsilon}_L\Upsilon_9/\sqrt{n})^{1/2}$ in \eqref{eq:const-phi-p-dep} gives
$\mathbb{E}[\|V_{\widehat{T}}\|]\le2(\sqrt{n}\Upsilon_L\tilde{\Upsilon}_L\Upsilon_9)^{1/2}T^{-\frac{p-1}{6p-4}}$.
If $\phi_{\max}\ge(\Upsilon_L\tilde{\Upsilon}_L\Upsilon_{10}/\sqrt{n})^{1/2}$, choosing
$\alpha  =(\Upsilon_L\tilde{\Upsilon}_L\Upsilon_{10}/\sqrt{n})^{1/2}$ in \eqref{eq:const-phi-p-indep} gives
$\mathbb{E}[\|V_{\widehat{T}}\|]\le2(\sqrt{n}\Upsilon_L\tilde{\Upsilon}_L\Upsilon_{10})^{1/2}T^{-\frac{p-1}{4p}}$.
\end{corollary}

\begin{proof}
With $\phi_k=\phi$, we have $\sum_{k=0}^{T-1}\phi_k=T\phi$ and $\sum_{k=0}^{T-1}\phi_k^2=T\phi^2$, and the left-hand sides of \eqref{eq30} and \eqref{eq31} are equal to $\mathbb{E}[\|V_{\widehat{T}}\|]$ by the choice of $\widehat{T}$. For (a), \eqref{eq30} becomes
\begin{equation*}
\mathbb{E}[\|V_{\widehat{T}}\|]\le\frac{\Upsilon_L\tilde{\Upsilon}_L\Upsilon_9}{\phi}T^{-\frac{p-1}{3p-2}}+\sqrt{n}\phi,
\end{equation*}
and plugging in $\phi=\alpha T^{-\frac{p-1}{6p-4}}$ yields \eqref{eq:const-phi-p-dep}. For (b), \eqref{eq31} becomes
\begin{equation*}
\mathbb{E}[\|V_{\widehat{T}}\|]\le\frac{\Upsilon_L\tilde{\Upsilon}_L\Upsilon_{10}}{\phi}T^{-\frac{p-1}{2p}}+\sqrt{n}\phi,
\end{equation*}
and plugging in $\phi=\alpha T^{-\frac{p-1}{4p}}$ yields \eqref{eq:const-phi-p-indep}. The last
statement follows by minimizing $\Upsilon_L\tilde{\Upsilon}_L\Upsilon_9/\alpha+\sqrt{n}\alpha$ and $\Upsilon_L\tilde{\Upsilon}_L\Upsilon_{10}/\alpha+\sqrt{n}\alpha$ over $\alpha$, respectively.
\end{proof}

Corollary~\ref{cor:const-phi} implies the iteration complexity of Algorithm~\ref{Alg:TR-IP-SSQP}. To achieve
$\mathbb{E}[\|V_{\widehat{T}}\|]<\epsilon$, the algorithm requires $\mathcal{O}(\epsilon^{-\frac{6p-4}{p-1}})$
iterations in the $p$-dependent setting and $\mathcal{O}(\epsilon^{-\frac{4p}{p-1}})$ iterations in the
$p$-independent setting.

Next, we consider a polynomially decaying sequence $\{\phi_k\}$ that does not depend on $T$.

\begin{corollary}[Polynomially decaying barrier parameter]\label{cor:poly-phi}
Under Assumptions~\ref{assump1} and \ref{assump2}, we set $\phi_k=\phi_0(k+1)^{-a_\phi}$ with $\phi_0\in(0,\phi_{\max}]$ and
$a_\phi\in(0,\frac12)$, and let $\widehat{T}$ be drawn from $\{0,\ldots,T-1\}$, independently of the iterates, taking $k$ with probability $\phi_k/\sum_{j=0}^{T-1}\phi_j$.
\begin{enumerate}[label=(\alph*)]
\item In the $p$-dependent setting, we set $\beta,\theta$ following Lemma~\ref{lemma:para_known}. Then for all
$T\ge\max\{2^{\frac{1}{1-a_\phi}},\Upsilon_0/\beta_{\max}^2\}$,
\begin{equation}\label{eq:poly-phi-p-dep}
\mathbb{E}[\|V_{\widehat{T}}\|]\le\frac{2(1-a_\phi)\Upsilon_L\tilde{\Upsilon}_L\Upsilon_9}{\phi_0}T^{a_\phi-\frac{p-1}{3p-2}}
+\frac{2(1-a_\phi)\sqrt{n}\phi_0}{1-2a_\phi}T^{-a_\phi}.
\end{equation}
With $a_\phi=\frac{p-1}{6p-4}$, Algorithm~\ref{Alg:TR-IP-SSQP} achieves the rate $\mathcal{O}(T^{-\frac{p-1}{6p-4}})$.
\item In the $p$-independent setting, we set $\beta,\theta$ following Lemma~\ref{lemma:para_unknown}. Then for all
$T\ge\max\{2^{\frac{1}{1-a_\phi}},\beta_{\max}^{-4/3}\}$,
\begin{equation}\label{eq:poly-phi-p-indep}
\mathbb{E}[\|V_{\widehat{T}}\|]\le\frac{2(1-a_\phi)\Upsilon_L\tilde{\Upsilon}_L\Upsilon_{10}}{\phi_0}T^{a_\phi-\frac{p-1}{2p}}
+\frac{2(1-a_\phi)\sqrt{n}\phi_0}{1-2a_\phi}T^{-a_\phi}.
\end{equation}
With $a_\phi=\frac{p-1}{4p}$, Algorithm~\ref{Alg:TR-IP-SSQP} achieves the rate $\mathcal{O}(T^{-\frac{p-1}{4p}})$.
\end{enumerate}
\end{corollary}

\begin{proof}
Since $0 < a_\phi<1$ and $T^{1-a_\phi}\ge2$, we have
\begin{align}\label{eq:sum-phi}
\sum_{k=0}^{T-1}\phi_k=\phi_0\sum_{k=0}^{T-1}(k+1)^{-a_\phi}
\ge\phi_0\int_1^Tt^{-a_\phi}\,dt =\frac{\phi_0}{1-a_\phi}(T^{1-a_\phi}-1)\ge\frac{\phi_0}{2(1-a_\phi)}T^{1-a_\phi}.
\end{align}
In addition, since $0 < a_\phi<\frac12$, $\sum_{k=0}^{T-1}\phi_k^2=\phi_0^2\sum_{k=0}^{T-1}(k+1)^{-2a_\phi}\le\frac{\phi_0^2}{1-2a_\phi}T^{1-2a_\phi}$,
which, together with \eqref{eq:sum-phi}, implies
\begin{equation}\label{eq:ratio-phi}
\frac{\sum_{k=0}^{T-1}\phi_k^2}{\sum_{k=0}^{T-1}\phi_k}\le\frac{2(1-a_\phi)\phi_0}{1-2a_\phi}T^{-a_\phi}.
\end{equation}
The left-hand sides of \eqref{eq30} and \eqref{eq31} are equal to
$\mathbb{E}[\|V_{\widehat{T}}\|]$ by the choice of $\widehat{T}$. Substituting \eqref{eq:sum-phi} and
\eqref{eq:ratio-phi} into \eqref{eq30} and \eqref{eq31} gives \eqref{eq:poly-phi-p-dep} and
\eqref{eq:poly-phi-p-indep}. Equating the two exponents of $T$ gives the values of $a_\phi$ stated in
(a) and (b).
\end{proof}

The decaying schedule in Corollary~\ref{cor:poly-phi} gives the same rate as the constant schedule in
Corollary~\ref{cor:const-phi}. A natural question is whether a different choice of $\beta$, $\theta$, and $\{\phi_k\}$, possibly made
jointly, leads to a faster rate. 

By combining Corollary~\ref{coro2}, the relation $\|\nabla\L_{\phi_k}\| \leq \Upsilon_L \|Q_k\|$ from Theorem~\ref{theorem_1}, and the bound $\|V_k\| \leq \tilde{\Upsilon}_L \|\nabla\L_{\phi_k}\| + \sqrt{n} \phi_k$ established in the proof of Theorem~\ref{theorem}, we obtain
\begin{align}\label{eq:upper bound}
\frac{\sum_{k=0}^{T-1}\phi_k\mathbb E[\|V_k\|]}
      {\sum_{k=0}^{T-1}\phi_k} & \leq
\frac{\Upsilon_L\tilde{\Upsilon}_L}
     {\sum_{k=0}^{T-1}\phi_k}
\Bigg[
\frac{\Upsilon_0\Upsilon_1}{\beta}
+\frac{\Upsilon_7\sigma}{\theta}
+\Upsilon_8\frac{1-\theta}{\theta}\beta T\Bigg] \notag \\
& \quad 
+\frac{\Upsilon_L\tilde{\Upsilon}_L}
     {\sum_{k=0}^{T-1}\phi_k}
\Bigg[2^{\frac{2}{p}-1}\Upsilon_7\sigma\theta^{1-\frac{1}{p}}T
+\Upsilon_5\beta T
\Bigg] +\sqrt{n}\,
\frac{\sum_{k=0}^{T-1}\phi_k^2}
     {\sum_{k=0}^{T-1}\phi_k}.
\end{align}
Consequently, the problem reduces to finding a lower bound on the right-hand side of~\eqref{eq:upper bound}. As shown in the following proposition, when $\sigma>0$, the rates established in Corollaries~\ref{cor:const-phi} and \ref{cor:poly-phi} are already tight: in the $p$-dependent setting, no choice of $\beta$, $\theta$, and $\{\phi_k\}$, even a joint one, yields a faster rate from \eqref{eq:upper bound}; in the $p$-independent setting, no choice of $\{\phi_k\}$ does once $\beta$ and $\theta$ are fixed as in Lemma~\ref{lemma:para_unknown}.

\begin{proposition}\label{prop:lower}
Under Assumptions~\ref{assump1} and \ref{assump2}, let $\{\phi_k\}_{k=0}^{T-1}$ be any positive nonincreasing sequence with $\phi_0\leq\phi_{\max}$.
\begin{enumerate}[label=(\alph*)]
\item ($p$-dependent setting) For any constants $\beta\in(0,\beta_{\max}]$ and $\theta\in(0,1]$, the right-hand side of \eqref{eq:upper bound} is no smaller than
\begin{equation}\label{eq:lower-p-dep}
2\big(\sqrt{n}\,\Upsilon_L\tilde{\Upsilon}_L\big)^{\frac12}
\min\bigg\{2^{\frac{3}{p}-2}\Upsilon_7\sigma,\;
\Big(\frac{2\Upsilon_0\Upsilon_1\Upsilon_8}{T}\Big)^{\frac{p-1}{3p-2}}\big(2^{\frac{2}{p}-1}\Upsilon_7\sigma\big)^{\frac{p}{3p-2}}\bigg\}^{\frac12}.
\end{equation}
\item ($p$-independent setting) For $\beta=T^{-\frac34}$ and $\theta=T^{-\frac12}$ as in Lemma~\ref{lemma:para_unknown} and all $T\geq\max\{1,\beta_{\max}^{-4/3}\}$, the right-hand side of \eqref{eq:upper bound} is no smaller than
\begin{equation}\label{eq:lower-p-indep}
2\big(\sqrt{n}\,\Upsilon_L\tilde{\Upsilon}_L\,2^{\frac{2}{p}-1}\Upsilon_7\sigma\big)^{\frac12}\,T^{-\frac{p-1}{4p}}.
\end{equation}
\end{enumerate}
If $\sigma>0$, then for all sufficiently large $T$, the minimum in \eqref{eq:lower-p-dep} is attained by its second term, so the lower bounds in (a) and (b) are of order $T^{-\frac{p-1}{6p-4}}$ and $T^{-\frac{p-1}{4p}}$, respectively.
\end{proposition}

\begin{proof}
Let $\mathcal{R}=\frac{\Upsilon_0\Upsilon_1}{\beta} +\frac{\Upsilon_7\sigma}{\theta} +\Upsilon_8\frac{1-\theta}{\theta}\beta T + 2^{\frac{2}{p}-1}\Upsilon_7\sigma\theta^{1-\frac{1}{p}}T +\Upsilon_5\beta T$. By the Cauchy--Schwarz inequality, $\sum_{k=0}^{T-1}\phi_k^2\geq\frac{1}{T}(\sum_{k=0}^{T-1}\phi_k)^2$. Applying $a/x+bx\geq2\sqrt{ab}$ for $a,b,x>0$, we find that the right-hand side of \eqref{eq:upper bound} is no smaller than
\begin{equation}\label{eq:lower-step1}
\frac{\Upsilon_L\tilde{\Upsilon}_L\,\mathcal{R}}{\sum_{k=0}^{T-1}\phi_k}+\frac{\sqrt{n}}{T}\,\sum_{k=0}^{T-1}\phi_k
\;\geq\;2\Big(\frac{\sqrt{n}\,\Upsilon_L\tilde{\Upsilon}_L\,\mathcal{R}}{T}\Big)^{\frac12}.
\end{equation}
It therefore suffices to bound $\mathcal{R}/T$ from below in each setting.

(a) If $\theta\geq\frac12$, the fourth term of $\mathcal{R}$ alone gives
\begin{equation*}
\frac{\mathcal{R}}{T}\geq2^{\frac{2}{p}-1}\Upsilon_7\sigma\,\theta^{1-\frac{1}{p}}\geq2^{\frac{2}{p}-1}\Upsilon_7\sigma\cdot2^{\frac{1}{p}-1}=2^{\frac{3}{p}-2}\Upsilon_7\sigma.
\end{equation*}
If $\theta<\frac12$, then $(1-\theta)/\theta\geq1/(2\theta)$. Keeping the first, third, and fourth terms of $\mathcal{R}$ and minimizing over $\beta$, we obtain
\begin{equation*}
\frac{\mathcal{R}}{T}\geq\frac{\Upsilon_0\Upsilon_1}{\beta T}+\frac{\Upsilon_8\beta}{2\theta}+2^{\frac{2}{p}-1}\Upsilon_7\sigma\,\theta^{1-\frac{1}{p}}
\geq\Big(\frac{2\Upsilon_0\Upsilon_1\Upsilon_8}{T}\Big)^{\frac12}\theta^{-\frac12}+2^{\frac{2}{p}-1}\Upsilon_7\sigma\,\theta^{1-\frac{1}{p}}.
\end{equation*}
Since $a+b\geq a^{w}b^{1-w}$ for $a,b\geq0$ and $w\in[0,1]$, choosing $w=\frac{2(p-1)}{3p-2}$, for which the powers of $\theta$ cancel, yields
\begin{equation*}
\frac{\mathcal{R}}{T}\geq\Big(\frac{2\Upsilon_0\Upsilon_1\Upsilon_8}{T}\Big)^{\frac{p-1}{3p-2}}\big(2^{\frac{2}{p}-1}\Upsilon_7\sigma\big)^{\frac{p}{3p-2}}.
\end{equation*}
Substituting the two cases into \eqref{eq:lower-step1} gives \eqref{eq:lower-p-dep}.

(b) The condition on $T$ guarantees $\beta\leq\beta_{\max}$. The fourth term of $\mathcal{R}$ alone gives $\mathcal{R}/T\geq2^{\frac{2}{p}-1}\Upsilon_7\sigma\,T^{-\frac{p-1}{2p}}$, and substituting this into \eqref{eq:lower-step1} gives \eqref{eq:lower-p-indep}.
\end{proof}

Proposition \ref{prop:lower} shows that the rates $\mathcal{O}(T^{-\frac{p-1}{6p-4}})$ and $\mathcal{O}(T^{-\frac{p-1}{4p}})$ derived in Corollaries~\ref{cor:const-phi} and \ref{cor:poly-phi} are tight for our analysis under the respective choices of $\beta$ and $\theta$. Since part (a) holds for every admissible $\beta$ and $\theta$, improving the $p$-dependent rate requires a change in the analysis itself (cf. Remark~\ref{remark:4.24}(d)). We note that Proposition \ref{prop:lower} concerns the guarantee \eqref{eq:upper bound} rather than the error of Algorithm~\ref{Alg:TR-IP-SSQP}. A lower bound on the latter would require constructing hard problem instances, which is beyond the scope~of~this~paper.

The choice $\beta=T^{-\frac34}$ and $\theta=T^{-\frac12}$ in the $p$-independent setting is the natural one. Suppose $\sigma>0$, $\beta=c_\beta T^{-b}$, and $\theta=c_\theta T^{-t}$ with $c_\beta,c_\theta,b,t$ independent of $p$. The five terms of $\mathcal{R}/T$ are then of order $T^{-(1-b)}$, $T^{-(1-t)}$, $T^{-(b-t)}$, $T^{-\frac{(p-1)t}{p}}$, and $T^{-b}$. At $p=2$, the right-hand side of \eqref{eq:upper bound} can attain the $p$-dependent rate $\mathcal{O}(T^{-\frac18})$ only if $1-b\geq\frac14$, $b-t\geq\frac14$, and $\frac{t}{2}\geq\frac14$, which forces $(b,t)=(\frac34,\frac12)$. Thus, the choice in Lemma~\ref{lemma:para_unknown} is the only $p$-independent choice of exponents that loses nothing in the bounded-variance case. Other $p$-independent choices trade off across values of $p$. For instance, we can show from \eqref{eq:upper bound}, following the proof of Corollary~\ref{cor:const-phi}, that $(b,t)=(\frac56,\frac23)$ yields the rate $\mathcal{O}(T^{-\min\{\frac{1}{12},\frac{p-1}{3p}\}})$, which is faster than $\mathcal{O}(T^{-\frac{p-1}{4p}})$ when $p<\frac32$ and slower when $p>\frac32$.

\begin{remark}\label{remark:4.24}
We discuss the above convergence rates in the following four aspects.

\noindent \textbf{(a) Choice of $a_{\phi}$.} The optimal choices of $a_{\phi}$ in Corollary~\ref{cor:poly-phi} take moderate values and depend on $p$. This is intuitive: the algorithm solves a barrier problem while driving the barrier parameter $\phi_k$ to zero, so the decay rate of $\phi_k$ must be carefully balanced. If $a_{\phi}$ is too large, $\phi_k$ decays too rapidly and the regularizing effect of the barrier degrades prematurely. If $a_{\phi}$ is too small, the barrier term persists for too long, slowing the convergence to the original problem. The dependence on $p$ is likewise natural: as  $p\to 1$ the noise becomes severely heavy-tailed, so $a_{\phi}$ should approach zero to slow the decay of $\phi_k$ and sustain the stabilizing effect of the interior-point barrier; as $p \to 2$ the noise becomes less heavy-tailed, so a larger $a_{\phi}$ is permissible, allowing $\phi_k$ to decay faster and the barrier problem~\eqref{BarrierProblem} to converge more quickly to the original Problem~\eqref{Intro_StoProb}. Consequently, the choice of $a_{\phi}$ depends on $p$, even though the parameters $\beta$ and $\theta$ can be selected independently of $p$.

\noindent \textbf{(b) Comparison with SGD-based methods.} The rates in Corollaries~\ref{cor:const-phi} and~\ref{cor:poly-phi} are slower than those of SGD-based methods \citep{Cutkosky2021High,Liu2025Nonconvex,Sun2025Revisiting}, namely $\mathcal{O}(T^{-\frac{p-1}{3p-2}})$ in the $p$-dependent setting and $\mathcal{O}(T^{-\frac{p-1}{2p}})$ in the $p$-independent setting. In both settings, our exponent is half of the SGD exponent. This gap is caused by the way the barrier parameter enters our analysis, not by the treatment of heavy-tailed noise. Indeed, fixing the barrier parameter $\phi_k=\phi$ independent of $T$, Lemma~\ref{lemma:4.19} gives $\frac{1}{T}\sum_{k=0}^{T-1}\mE[\|\nabla\L_{\phi}(\bx_k,\bs_k,\blambda_k,\btau_k)\|]\leq\frac{\Upsilon_L\Upsilon_9}{\phi}T^{-\frac{p-1}{3p-2}}$ and $\frac{1}{T}\sum_{k=0}^{T-1}\mE[\|\nabla\L_{\phi}(\bx_k,\bs_k,\blambda_k,\btau_k)\|]\leq\frac{\Upsilon_L\Upsilon_{10}}{\phi}T^{-\frac{p-1}{2p}}$ in the $p$-dependent and $p$-independent settings, respectively. Thus, Algorithm~\ref{Alg:TR-IP-SSQP} solves every fixed barrier problem at the SGD rates, matching \cite{Liu2025Nonconvex} and \cite{Huebler2024gradient}, respectively. When $p=2$ (the bounded-variance regime), both rates reduce to the minimax-optimal rate $\mathcal{O}(T^{-1/4})$ \citep{arjevani2023lower}. However, a fixed $\phi$ leaves the term $\sqrt{n}\phi$ in \eqref{eq30} and \eqref{eq31}, which does not vanish as $T\to\infty$. To converge to a KKT point of the original Problem~\eqref{Intro_StoProb}, $\phi$ has to shrink with $T$, and this costs the square root.

\noindent \textbf{(c) Noise-level dependence.} Despite the slower rate in terms of $T$, our analysis recovers the dependence on $\sigma$ established for SGD-based methods. For a fixed barrier problem in the $p$-dependent setting, the leading term in Lemma~\ref{lemma:para_known} scales as $\mathcal{O}(\sigma^{\frac{p}{3p-2}})$ in the noise level, matching the dependence in \cite{Liu2025Nonconvex}. In contrast, \cite{Sun2025Revisiting} obtains $\mathcal{O}(\sigma^{\frac{2p-2}{3p-2}})$, which, for $p<2$, is tighter when $\sigma>1$ but weaker when $\sigma<1$ (the two coincide at $p=2$). This difference stems from the underlying smoothness assumptions: Assumption~\ref{assump1} requires only Lipschitz continuity of the gradient, while \cite{Sun2025Revisiting} imposes an individual Lipschitz condition that additionally requires the gradient estimator to be bounded at initialization, implicitly restricting the noise to be light-tailed. For the KKT residual $\|V_k\|$ of the original problem, choosing $\alpha$ optimally for the leading term in Corollary~\ref{cor:const-phi} gives the dependence $\mathcal{O}(\sigma^{\frac{p}{6p-4}})$, again the square root of the barrier-problem dependence, and Proposition~\ref{prop:lower} shows that this dependence cannot be improved within our analysis.

\noindent \textbf{(d) Optimality of the convergence rates.} Proposition \ref{prop:lower} shows that, for $\sigma>0$ and within our analysis, the $p$-dependent rate cannot be improved by any choice of $\beta$, $\theta$, and $\{\phi_k\}$, even a joint one, and the $p$-independent rate cannot be improved by any choice of $\{\phi_k\}$ once $\beta$ and $\theta$ are fixed as in Lemma~\ref{lemma:para_unknown}. The bottleneck is the factor $\phi_k$ on the left-hand side of \eqref{lemma:4.9_conclusion}. It comes from the lower bound $\bs_k^{\min}\geq\phi_k/\tau^{\max}$, which enters through the factor $1/\|R_k\|$ in the auxiliary subproblem \eqref{eq:Sto_tangential_step_2}. As a result, the SGD-type error is divided by $\phi_k$, and balancing it against the barrier gap of order $\phi_k$ yields the square root. Whether such rates are optimal among all methods remains an open question. Indeed, the complexity of IPMs for nonconvex \textit{deterministic} optimization is itself far less well understood than that of unconstrained methods. Stochastic IPMs with deterministic constraints have only asymptotic guarantees \citep{Curtis2026single,Fang2026Trust}; and the existing finite-sample guarantee of \citet[Theorem~8]{Usmanova2024Log} for noisy inequality constraints requires feasible iterates, sub-Gaussian noise, and accuracy-dependent batch sizes, and thus does not cover our setting.
\end{remark}

\section{Numerical Experiments}\label{sec:5}

In this section, we evaluate the empirical performance of Algorithm~\ref{Alg:TR-IP-SSQP} on a subset of nonlinear optimization problems from the CUTEst collection \citep{Gould2014CUTEst}. We select all problems that satisfy five criteria: (1) a non-constant objective with inequality or bound constraints, (2) dimension $d < 1000$, (3) no infeasible constraints, (4) no network constraints, and (5) fewer constraints than variables. This selection yields 37 test problems.

\subsection{Algorithm setup}\label{sec:5.1}

At the $k$-th iteration, TR-IP-SSQP constructs the estimates $\barg_k,\bar{c}_k,\bar{h}_k,\bar{G}_k,\bar{J}_k$ using a single sample for each quantity. We set the algorithm parameters to $\bar\mu_{-1}=\zeta=\tilde{\zeta}=1$, $\rho=1.5$, $\omega=0.5$, $\epsilon_s=0.9$, and $\kappa_{fcd}=1$. We also set $\kappa_{\nabla f}=\kappa_c=\kappa_h=\kappa_G=\kappa_J=10^3$. Because trust-region subproblems accommodate indefinite Hessian approximations, we test four choices of $\bar H_k$:
\begin{enumerate}
\item Identity matrix (Id). A standard baseline in the SSQP literature \citep{Berahas2021Sequential,Na2022adaptive,Na2023Inequality}.
\item Symmetric rank-one (SR1) update. From $\barH_{0}=I$, we update $\barH_k$ for $k\geq 1$ via
\begin{equation}\label{eq:secant}
\barH_{k}=\barH_{k-1}+\frac{(\boldsymbol{y}_{k-1}-\barH_{k-1}\Delta\bx_{k-1})(\boldsymbol{y}_{k-1}-\barH_{k-1}\Delta\bx_{k-1})^{\top}}{(\boldsymbol{y}_{k-1}-\barH_{k-1}\Delta\bx_{k-1})^{\top}\Delta\bx_{k-1}},
\end{equation}
where $\boldsymbol{y}_{k-1}=\bar{\nabla}_{\bx}\L_{k}-\bar{\nabla}_{\bx}\L_{k-1}$ and $\Delta\bx_{k-1}=\bx_{k}-\bx_{k-1}$.
\item Estimated Hessian (EstH).  At iteration $k$, we estimate the objective Hessian $\bar{\nabla}^2f_k$ and constraint Hessians $\bar{\nabla}^2c_k^{(i)}$ and $\bar{\nabla}^2h_k^{(i)}$ from a single sample and set $\barH_k=\bar{\nabla}_{\bx}^2\L_k=\bar{\nabla}^2f_k+\sum_{i=1}^m \bar{\blambda}_k^{(i)}\bar{\nabla}^2 c^{(i)}_k +  \sum_{i=1}^n \btau_k^{(i)}\bar{\nabla}^2 h^{(i)}_k$, where $\btau_k=\phi_kS_k^{-1}\boldsymbol{e}$ and $\bar{\blambda}_k=-[\bar G_k\bar G_k^{\top}]^{-1}\bar G_k\bigl(\barg_k + \bar J_k^{\top}\btau_k\bigr)$.
\item Averaged Hessian (AveH). At iteration $k$, we compute individual Hessian estimates as in EstH and average over the trailing $\min\{50,k+1\}$ iterates: $\barH_k=\frac{1}{\min\{50,k+1\}}\sum_{j=\max\{0,k-49\}}^{k}\bar{\nabla}_{\bx}^2\L_j$.
\end{enumerate}

Assumption~\ref{assump1} requires $\|\bar H_k\|\le\kappa_H$. While this holds automatically for Id, the other three constructions can exceed this bound under heavy-tailed noise. We therefore rescale each Hessian approximation via $\bar H_k\leftarrow\bar H_k\cdot\min\{1,\,\kappa_H /\|\bar H_k\|_F\}$ with $\kappa_H =10^3$, which takes $\cO(d^2)$ operations and guarantees $\|\bar H_k\|\le\|\bar H_k\|_F\le\kappa_H$.

\setlength{\subfigtopskip}{0pt}
\setlength{\subfigcapskip}{-2pt}
\setlength{\subfigbottomskip}{1pt}
\setlength{\intextsep}{8pt}
\captionsetup{skip=2pt,belowskip=0pt}
\begin{figure}[t]
\centering
\subfigure[$t$-distribution]{\includegraphics[width=0.34\linewidth]{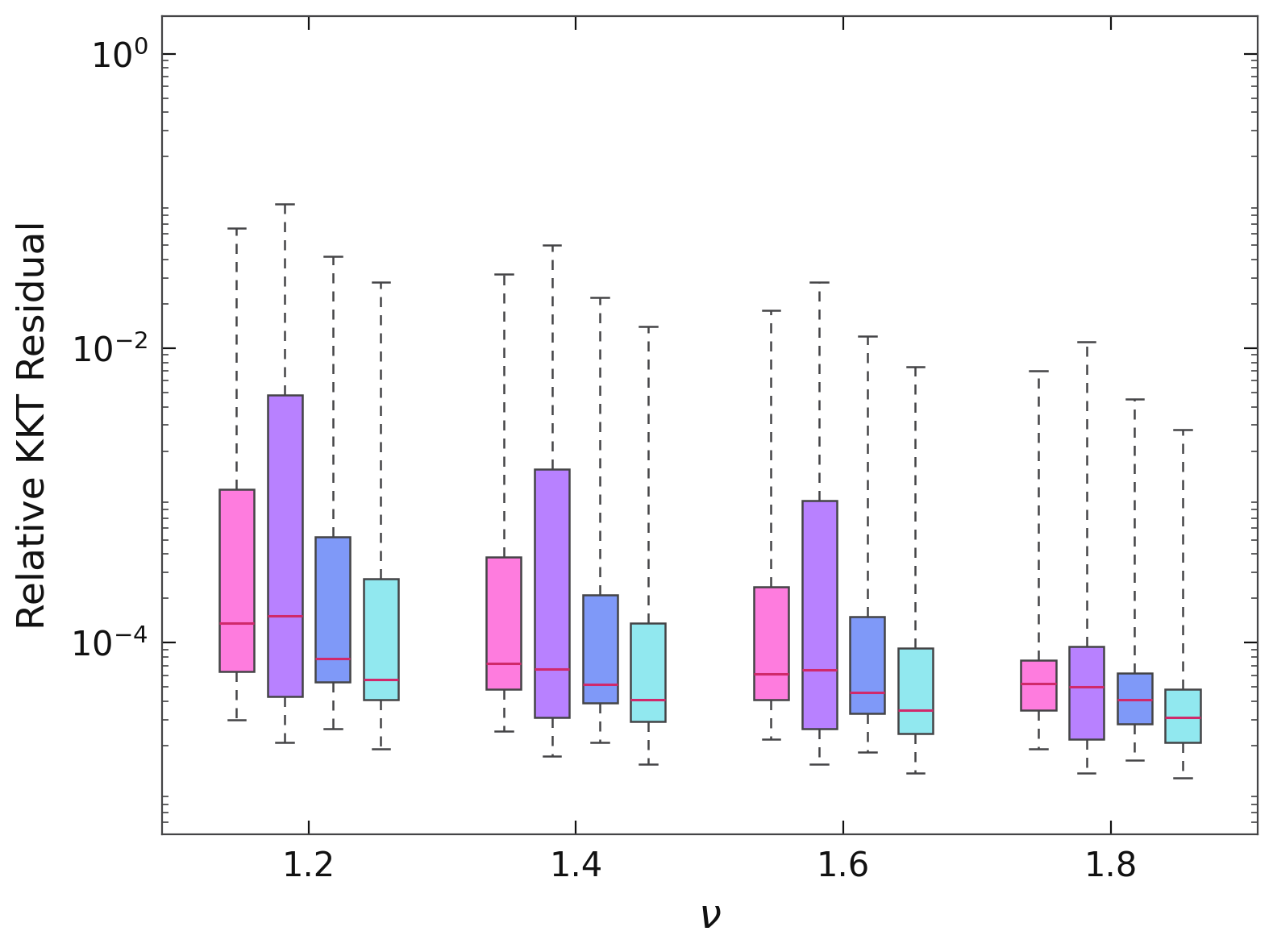}}\hspace{3pt}%
\subfigure[Pareto distribution]{\includegraphics[width=0.34\linewidth]{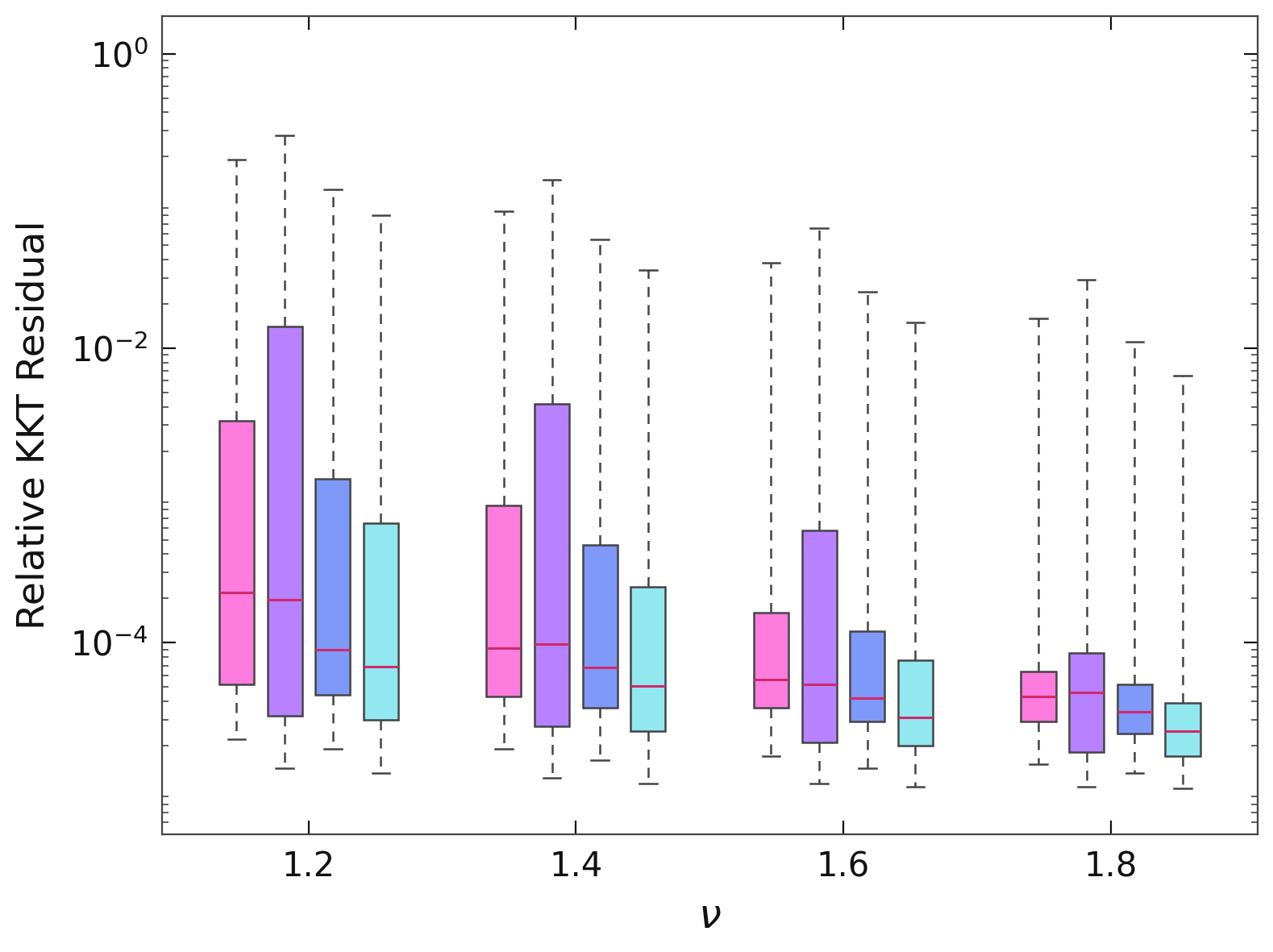}}\\
\includegraphics[width=0.68\linewidth]{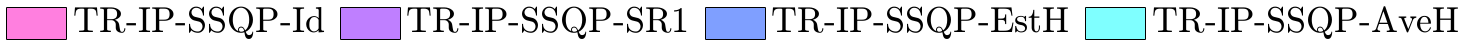}
\caption{Relative KKT residual boxplots of TR-IP-SSQP under Student-$t$ and Pareto noise, respectively. Each box represents one Hessian construction.}
\label{fig:cutest1}  	
\end{figure}

\begin{figure}[t]
\centering
\subfigure[$\nu=1.2$]{\includegraphics[width=0.32\linewidth]{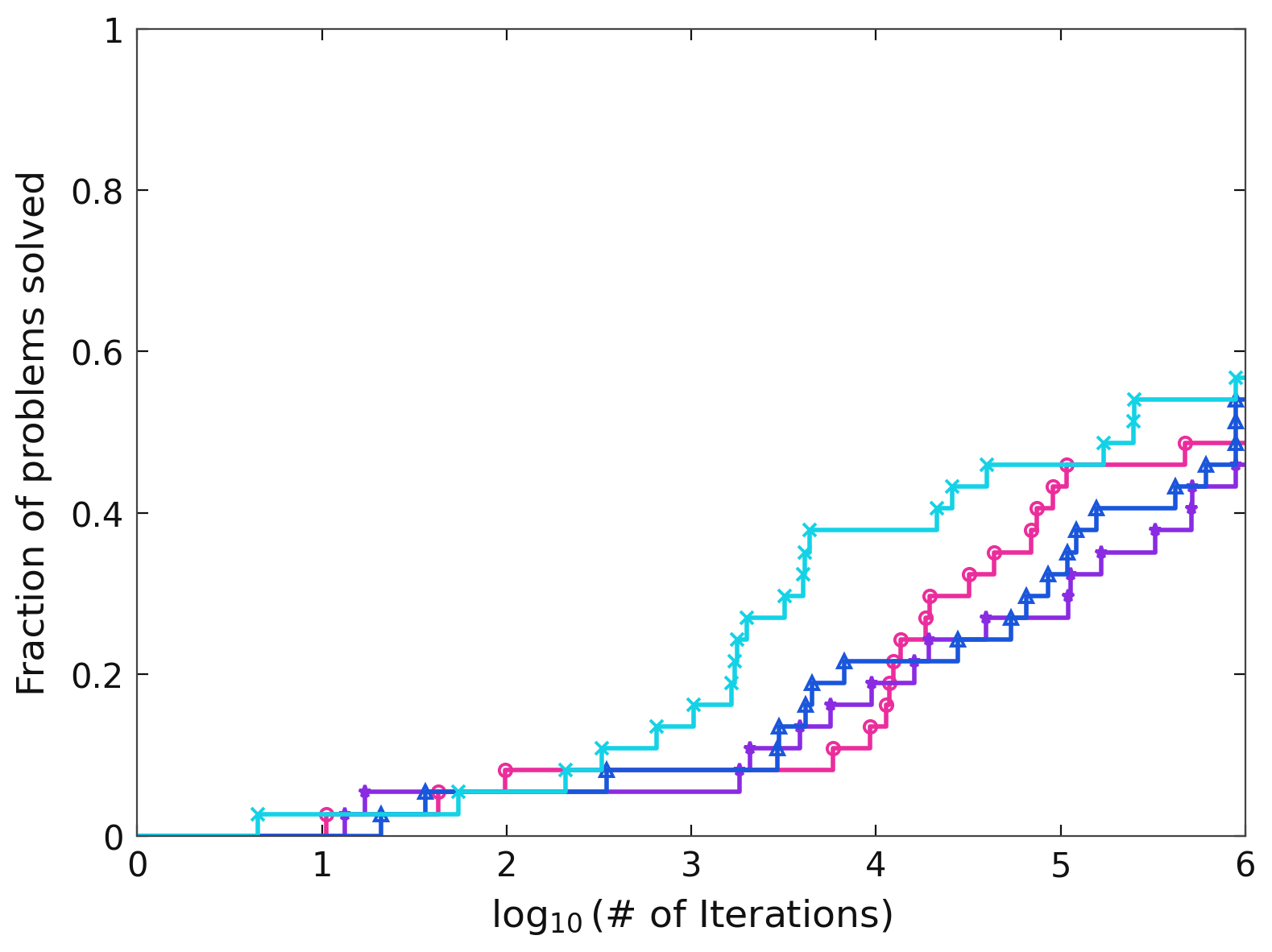}}\hspace{3pt}%
\subfigure[$\nu=1.4$]{\includegraphics[width=0.32\linewidth]{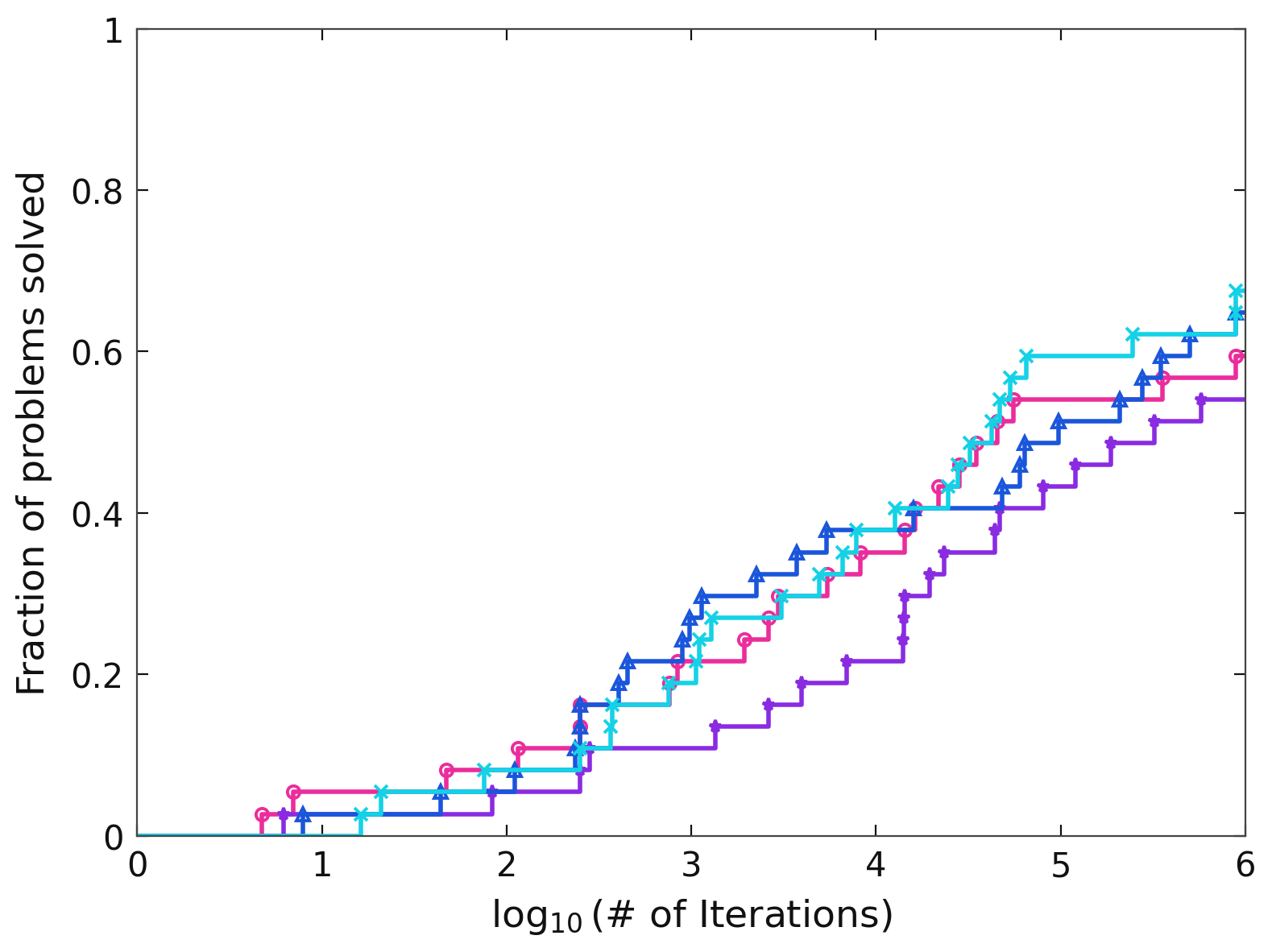}}\\
\subfigure[$\nu=1.6$]{\includegraphics[width=0.32\linewidth]{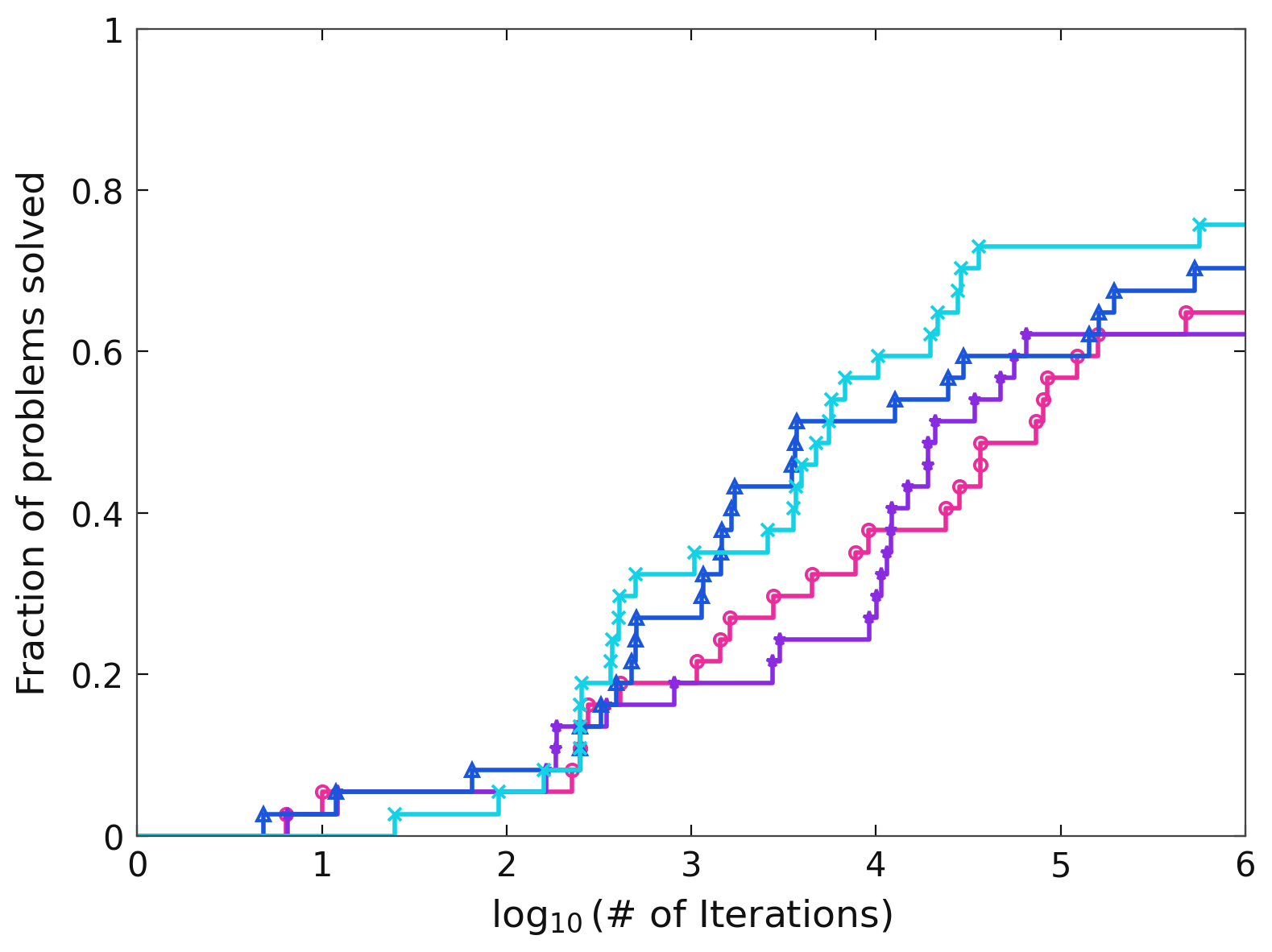}}\hspace{3pt}%
\subfigure[$\nu=1.8$]{\includegraphics[width=0.32\linewidth]{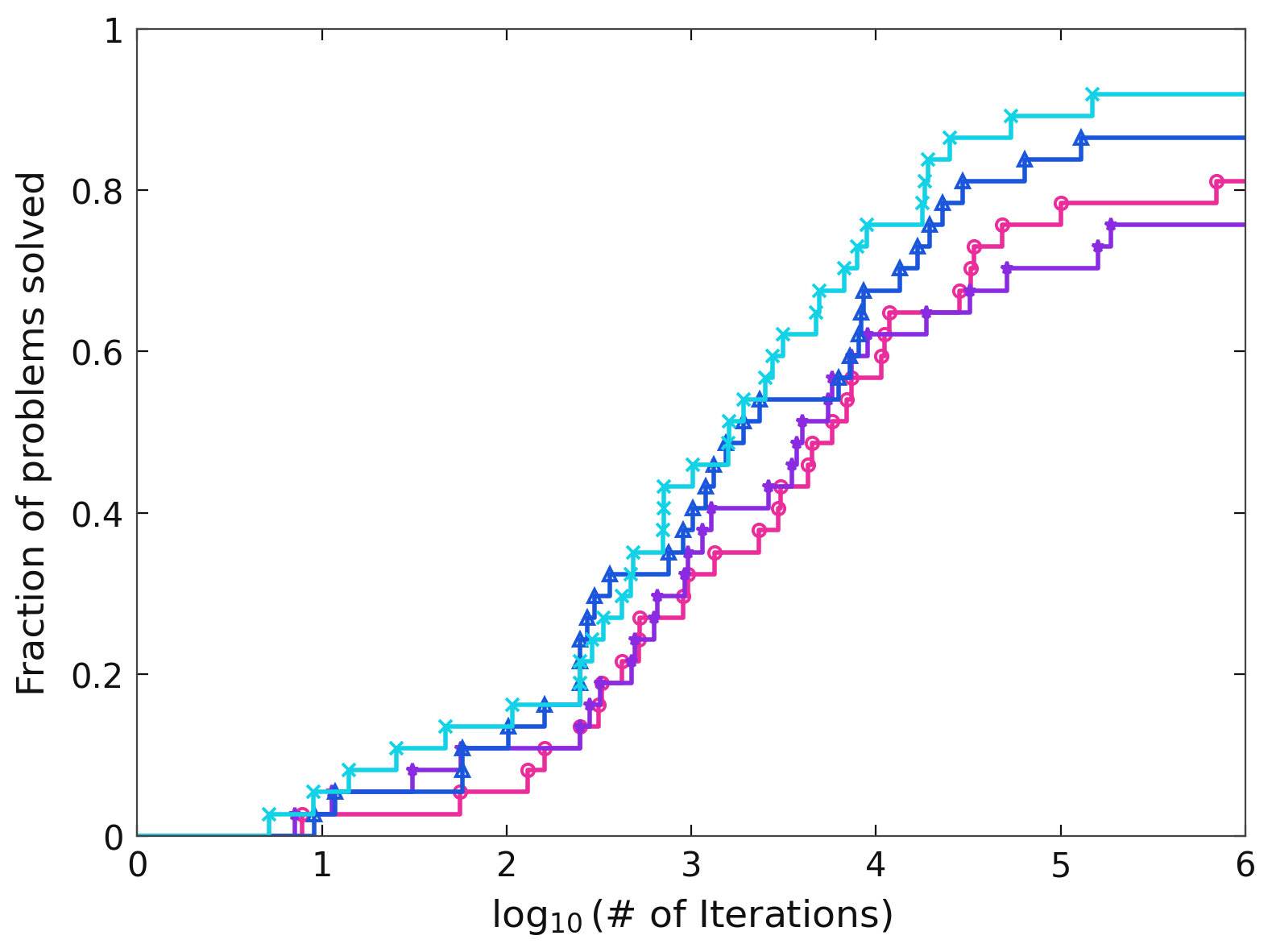}}\\
\includegraphics[width=0.66\linewidth]{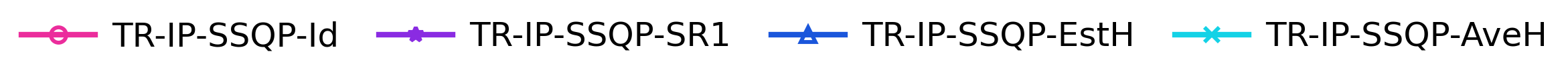}
\caption{Fraction of problems solved by TR-IP-SSQP under Student-$t$ noise. Each trajectory represents one Hessian construction.}
\label{fig:cutest2}  
\end{figure}

\begin{figure}[t]
\centering
\subfigure[$\nu=1.2$]{\includegraphics[width=0.32\linewidth]{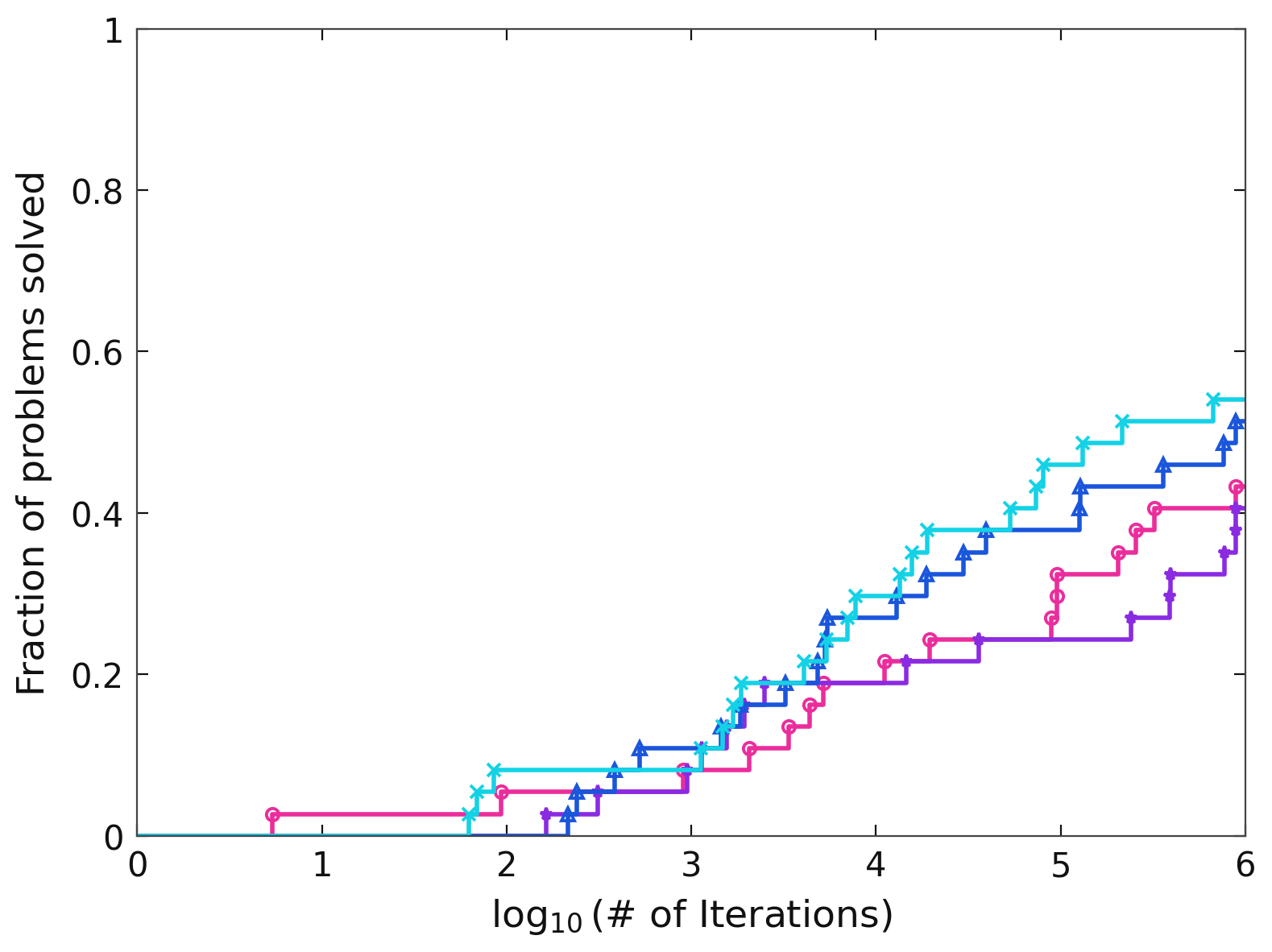}}\hspace{3pt}%
\subfigure[$\nu=1.4$]{\includegraphics[width=0.32\linewidth]{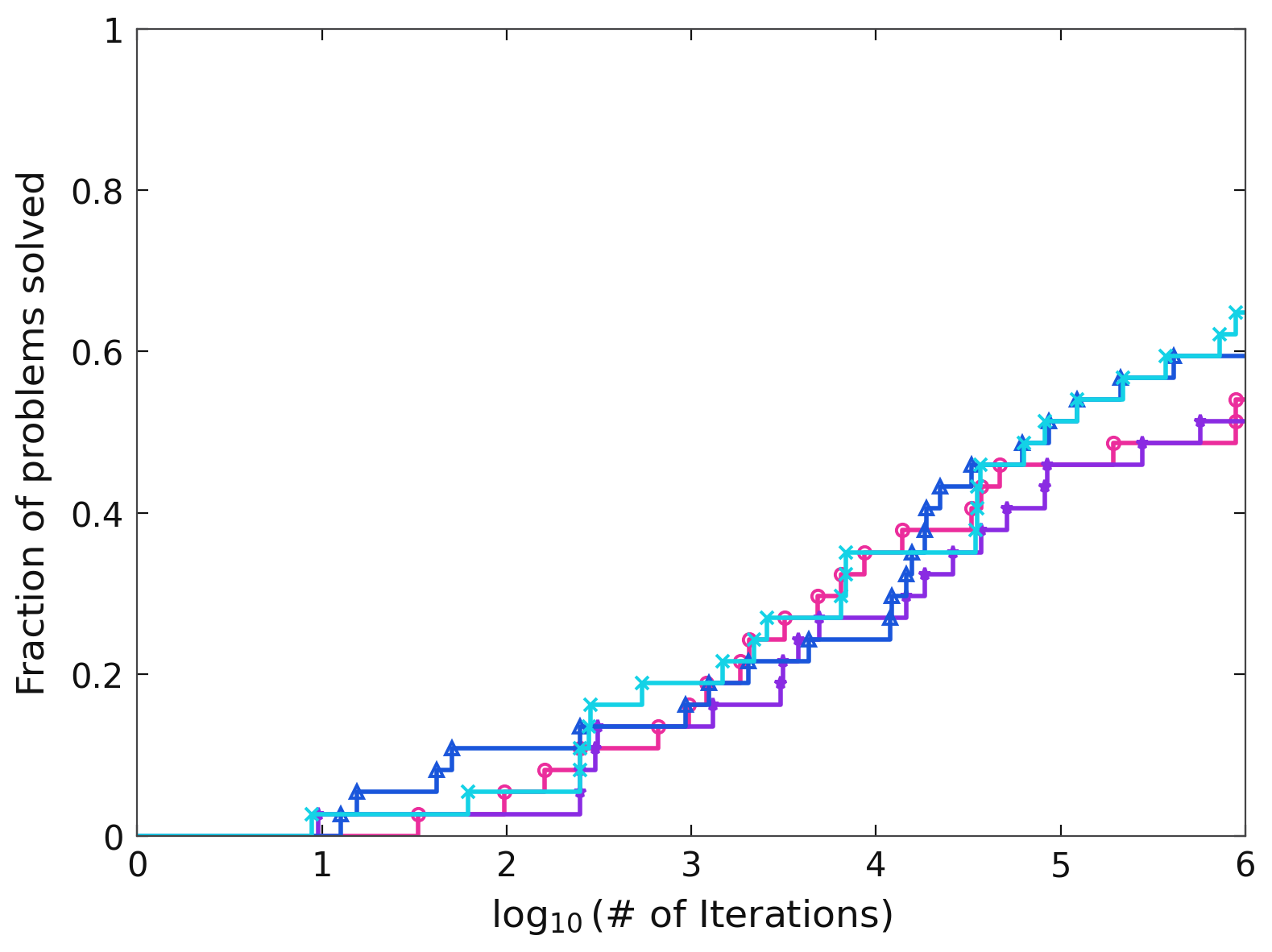}}\\
\subfigure[$\nu=1.6$]{\includegraphics[width=0.32\linewidth]{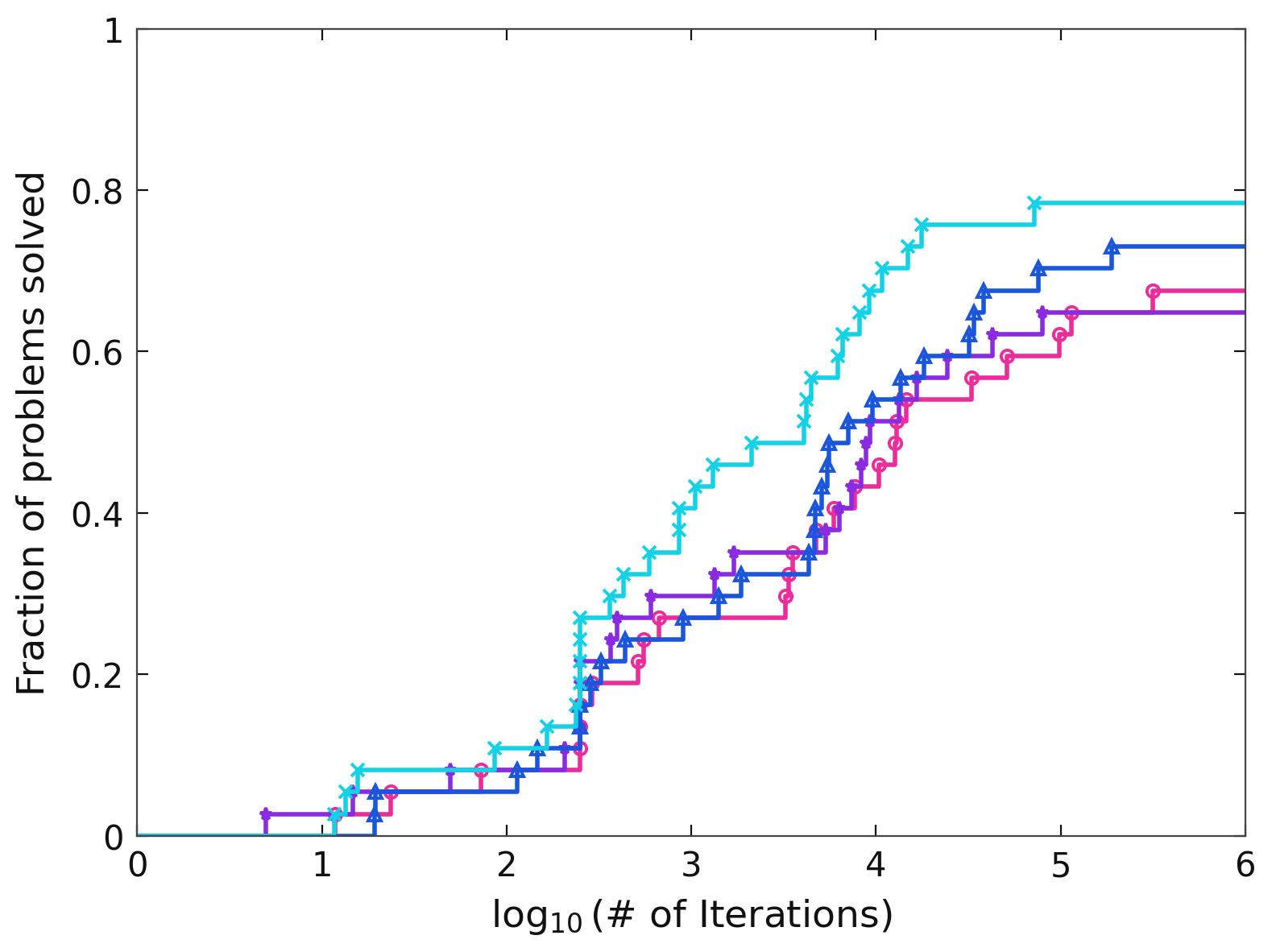}}\hspace{3pt}%
\subfigure[$\nu=1.8$]{\includegraphics[width=0.32\linewidth]{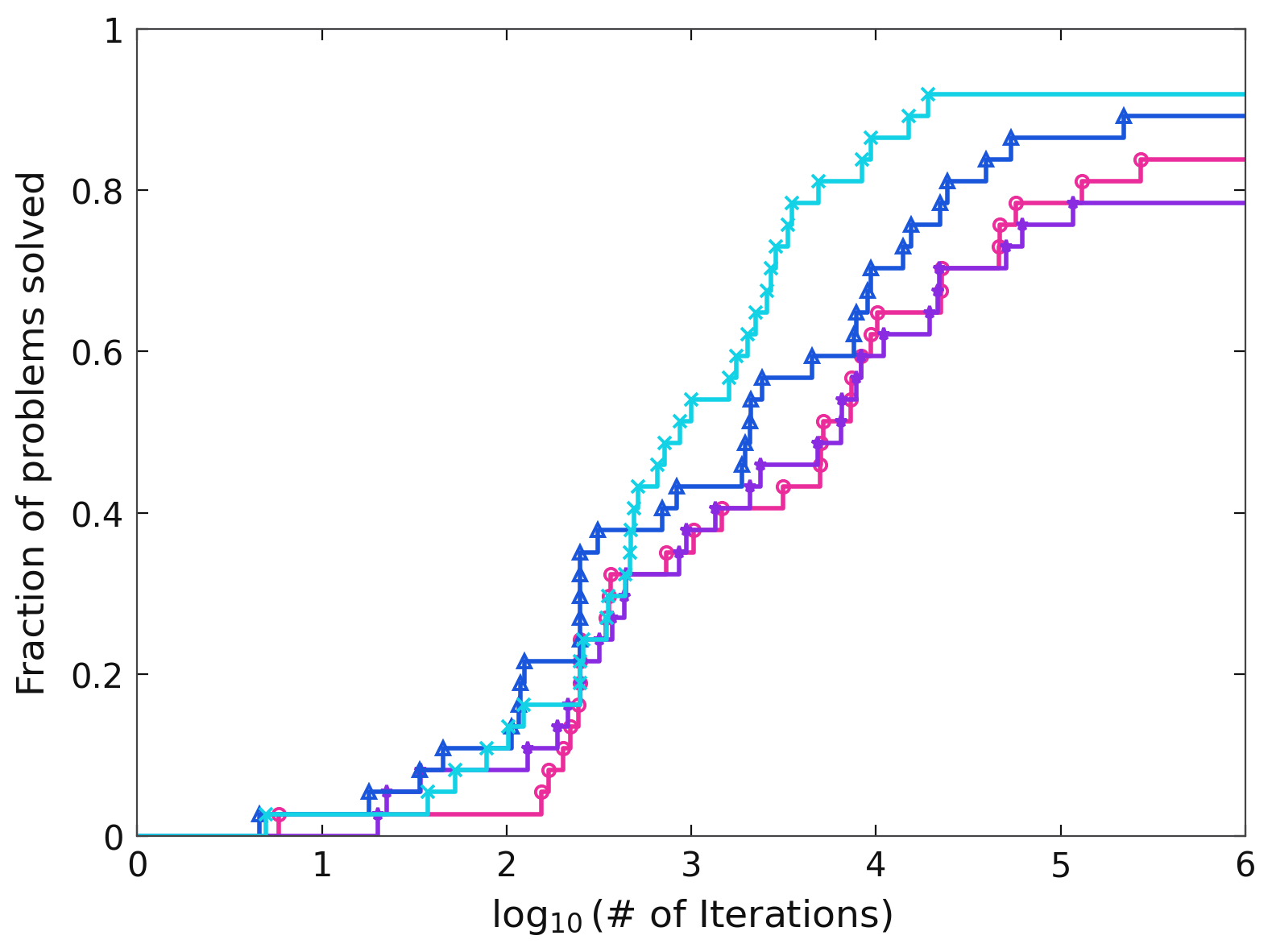}}\\
\includegraphics[width=0.66\linewidth]{Figures/legend.png}
\caption{Fraction of problems solved by TR-IP-SSQP under Pareto noise. Each trajectory represents one Hessian construction.}
\label{fig:cutest3}  
\end{figure}

We estimate the Lipschitz constants $L_{\nabla f,k}$, $L_{G,k}$, and $L_{J,k}$ at each iteration via local finite differences following \cite{Berahas2021Sequential}. With $\kappa_{fcd} = 1$, the tangential step is computed by one step of the projected conjugate gradient method.

We initialize $\bx_0$ at the default starting points provided by CUTEst and set each entry of $\bs_0$ to the absolute value of an independent standard normal random variable. Within each trial, we use the same initial slack vector for all four Hessian variants. Stochastic oracle outputs are generated by adding entrywise independent noise (denoted by $\texttt{rand}$) to the deterministic CUTEst evaluations, drawn from either (i) a Student-$t$ distribution or (ii) a Pareto distribution, where $\nu \in \{1.2, 1.4, 1.6, 1.8\}$ denotes the degrees of freedom or the Pareto shape parameter, respectively, that is, the tail index of the noise. Therefore, noise drawn from either distribution has bounded \mbox{$p$-th} moment for any $p<\nu$.  For the $t$-distribution, we generate $[\barg_k]_j= [\nabla f_k]_j + \varsigma \cdot \texttt{rand}$, $[\bar c_k]_j = [ c_k]_j + \varsigma \cdot \texttt{rand}$, $[\bar h_k]_j = [ h_k]_j + \varsigma \cdot \texttt{rand}$, $[\bar G_k]_{j,l} = [ G_k]_{j,l} + \varsigma \cdot \texttt{rand}$, and $[\bar J_k]_{j,l} = [ J_k]_{j,l} + \varsigma \cdot \texttt{rand}$, where $\varsigma>0$ is the noise scale, and $[\cdot]_j$ and $[\cdot]_{j,l}$ denote the $j$-th entry of a vector and the $(j,l)$-th entry of a matrix. When EstH and AveH are used, we generate objective and constraint Hessian estimates as
$[\bar{\nabla}^2 f_k]_{j,l} = [\nabla^2 f_k]_{j,l} + \varsigma \cdot \texttt{rand}$, $[\bar{\nabla}^2 c_k^{(i)}]_{j,l} = [\nabla^2 c_k^{(i)}]_{j,l} + \varsigma \cdot \texttt{rand}$, and $[\bar{\nabla}^2 h_k^{(i)}]_{j,l} = [\nabla^2 h_k^{(i)}]_{j,l} + \varsigma \cdot \texttt{rand}$ for $j\geq l$, so the estimates remain symmetric. For the Pareto distribution, $\texttt{rand}$ is drawn from a Pareto distribution with shape $\nu$ and minimum value $1$ and multiplied by an independent Rademacher variable (taking the values $\pm1$ with probability $0.5$ each), so that the additive noise is symmetric around zero. Throughout all experiments, we fix $\varsigma=10^{-1}$. 

We set $\beta_k,\theta_k,\phi_k$ as in \eqref{parameters1} with $\beta_0=\theta_0=\phi_0=1$, $a_{\beta}=0.9$, $a_{\theta}=0.7$, and $a_{\phi} = 0.03$, which satisfies the conditions in \eqref{parameters2} for every $p<\nu$ sufficiently close to $\nu$, for each of the four values of $\nu$. At each iteration, we monitor the relative KKT residual
\begin{equation*}
\text{Relative KKT Residual} = \frac{\|V_k\|}{\max\{\|V_0\|,1\}},
\end{equation*}
where $V_k$ is defined in \eqref{def:KKT}, and terminate a run once $\text{Relative KKT Residual}\leq 10^{-4}$ or $k \geq 10^6$. All experiments are repeated over 5 independent trials.

\subsection{Experimental results}\label{sec:5.2}

Figure~\ref{fig:cutest1} summarizes the final relative KKT residuals across all test problems, where we report each problem's arithmetic mean of its final relative KKT residuals across the 5 trials (including unsolved runs that reach $k = 10^6$), while Figures~\ref{fig:cutest2} and \ref{fig:cutest3} display the corresponding fraction of solved problems under Student-$t$ and Pareto noise, where each curve plots the fraction of the 37 problems whose mean iteration count to reach $\text{Relative KKT Residual} \le 10^{-4}$ is at most $k$ (so each solved problem contributes a step of $1/37$). Across both noise families, $\nu$ has a pronounced effect on the fraction of problems solved within $10^6$ iterations, rising from $41\%$--$57\%$ at $\nu = 1.2$ to $76\%$--$92\%$ at $\nu = 1.8$. This progression aligns with our non-asymptotic rates $\mathcal{O}(T^{-\frac{p-1}{6p-4}})$ and $\mathcal{O}(T^{-\frac{p-1}{4p}})$ (for $p < \nu$), which decay very slowly when $p$ is close to $1$ and accelerate as $p$ approaches $2$.

Within each noise regime, incorporating curvature information using stochastic Hessian estimates slightly improves practical performance, while the quasi-Newton method underperforms the other Hessian variants. In particular, AveH and EstH solve more problems within the iteration budget than Id in every setting, although the margin is only two to four of the 37 problems. Comparing the two stochastic Hessian schemes, AveH solves more problems than EstH in every setting: averaging curvature estimates over a sliding window dampens isolated heavy-tailed noise that can occasionally perturb the single-sample estimates in EstH. By contrast, SR1 solves the fewest problems in every setting and has the widest spread of final relative KKT residuals (the highest upper quartiles in Figure~\ref{fig:cutest1}), although its medians are close to those of Id. A possible explanation is that in \eqref{eq:secant}, the secant update takes the difference of consecutive noisy Lagrangian gradients and thus amplifies the effect brought by the heavy-tailed noise, leading to poor curvature information.

Comparing the two panels of Figure~\ref{fig:cutest1}, as well as Figure~\ref{fig:cutest2} against Figure~\ref{fig:cutest3}, we observe that the algorithm performance is broadly consistent under Student-$t$ and Pareto noise. Although Pareto noise induces wider upper-tail residual spreads, most visibly at $\nu=1.2$ and $1.4$, the relative ordering of the four Hessian choices remains largely unchanged. Overall, these results show that TR-IP-SSQP remains reliable across different heavy-tailed noise distributions under a single-sample regime.

\section{Conclusion}\label{sec:6}

We proposed a trust-region interior-point stochastic sequential quadratic programming (TR-IP-SSQP) method to solve optimization problems with stochastic objectives and nonlinear equality and inequality expectation constraints. To handle inequality constraints, we incorporated an interior-point method in the relaxed-feasibility framework. Our method allows the stochastic estimates to exhibit heavy-tailed noise and requires only bounded $p$-th moments for some $p \in (1, 2]$. To address this challenging noise regime, the proposed method combines momentum-based stochastic estimators 
with a normalization technique adapted to the trust-region SSQP setting. 
Under standard assumptions, we established a liminf-type almost-sure convergence guarantee and analyzed the convergence rate of the proposed algorithm. We demonstrated the practical performance of our method on a subset of problems from the CUTEst test set.

\vspace{-4pt}
\section*{Use of AI Tools}

All ideas, algorithms, theoretical results, and proofs were developed solely by the authors before substantial advances in AI capabilities in mathematical reasoning. ChatGPT 6.3 Astra and Claude Fable 5.2 were used only to polish and proofread text written by the authors and to assist in designing numerical experiments. The authors reviewed all suggested changes and take full responsibility for the content of the~article.

\setlength{\bibsep}{7pt plus 3pt minus 2pt}
\bibliographystyle{my-plainnat}
\bibliography{ref}

\appendix

\numberwithin{equation}{section}
\numberwithin{theorem}{section}
\makeatletter
\def\@seccntformat#1{\appendixname\ \csname the#1\endcsname. \;}
\makeatother

\section{Proofs of Lemmas}

\subsection{Proof of Lemma~\ref{lemma:diff_ared_pred_wo_corr_step1}}\label{proof_lemma:diff_ared_pred_wo_corr_step1}

\begin{proof}
In this proof, we use the equivalent expression for $\text{Pred}_k$ in \eqref{def:Pred_k2}. We have
\begin{align*}
\L_{\barmu_k,\phi_k}^{k+1} & -\L_{\barmu_k,\phi_k}^{k}-\text{Pred}_k 
= f_{k+1}-f_k-\widehat{g}_k^{\top}\Delta\bx_k-\frac{1}{2}\Delta\bx_k^{\top}\barH_k\Delta\bx_k \\
& \quad -\phi_k\left\{\sum_{i=1}^{n}\ln(\bs_{k+1}^{(i)})-\sum_{i=1}^{n}\ln(\bs_k^{(i)})-\boldsymbol{e}^{\top}S_k^{-1}\Delta\bs_k + \frac{1}{2}\Delta\bs_k^{\top}S_k^{-2}\Delta\bs_k\right\} + \barmu_{k} \|(c_{k+1} ; h_{k+1}+\bs_{k+1})\|\\
& \quad  -\barmu_{k} \|(c_k ; h_k+\bs_k)\|  +\barmu_{k}\left\{\|(\widehat{c}_k ; \widehat{h}_k +\bs_k)\| - \|(\widehat{c}_k + \widehat{G}_k\Delta\bx_k ; \widehat{h}_k +\bs_k + \widehat{J}_k\Delta\bx_k+\Delta\bs_k)\| \right\}.
\end{align*} 
Noticing that $\boldsymbol{e}^{\top}S_k^{-1}\Delta\bs_k = \sum_{i=1}^n \frac{\Delta\bs_k^{(i)}}{\bs_k^{(i)}} $ and $\Delta\bs_k^{\top}S_k^{-2}\Delta\bs_k = \sum_{i=1}^n ( \frac{\Delta\bs_k^{(i)}}{\bs_k^{(i)}})^2$, we have
\begin{align}\label{nequ:1}
\hskip-0.3cm \L_{\barmu_k,\phi_k}^{k+1} & - \L_{\barmu_k,\phi_k}^{k}-\text{Pred}_k \leq f_{k+1}-f_k-\widehat{g}_k^{\top}\Delta\bx_k-\frac{1}{2}\Delta\bx_k^{\top}\barH_k\Delta\bx_k \nonumber\\ 
& \quad+\phi_k\sum_{i=1}^n \left| \ln(\bs_{k+1}^{(i)})-\ln(\bs_k^{(i)})-\frac{\Delta\bs_k^{(i)}}{\bs_k^{(i)}}+\frac{1}{2}\left(\frac{\Delta\bs_k^{(i)}}{\bs_k^{(i)}}\right)^2 \right| +\barmu_{k} \|(c_{k+1} ; h_{k+1}+\bs_{k+1})\| \nonumber\\
& \quad  -\barmu_{k} \|(c_k ; h_k+\bs_k)\| +\barmu_{k}\left\{\|(\widehat{c}_k ; \widehat{h}_k +\bs_k)\| - \|(\widehat{c}_k + \widehat{G}_k\Delta\bx_k ; \widehat{h}_k +\bs_k + \widehat{J}_k\Delta\bx_k+\Delta\bs_k)\| \right\}.
\end{align} 
By the Taylor expansion of $f(\bx)$, the Lipschitz continuity of $\nabla f(\bx)$ (Assumption~\ref{assump1}), and the Cauchy--Schwarz inequality, we have
\begin{equation}\label{component1}
f_{k+1}-f_k-\widehat{g}_k^{\top}\Delta\bx_k -\frac{1}{2}\Delta\bx_k^{\top}\barH_k\Delta\bx_k 
\leq \|\nabla f_k-\widehat{g}_k\| \|\Delta\bx_k\| +\frac{1}{2}(L_{\nabla f,k}+\|\barH_k\|)\|\Delta\bx_k\|^2.   
\end{equation}
To analyze the constraint violation, we note that Assumption~\ref{assump1} implies
\begin{equation*}
c_{k+1}  = c_k + G_k \Delta\bx_k + \boldsymbol{r}_{c,k} \quad\text{and}\quad
h_{k+1}  = h_k + J_k \Delta\bx_k +\boldsymbol{r}_{h,k},
\end{equation*}
where $\|\boldsymbol{r}_{c,k}\| \le \frac{1}{2} L_{G,k} \|\Delta \boldsymbol{x}_k\|^2$ and  $\|\boldsymbol{r}_{h,k}\| \le \frac{1}{2} L_{J,k} \|\Delta \boldsymbol{x}_k\|^2$. 
Then, as $\bs_{k+1} = \bs_k + \Delta\bs_k$, we have
\begin{align*}
\begin{pmatrix} c_{k+1} \\ h_{k+1} + \boldsymbol{s}_{k+1} \end{pmatrix} & = \begin{pmatrix} c_k + G_k \Delta \boldsymbol{x}_k + \boldsymbol{r}_{c,k} \\ h_k + J_k \Delta \boldsymbol{x}_k + \boldsymbol{r}_{h,k} + \boldsymbol{s}_k + \Delta \boldsymbol{s}_k \end{pmatrix} = \begin{pmatrix} c_k \\ h_k + \boldsymbol{s}_k \end{pmatrix} + \begin{pmatrix} G_k \Delta \boldsymbol{x}_k \\ J_k \Delta \boldsymbol{x}_k + \Delta \boldsymbol{s}_k \end{pmatrix} + \begin{pmatrix} \boldsymbol{r}_{c,k} \\ \boldsymbol{r}_{h,k} \end{pmatrix}.    
\end{align*}
With $\bd_k=(\Delta\bx_k;\Delta\bs_k)$ and with $\vartheta_k$, $A_k$ defined in \eqref{def:true_KKT_measure}, this implies $\vartheta_{k+1} = \vartheta_k + A_k \bd_k + (\boldsymbol{r}_{c,k} ; \boldsymbol{r}_{h,k}) $, which further leads to
\begin{equation*}
\| \vartheta_{k+1} \| \leq \| \vartheta_k  + A_k \bd_k \| + \| (\boldsymbol{r}_{c,k} ; \boldsymbol{r}_{h,k}) \| \leq  \| \vartheta_k  + A_k \bd_k \| + \|\boldsymbol{r}_{c,k}\| + \|\boldsymbol{r}_{h,k}\| \leq \| \vartheta_k  + A_k \bd_k \| + \frac{L_{G,k}+L_{J,k}}{2} \|\Delta\bx_k\|^2.
\end{equation*}
Since $\|\Delta\bx_k\| \leq \Delta_k$, we have
\begin{align*}
\|(c_{k+1} ; h_{k+1}+\bs_{k+1})\| - \|(c_k ; h_k+\bs_k)\| = \|\vartheta_{k+1}\| - \|\vartheta_k\|  \leq \|\vartheta_k + A_k  \bd_k \| - \|\vartheta_k\| + \frac{L_{G,k}+L_{J,k}}{2}\Delta_k^2.     
\end{align*}
Combining the above display with $ \bd_k = \bargamma_k \bv_k + \bt_k$ leads to
\begin{align}\label{eq8}
& \|(c_{k+1} ; h_{k+1}+\bs_{k+1})\| - \|(c_k ; h_k+\bs_k)\|  \notag \\
& \leq \|\vartheta_k + \bargamma_k A_k \bv_k + A_k \bt_k \| - \|\vartheta_k\| + \frac{L_{G,k}+L_{J,k}}{2}\Delta_k^2  \notag \\
& = \|(1-\bargamma_k)\vartheta_k + \bargamma_k(\vartheta_k + A_k \bv_k) + A_k \bt_k \| - \|\vartheta_k\| + \frac{L_{G,k}+L_{J,k}}{2}\Delta_k^2  \notag \\
& \leq (1-\bargamma_k)\|\vartheta_k\| + \bargamma_k \|\vartheta_k + A_k \bv_k \| + \| A_k \bt_k \| - \|\vartheta_k\| + \frac{L_{G,k}+L_{J,k}}{2}\Delta_k^2  \notag  \\
& = - \bargamma_k \|\vartheta_k\| + \bargamma_k \|\vartheta_k + A_k \bv_k \| + \| A_k  \bt_k \| + \frac{L_{G,k}+L_{J,k}}{2}\Delta_k^2.    
\end{align}
Furthermore, since $\widehat{A}_k\bv_k=-\widehat{\vartheta}_k$, $\bt_k \in \ker(\widehat{A}_k)$, and $\bargamma_k\in(0,1]$, we have $\|\widehat{\vartheta}_k + \widehat{A}_k \bd_k \| = (1-\bargamma_k)\|\widehat{\vartheta}_k\|$. Thus,
\begin{equation}\label{eq9}
\|(\widehat{c}_k ; \widehat{h}_k +\bs_k)\| - \|(\widehat{c}_k + \widehat{G}_k\Delta\bx_k ; \widehat{h}_k +\bs_k + \widehat{J}_k\Delta\bx_k+\Delta\bs_k)\| 
= \|\widehat{\vartheta}_k \| - \|\widehat{\vartheta}_k + \widehat{A}_k \bd_k \| = \bargamma_k \|\widehat{\vartheta}_k \|.
\end{equation}
Combining \eqref{eq8} and \eqref{eq9}, we have
\begin{align*}
& \barmu_{k}\left\{ \|(c_{k+1} ; h_{k+1}+\bs_{k+1})\| - \|(c_k ; h_k+\bs_k)\| \right\} \notag\\ & \quad +\barmu_{k}\left\{\|(\widehat{c}_k ; \widehat{h}_k +\bs_k)\| - \|(\widehat{c}_k + \widehat{G}_k\Delta\bx_k ; \widehat{h}_k +\bs_k + \widehat{J}_k\Delta\bx_k+\Delta\bs_k)\| \right\} \\
& \leq \barmu_{k}\left\{ \bargamma_k ( \|\widehat{\vartheta}_k \|- \|\vartheta_k\| ) + \bargamma_k \|\vartheta_k + A_k \bv_k \| + \| A_k \bt_k \| + \frac{L_{G,k}+L_{J,k}}{2}\Delta_k^2  \right\} \\
& \leq \barmu_{k}\left\{ \bargamma_k  \| \vartheta_k - \widehat{\vartheta}_k \| + \bargamma_k \|\vartheta_k + A_k \bv_k \| + \| A_k \bt_k \| + \frac{L_{G,k}+L_{J,k}}{2}\Delta_k^2  \right\}.
\end{align*}
In addition, as
$\widehat{\vartheta}_k + \widehat{A}_k \bv_k = \b0$ and $\widehat{A}_k \bt_k = \b0$, we obtain
\begin{align}\label{eq:lemma1eq1}
& \barmu_{k}\left\{ \|(c_{k+1} ; h_{k+1}+\bs_{k+1})\| - \|(c_k ; h_k+\bs_k)\| \right\} \notag\\ & \quad +\barmu_{k}\left\{\|(\widehat{c}_k ; \widehat{h}_k +\bs_k)\| - \|(\widehat{c}_k + \widehat{G}_k\Delta\bx_k ; \widehat{h}_k +\bs_k + \widehat{J}_k\Delta\bx_k+\Delta\bs_k)\| \right\} \notag \\
& \leq \barmu_{k}\Bigl\{ \bargamma_k  \| \vartheta_k - \widehat{\vartheta}_k \| + \bargamma_k \|\vartheta_k + A_k \bv_k - \widehat{\vartheta}_k - \widehat{A}_k \bv_k\| + \| A_k \bt_k -\widehat{A}_k \bt_k \| + \frac{L_{G,k}+L_{J,k}}{2}\Delta_k^2  \Bigr\} \notag \\
& \leq \barmu_{k}\left\{ 2 \bargamma_k  \| \vartheta_k - \widehat{\vartheta}_k \| + \|(A_k - \widehat{A}_k)\bargamma_k \bv_k\| + \| (A_k -\widehat{A}_k)\bt_k \| + \frac{L_{G,k}+L_{J,k}}{2}\Delta_k^2  \right\} \notag \\
& = \barmu_{k}\left\{ 2 \bargamma_k  \| \vartheta_k - \widehat{\vartheta}_k \| + \|(A_k - \widehat{A}_k) \bw_k\| + \| (A_k -\widehat{A}_k)\bt_k \| + \frac{L_{G,k}+L_{J,k}}{2}\Delta_k^2  \right\}.
\end{align}
Since $A_k \bw_k = A_k R_k^{-1} R_k \bw_k$ and $\widehat{A}_k \bw_k = \widehat{A}_k R_k^{-1} R_k \bw_k$, we find
\begin{align*}
 &   (A_k - \widehat{A}_k) \bw_k = (A_kR_k^{-1} - \widehat{A}_kR_k^{-1}) R_k\bw_k = \begin{pmatrix}
G_k - \widehat{G}_k & 0 \\
J_k - \widehat{J}_k & 0
\end{pmatrix}R_k\bw_k.        
\end{align*}
Thus, we have $\|(A_k - \widehat{A}_k) \bw_k \| \leq (\|G_k - \widehat{G}_k\| + \|J_k - \widehat{J}_k\|)\|R_k\bw_k\|$. Similarly, we have $\|(A_k - \widehat{A}_k) \bt_k \| \leq (\|G_k - \widehat{G}_k\| + \|J_k - \widehat{J}_k\|)\|R_k\bt_k\|$. Combining the two results yields
\begin{align}\label{eq:lemma1eq2}
\|(A_k - \widehat{A}_k) \bw_k \| +   \|(A_k - \widehat{A}_k) \bt_k \| & \leq (\|G_k - \widehat{G}_k\| + \|J_k - \widehat{J}_k\|)(\|R_k\bw_k\| + \|R_k\bt_k\|) \notag \\
& \leq (\|G_k - \widehat{G}_k\| + \|J_k - \widehat{J}_k\|) \Delta_k,
\end{align}
since by the step computation, we have $\|R_k\bw_k\|\leq \omega\Delta_k$ and $\|R_k\bt_k\| \leq \Delta_k - \|R_k\bw_k\|$, which together imply $\|R_k\bw_k\| + \|R_k\bt_k\| \leq \Delta_k$. Combining \eqref{eq:lemma1eq1} and \eqref{eq:lemma1eq2}, we have
\begin{align*}
& \barmu_{k}\left\{ \|(c_{k+1} ; h_{k+1}+\bs_{k+1})\| - \|(c_k ; h_k+\bs_k)\| \right\} \notag\\ & \quad +\barmu_{k}\left\{\|(\widehat{c}_k ; \widehat{h}_k +\bs_k)\| - \|(\widehat{c}_k + \widehat{G}_k\Delta\bx_k ; \widehat{h}_k +\bs_k + \widehat{J}_k\Delta\bx_k+\Delta\bs_k)\| \right\} \notag \\
& \leq \barmu_{k}\left\{ 2 \bargamma_k  \| \vartheta_k - \widehat{\vartheta}_k \| + (\|G_k - \widehat{G}_k\| + \|J_k - \widehat{J}_k\|) \Delta_k + \frac{L_{G,k}+L_{J,k}}{2}\Delta_k^2  \right\}.
\end{align*}
Noting that $\| \vartheta_k - \widehat{\vartheta}_k \| = \|(\widehat{c}_k ; \widehat{h}_k + \bs_k ) - (c_k ; h_k + \bs_k )\| \leq \| c_k - \widehat{c}_k \| + \| h_k - \widehat{h}_k \|$, we finally obtain
\begin{align}\label{component2}
&  \barmu_{k}\left\{ \|(c_{k+1} ; h_{k+1}+\bs_{k+1})\| - \|(c_k ; h_k+\bs_k)\| \right\} \notag\\ & \quad +\barmu_{k}\left\{\|(\widehat{c}_k ; \widehat{h}_k +\bs_k)\| - \|(\widehat{c}_k + \widehat{G}_k\Delta\bx_k ; \widehat{h}_k +\bs_k + \widehat{J}_k\Delta\bx_k+\Delta\bs_k)\| \right\} \notag \\
& \leq  2 \barmu_{k}\bargamma_k \| c_k - \widehat{c}_k \| + 2\barmu_{k}\bargamma_k \| h_k - \widehat{h}_k \| \notag \\
& \quad +  \barmu_{k} \|G_k - \widehat{G}_k\| \Delta_k + \barmu_{k}\|J_k - \widehat{J}_k\| \Delta_k +   \frac{\barmu_{k}(L_{G,k}+L_{J,k})}{2}\Delta_k^2 .
\end{align}
Furthermore, for $a>0$ and $b\ge-\epsilon_s a$, we denote $u=b/a$. Since $u\ge-\epsilon_s>-1$,
\begin{align}\label{eq:sigma}
\left|\ln(a+b)-\ln a-\frac{b}{a}\right|
&=\left|\ln(1+u)-u\right|=u^2\int_0^1\frac{t}{1+tu}\,dt  \le\frac{u^2}{2(1-\epsilon_s)}
\le\frac{1}{1-\epsilon_s}
     \left(\frac{b}{a}\right)^2.
\end{align}
Therefore, setting $a = \bs_k^{(i)}$ and $b=\Delta \bs_k^{(i)}$ for $i=1,\dots,n$ (the conditions hold since $\bs_k>\b0$ and $S_k^{-1}\Delta\bs_k\geq-\epsilon_s\boldsymbol{e}$ by the fraction-to-boundary condition in \eqref{def:SQPsubproblem2}), we obtain
\begin{align}\label{component3}
& \phi_k\sum_{i=1}^n \left| \ln(\bs_{k+1}^{(i)})-\ln(\bs_k^{(i)})-\frac{\Delta\bs_k^{(i)}}{\bs_k^{(i)}}+\frac{1}{2}\left(\frac{\Delta\bs_k^{(i)}}{\bs_k^{(i)}}\right)^2 \right| \notag \\ & \leq \phi_k\sum_{i=1}^n \left| \ln(\bs_{k+1}^{(i)})-\ln(\bs_k^{(i)})-\frac{\Delta\bs_k^{(i)}}{\bs_k^{(i)}} \right| +\frac{1}{2}\phi_k\sum_{i=1}^n \left(\frac{\Delta\bs_k^{(i)}}{\bs_k^{(i)}}\right)^2 \notag \\
& \stackrel{\mathclap{\eqref{eq:sigma}}}{\leq} \phi_k\sum_{i=1}^n \left(\frac{1}{1-\epsilon_s}+\frac{1}{2}\right)\left(\frac{\Delta\bs_k^{(i)}}{\bs_k^{(i)}}\right)^2  = \phi_k\left(\frac{1}{1-\epsilon_s}+\frac{1}{2}\right) \|S_k^{-1}\Delta\bs_k\|^2.    
\end{align}
Plugging \eqref{component1}, \eqref{component2}, and \eqref{component3} into \eqref{nequ:1}, we have
\begin{align*}
& \L_{\barmu_k,\phi_k}^{k+1}-\L_{\barmu_k,\phi_k}^{k}-\text{Pred}_k \\
& \leq \|\nabla f_k-\widehat{g}_k\| \|\Delta\bx_k\| +\frac{1}{2}(L_{\nabla f,k}+\|\barH_k\|)\|\Delta\bx_k\|^2 + \phi_k\left(\frac{1}{1-\epsilon_s}+\frac{1}{2}\right) \|S_k^{-1}\Delta\bs_k\|^2 \\
& \quad + 2 \barmu_{k}\bargamma_k \| c_k - \widehat{c}_k \| + 2\barmu_{k}\bargamma_k \| h_k - \widehat{h}_k \|  +  \barmu_{k} \|G_k - \widehat{G}_k\| \Delta_k + \barmu_{k}\|J_k - \widehat{J}_k\| \Delta_k +   \frac{\barmu_{k}(L_{G,k}+L_{J,k})}{2}\Delta_k^2 \\
& \leq \|\nabla f_k-\widehat{g}_k\| \|\Delta\bx_k\| +\frac{1}{2}\left(L_{\nabla f,k}+\|\barH_k\| + \barmu_{k}(L_{G,k}+L_{J,k}) + \phi_k\left(\frac{2}{1-\epsilon_s} + 1 \right) \right) \Delta_k^2 \\
& \quad + 2 \barmu_{k}\bargamma_k \| c_k - \widehat{c}_k \| + 2\barmu_{k}\bargamma_k \| h_k - \widehat{h}_k \| +  \barmu_{k} \|G_k - \widehat{G}_k\| \Delta_k + \barmu_{k}\|J_k - \widehat{J}_k\| \Delta_k \\
& \leq \|\nabla f_k-\widehat{g}_k\| \Delta_k +\frac{1}{2}\left(L_{\nabla f , k}+\|\barH_k\| + \barmu_{k}(L_{G,k}+L_{J,k}) + \phi_k\left(\frac{2}{1-\epsilon_s}+ 1 \right) \right) \Delta_k^2 \\
& \quad + 2 \barmu_{k}\bargamma_k \| c_k - \widehat{c}_k \| + 2\barmu_{k}\bargamma_k \| h_k - \widehat{h}_k \| +  \barmu_{k} \|G_k - \widehat{G}_k\| \Delta_k + \barmu_{k}\|J_k - \widehat{J}_k\| \Delta_k,
\end{align*}
where we have used  $\|(\Delta\bx_k;S_k^{-1}\Delta\bs_k)\|\leq\Delta_k$. This completes the proof.
\end{proof}

\subsection{Proof of Lemma~\ref{lemma:diff_ared_pred_wo_corr_step2}}\label{proof_lemma:diff_ared_pred_wo_corr_step2}

\begin{proof}
Combining Lemma~\ref{lemma:diff_ared_pred_wo_corr_step1} with the upper bound on $\text{Pred}_k$ in \eqref{eq:pred_threshold} (which holds once the update of $\barmu_k$ terminates; cf. Lemma~\ref{lemma: mu_stabilize}), we have
\begin{align*}
\L_{\barmu_k,\phi_k}^{k+1}-\L_{\barmu_k,\phi_k}^{k}  & \leq -  \kappa_{fcd} \|\widehat{Q}_k\| \frac{\min\{\Delta_k,\epsilon_s\}}{\|R_k\|} + \frac{1}{2}(\|\barH_k\|+\phi_k)\Delta_k^2 + \|\nabla f_k-\widehat{g}_k\| \Delta_k + 2 \barmu_{k}\bargamma_k \| c_k - \widehat{c}_k \| \notag \\
& \quad  + 2\barmu_{k}\bargamma_k \| h_k - \widehat{h}_k \| +  \barmu_{k} \|G_k - \widehat{G}_k\| \Delta_k + \barmu_{k}\|J_k - \widehat{J}_k\| \Delta_k +\frac{1}{2}\bar{\delta}_k \Delta_k^2.
\end{align*}
Noting that 
\begin{align*}
\kappa_{fcd} \|\widehat{Q}_k\| \frac{\min\{\Delta_k,\epsilon_s\}}{\|R_k\|} & \geq \kappa_{fcd}\|Q_k\| \frac{\min\{\Delta_k,\epsilon_s\}}{\|R_k\|}- \kappa_{fcd} \|\widehat{Q}_k-Q_k\| \frac{\min\{\Delta_k,\epsilon_s\}}{\|R_k\|} \\
& \geq \kappa_{fcd}\|Q_k\| \frac{\min\{\Delta_k,\epsilon_s\}}{\|R_k\|}- \|\widehat{Q}_k-Q_k\| \frac{\Delta_k}{\|R_k\|} ,
\end{align*}
we further have
\begin{align*}
\L_{\barmu_k,\phi_k}^{k+1}-\L_{\barmu_k,\phi_k}^{k} 
& \leq -  \kappa_{fcd} \| Q_k \| \frac{\min\{\Delta_k,\epsilon_s\}}{\|R_k\|} + \| Q_k -\widehat{Q}_k \| \frac{ \Delta_k }{\|R_k\|} + \|\nabla f_k-\widehat{g}_k\| \Delta_k + 2 \barmu_{k}\bargamma_k \| c_k - \widehat{c}_k \| \notag \\
& \quad  + 2\barmu_{k}\bargamma_k \| h_k - \widehat{h}_k \| +  \barmu_{k} \|G_k - \widehat{G}_k\| \Delta_k + \barmu_{k}\|J_k - \widehat{J}_k\| \Delta_k +\frac{1}{2}\tilde{\delta}_k \Delta_k^2,
\end{align*}
where we use $\tilde{\delta}_k = \bar{\delta}_k + \|\barH_k\| + \phi_k$. We complete the proof.
\end{proof}

\subsection{Proof of Lemma~\ref{lemma: mu_stabilize}}\label{proof_mu_stabilize}

\begin{proof} 
It suffices to show that \eqref{eq:pred_threshold} is satisfied if $\barmu_k$ is larger than a deterministic threshold independent of $k$. Since $\|\widehat{\vartheta}_k+\widehat{A}_k\bd_k\|-\|\widehat{\vartheta}_k\|=-\bargamma_k\|\widehat{\vartheta}_k\|$ and $\bd_k = \bw_k + \bt_k$ with $\bw_k=\bar{\gamma}_k\bv_k$, we have
\begin{align}\label{eq10}
\text{Pred}_k & \stackrel{\eqref{def:Pred_k}}{=} \widehat{\psi}_k^{\top}\bd_k + \frac{1}{2}\bd_k^{\top}\bar{W}_k\bd_k+\barmu_k(\|\widehat{\vartheta}_k + \widehat{A}_k\bd_k \|-\|\widehat{\vartheta}_k\|) \notag\\
& = (\widehat{\psi}_k+\bargamma_k\bar{W}_k\bv_k)^{\top}\bt_k + \frac{1}{2}\bt_k^{\top}\bar{W}_k\bt_k + \bargamma_k\widehat{\psi}_k^{\top}\bv_k +\frac{1}{2}\bargamma_k^2\bv_k^{\top}\bar{W}_k\bv_k-\barmu_k\bargamma_k\|\widehat{\vartheta}_k\| \notag\\
& \stackrel{\mathclap{\eqref{ns:equ:1}}}{\leq}  - \kappa_{fcd} \|\widehat{Z}_k^{\top}(\widehat{\psi}_k + \bar{W}_k\bw_k)\| \frac{\min\{\hat{\Delta}_k,\epsilon_s-\|S_k^{-1}\bw_k^s\|\}}{\| R_k \|} +\bargamma_k\|\widehat{\psi}_k\| \|\bv_k\| \notag \\
& \quad + \frac{ \kappa_{fcd} }{2}\|\widehat{Z}_k^{\top}\bar{W}_k\widehat{Z}_k\|\frac{\min\{\hat{\Delta}_k^2,(\epsilon_s-\|S_k^{-1}\bw_k^s\|)^2\}}{\| R_k \|^2}   +\frac{1}{2}\bargamma_k^2\|\bar{W}_kR_k^{-1}\|\|\bv_k\|\|R_k\bv_k\| -\barmu_k\bargamma_k\|\widehat{\vartheta}_k\| \notag \\
& \leq  - \kappa_{fcd} \|\widehat{Z}_k^{\top}(\widehat{\psi}_k + \bar{W}_k\bw_k)\| \frac{\min\{\hat{\Delta}_k,\epsilon_s-\|S_k^{-1}\bw_k^s\|\}}{\|R_k\|} +\bargamma_k\|\widehat{\psi}_k\| \|\bv_k\| \notag \\
& \quad + \frac{\|\widehat{Z}_k^{\top}\bar{W}_k\widehat{Z}_k\| }{ 2 \|R_k\|^2} \Delta_k^2 + \frac{1}{2}\bargamma_k^2\|\bar{W}_kR_k^{-1}\|\|\bv_k\|\|R_k\bv_k\| -\barmu_k\bargamma_k\|\widehat{\vartheta}_k\| ,
\end{align}
where the first inequality also uses Lemma~\ref{lem:1} and $\bv_k^{\top}\bar{W}_k\bv_k = \bv_k^{\top}\bar{W}_kR_k^{-1}R_k\bv_k\leq\|\bar{W}_kR_k^{-1}\|\|\bv_k\|\|R_k\bv_k\|$, and the second inequality uses $ \kappa_{fcd} \leq 1$ and $\min\{\hat{\Delta}_k^2,(\epsilon_s-\|S_k^{-1}\bw_k^s\|)^2\}\leq \hat{\Delta}_k^2 \leq \Delta_k^2$ from \eqref{trust-region decom}. Next, we lower bound $\|\widehat{Z}_k^{\top}(\widehat{\psi}_k + \bar{W}_k\bw_k)\|$. Since $\|\widehat{Z}_k^{\top}(\widehat{\psi}_k + \bar{W}_k\bw_k)\|\geq \|\widehat{Z}_k^{\top}\widehat{\psi}_k\| - \|\bar{W}_k\bw_k\|$, and 
\begin{align*}
\| \bar{W}_k\bw_k \| & =   \bigg\| \begin{pmatrix}
\barH_k & 0 \\
0 & \phi_k S_k^{-2}  
\end{pmatrix} \bw_k  \bigg\| =   \bigg\| \begin{pmatrix}
\barH_k & 0 \\
0 & \phi_k S_k^{-1} 
\end{pmatrix} \begin{pmatrix}
I & 0 \\
0 &  S_k^{-1}
\end{pmatrix} \bw_k  \bigg\| \\
& \leq \bigg\| \begin{pmatrix}
\barH_k & 0 \\
0 & \phi_k S_k^{-1} 
\end{pmatrix} \bigg\|  \bigg\|\begin{pmatrix}
I & 0 \\
0 &  S_k^{-1}
\end{pmatrix} \bw_k \bigg\| = \bigg\| \begin{pmatrix}
\barH_k & 0 \\
0 & \phi_k S_k^{-1} 
\end{pmatrix} \bigg\| \|R_k\bw_k\| \\
& \leq (\|\barH_k\| + \phi_k\|S_k^{-1}\|)\|R_k\bw_k\| = (\|\barH_k\| + \phi_k/\bs_k^{\min})\|R_k\bw_k\|\\
& \stackrel{\mathclap{\text{Assump.~\ref{assump1}}}}{\leq} (\kappa_H + \tau^{\max})\|R_k\bw_k\| \leq (\kappa_H + \tau^{\max})\bargamma_k\|R_k\| \| \bv_k\|,        
\end{align*}
we obtain $\|\widehat{Z}_k^{\top}(\widehat{\psi}_k + \bar{W}_k\bw_k)\| \geq \|\widehat{Z}_k^{\top}\widehat{\psi}_k\| - (\kappa_H + \tau^{\max})\bargamma_k\|R_k\| \| \bv_k\|$.
Therefore, we have
\begin{align}\label{eq12}
&  \|\widehat{Z}_k^{\top}(\widehat{\psi}_k + \bar{W}_k\bw_k)\| \frac{\min\{\hat{\Delta}_k,\epsilon_s-\|S_k^{-1}\bw_k^s\|\}}{\|R_k\|} \notag \\
& \geq (\|\widehat{Z}_k^{\top}\widehat{\psi}_k\| - (\kappa_H + \tau^{\max})\bargamma_k\|R_k\| \| \bv_k\|)\frac{\min\{\hat{\Delta}_k,\epsilon_s-\|S_k^{-1}\bw_k^s\|\}}{\|R_k\|}\notag  \\
& = \|\widehat{Z}_k^{\top}\widehat{\psi}_k\| \frac{\min\{\hat{\Delta}_k,\epsilon_s-\|S_k^{-1}\bw_k^s\|\}}{\|R_k\|}  - (\kappa_H + \tau^{\max})\bargamma_k \| \bv_k\| \min\{\hat{\Delta}_k,\epsilon_s-\|S_k^{-1}\bw_k^s\|\} \notag \\
& \geq \|\widehat{Z}_k^{\top}\widehat{\psi}_k\| \frac{\min\{\hat{\Delta}_k,\epsilon_s-\|S_k^{-1}\bw_k^s\|\}}{\|R_k\|}  - (\kappa_H + \tau^{\max})\bargamma_k \| \bv_k\| \Delta_k.   
\end{align}
Moreover, as $\hat{\Delta}_k =  \Delta_k - \bargamma_k\|R_k\bv_k\| \geq \Delta_k - \bargamma_k\|R_k\| \|\bv_k\|$ by \eqref{trust-region decom}, and $\|S_k^{-1}\bw_k^s\|\leq \|(\bw_k^x ; S_k^{-1}\bw_k^s)\| = \|R_k \bw_k\| \leq \|R_k\| \|\bw_k\| = \bargamma_k\|R_k\| \|\bv_k\|$,
we have
\begin{align}\label{eq13_1}
\min\{\hat{\Delta}_k,\epsilon_s-\|S_k^{-1}\bw_k^s\|\} & \geq \min\{\Delta_k - \bargamma_k\|R_k\| \|\bv_k\|,\epsilon_s-\bargamma_k\|R_k\| \|\bv_k\|\} \notag \\
& = \min\{\Delta_k ,\epsilon_s\} - \bargamma_k\|R_k\| \|\bv_k\|.
\end{align}
Combining \eqref{eq12} and \eqref{eq13_1}, we have
\begin{align}\label{eq14_1}
& \|\widehat{Z}_k^{\top}(\widehat{\psi}_k + \bar{W}_k\bw_k)\| \frac{\min\{\hat{\Delta}_k,\epsilon_s-\|S_k^{-1}\bw_k^s\|\}}{\|R_k\|} \notag \\
& \geq \|\widehat{Z}_k^{\top}\widehat{\psi}_k\|\frac{\min\{\Delta_k ,\epsilon_s\}-\bargamma_k\|R_k\| \|\bv_k\|}{\|R_k\|} - (\kappa_H + \tau^{\max})\bargamma_k\| \bv_k\|\Delta_k  \notag \\
& = \|\widehat{Z}_k^{\top}\widehat{\psi}_k\|\frac{\min\{\Delta_k ,\epsilon_s\}}{\|R_k\|} - \bargamma_k \|\widehat{Z}_k^{\top}\widehat{\psi}_k\| \|\bv_k\| - (\kappa_H + \tau^{\max})\bargamma_k\| \bv_k\|\Delta_k \notag \\
& \geq \|\widehat{Z}_k^{\top}\widehat{\psi}_k\|\frac{\min\{\Delta_k ,\epsilon_s\}}{\|R_k\|} - \bargamma_k \|\widehat{\psi}_k\| \|\bv_k\| - (\kappa_H + \tau^{\max})\bargamma_k\| \bv_k\| \Delta_k ,
\end{align} 
where we use $\|\widehat{Z}_k\|\leq 1$ in the last inequality. Next, we analyze the term $\frac{\|\widehat{Z}_k^{\top}\bar{W}_k\widehat{Z}_k\| }{ \|R_k\|^2}$ in \eqref{eq10}. As
\begin{equation*}
\|\widehat{Z}_k^{\top}\bar{W}_k\widehat{Z}_k\| \leq \|\bar{W}_k\|  = \bigg\| \begin{pmatrix}
\barH_k & 0 \\ 0 & \phi_k S_k^{-2}
\end{pmatrix} \bigg\| \leq \| \barH_k \| + \phi_k \| S_k^{-2} \| 
\end{equation*}
and
\begin{equation*}
\|R_k \|^2 = \|R_k^{\top}R_k \|   = \bigg\|\begin{pmatrix}
I & 0 \\ 0 & S_k^{-2}
\end{pmatrix} \bigg\|  \geq \max\{ 1 , \|S_k^{-2} \| \} ,
\end{equation*}
we have
\begin{align}\label{eq15}
\frac{\|\widehat{Z}_k^{\top}\bar{W}_k\widehat{Z}_k\| }{ \|R_k\|^2} & \leq \frac{\| \barH_k \| + \phi_k \| S_k^{-2} \| }{\max\{ 1 , \|S_k^{-2}\| \} }  \leq \|\barH_k\| + \frac{\phi_k \| S_k^{-2}\|}{\|S_k^{-2}\|} = \|\barH_k\| + \phi_k.
\end{align}
Combining \eqref{eq10}, \eqref{eq14_1}, and \eqref{eq15}, also using the fact that $\kappa_{fcd}\leq 1$, we have
\begin{align}\label{eq11}
\text{Pred}_k   & \leq  -\kappa_{fcd} \|\widehat{Z}_k^{\top}\widehat{\psi}_k\|\frac{\min\{\Delta_k ,\epsilon_s\}}{\|R_k\|}  + (\kappa_H + \tau^{\max})\bargamma_k\| \bv_k\| \Delta_k + 2 \bargamma_k\|\widehat{\psi}_k\| \|\bv_k\| \notag \\
& \quad + \frac{1}{2}(\|\barH_k\| + \phi_k) \Delta_k^2  +\frac{1}{2}\bargamma_k^2\|\bar{W}_kR_k^{-1}\|\|\bv_k\|\|R_k\bv_k\| -\barmu_k\bargamma_k\|\widehat{\vartheta}_k\| \notag \\
& = - \kappa_{fcd} (\|\widehat{Z}_k^{\top}\widehat{\psi}_k\|+\|\widehat{\vartheta}_k\|)\frac{\min\{\Delta_k ,\epsilon_s\}}{\|R_k\|} + \kappa_{fcd} \|\widehat{\vartheta}_k\|\frac{\min\{\Delta_k ,\epsilon_s\}}{\|R_k\|} + (\kappa_H + \tau^{\max})\bargamma_k\| \bv_k\| \Delta_k \notag \\
& \quad + 2 \bargamma_k\|\widehat{\psi}_k\| \|\bv_k\| + \frac{1}{2}(\|\barH_k\| + \phi_k) \Delta_k^2  + \frac{1}{2}\bargamma_k^2\|\bar{W}_kR_k^{-1}\|\|\bv_k\|\|R_k\bv_k\| -\barmu_k\bargamma_k\|\widehat{\vartheta}_k\| .
\end{align}
As $\|\widehat{Q}_k\| =\|(\widehat{P}_k\widehat{\psi}_k; \widehat{\vartheta}_k)\| $ and $\widehat{P}_k = \widehat{P}_k^2$, $\widehat{P}_k = \widehat{Z}_k \widehat{Z}_k^{\top}$, we have
\begin{align*}
 \|\widehat{Q}_k\|^2 
 &= \|(\widehat{P}_k\widehat{\psi}_k; \widehat{\vartheta}_k)\|^2 = \|\widehat{P}_k\widehat{\psi}_k\|^2 +  \|\widehat{\vartheta}_k\|^2  = \widehat{\psi}_k^{\top}\widehat{P}_k^2\widehat{\psi}_k  +  \|\widehat{\vartheta}_k\|^2 \\
 & = \widehat{\psi}_k^{\top}\widehat{P}_k\widehat{\psi}_k  +  \|\widehat{\vartheta}_k\|^2  = \widehat{\psi}_k^{\top}\widehat{Z}_k\widehat{Z}_k^{\top}\widehat{\psi}_k  +  \|\widehat{\vartheta}_k\|^2  = \|\widehat{Z}_k^{\top}\widehat{\psi}_k\|^2 +  \|\widehat{\vartheta}_k\|^2  \leq (\|\widehat{Z}_k^{\top}\widehat{\psi}_k\| +  \|\widehat{\vartheta}_k\|)^2.
\end{align*}
Thus, we have $ \|\widehat{Q}_k\| \leq \|\widehat{Z}_k^{\top}\widehat{\psi}_k\| +  \|\widehat{\vartheta}_k\|$. Combining this relation with \eqref{eq11} and applying $\kappa_{fcd}\leq 1$ lead to
\begin{align}\label{eq13}
\text{Pred}_k 
& \leq - \kappa_{fcd} \| \widehat{Q}_k \| \frac{\min\{\Delta_k ,\epsilon_s\}}{\|R_k\|} + \frac{1}{2}(\|\barH_k\| + \phi_k) \Delta_k^2  + (\kappa_H + \tau^{\max})\bargamma_k\| \bv_k\| \Delta_k + 2 \bargamma_k\|\widehat{\psi}_k\| \|\bv_k\| \notag \\
& \quad  + \|\widehat{\vartheta}_k\|\frac{\min\{\Delta_k ,\epsilon_s\}}{\|R_k\|} +\frac{1}{2}\bargamma_k^2\|\bar{W}_kR_k^{-1}\|\|\bv_k\|\|R_k\bv_k\|  -\barmu_k\bargamma_k\|\widehat{\vartheta}_k\| .
\end{align}
It follows from \eqref{eq13} that, to show \eqref{eq:pred_threshold}, it is sufficient to ensure
\begin{equation*}
\barmu_k\bargamma_k\|\widehat{\vartheta}_k\| \geq \|\widehat{\vartheta}_k\|\frac{\min\{\Delta_k ,\epsilon_s\}}{\|R_k\|}  + 2 \bargamma_k \|\widehat{\psi}_k\| \|\bv_k\| 
+ (\kappa_H + \tau^{\max})\bargamma_k\| \bv_k\| \Delta_k  +\frac{1}{2}\bargamma_k^2\|\bar{W}_kR_k^{-1}\|\|\bv_k\|\|R_k\bv_k\| .  
\end{equation*}
Recall that by Assumption~\ref{assump1}, we have
\begin{equation}\label{bound_of_vk_1}
\|\bv_k\| \stackrel{\eqref{eq:Sto_compute_v_k}}{=} \|\widehat{A}_k^{\top}[\widehat{A}_k\widehat{A}_k^{\top}]^{-1}\widehat{\vartheta}_k\| \leq \| \widehat{A}_k^{\top}[\widehat{A}_k\widehat{A}_k^{\top}]^{-1}\| \| \widehat{\vartheta}_k\| \leq \frac{1}{\sqrt{\kappa_{1,A}}}\|\widehat{\vartheta}_k\| ,
\end{equation}
and therefore it is sufficient to ensure
\begin{align*}
\barmu_k\bargamma_k\|\widehat{\vartheta}_k\| & \geq  \|\widehat{\vartheta}_k\| \frac{\min\left\{ \Delta_k,\epsilon_s \right\} }{\|R_k\|} + \frac{2\bargamma_k}{\sqrt{\kappa_{1,A}}} \|\widehat{\psi}_k\| \|\widehat{\vartheta}_k\| +\frac{\bargamma_k (\kappa_H + \tau^{\max}) }{\sqrt{\kappa_{1,A}}} \|\widehat{\vartheta}_k\| \Delta_k + \frac{\bargamma_k^2}{ 2 \sqrt{\kappa_{1,A}}}\|\bar{W}_kR_k^{-1}\|\|\widehat{\vartheta}_k\| \|R_k\bv_k\| .
\end{align*}
Since $\widehat{\vartheta}_k\neq\b0$ (see Step 1 in Section~\ref{sec:3}), we have $\bv_k\neq\b0$, $\Delta_k>0$, and $\bargamma_k>0$. Dividing both sides by $\bargamma_k\|\widehat{\vartheta}_k\|$ leads to
\begin{equation}\label{eq14}
\barmu_k \geq \frac{\min\left\{ \Delta_k,\epsilon_s \right\} }{\bargamma_k \|R_k\| } + \frac{2\|\widehat{\psi}_k\| }{\sqrt{\kappa_{1,A}}}  +\frac{\kappa_H + \tau^{\max}}{\sqrt{\kappa_{1,A}}}  \Delta_k + \frac{\bargamma_k \|\bar{W}_k R_k^{-1}\| \|R_k\bv_k\|}{ 2 \sqrt{\kappa_{1,A}}} .
\end{equation}
Thus, it suffices to show that the right-hand side of \eqref{eq14} has a deterministic upper bound. To this end, we first show that $\|\bv_k\|$ has a deterministic upper bound. We have
\begin{align}\label{bound_of_vk}
\|\bv_k\| & \; \stackrel{\mathclap{\eqref{bound_of_vk_1}}}{\leq}\; \frac{1}{\sqrt{\kappa_{1,A}}}\|\widehat{\vartheta}_k\| \stackrel{\eqref{def:SQPsubproblem2}}{=} \frac{1}{\sqrt{\kappa_{1,A}}}\|(\widehat{c}_k ; \widehat{h}_k + \bs_k)\| \notag\\
&\; \leq \frac{1}{\sqrt{\kappa_{1,A}}}(\|\widehat{c}_k\| + \|\widehat{h}_k \| + \|\bs_k\| ) \leq \frac{1}{\sqrt{\kappa_{1,A}}}(\kappa_c + \kappa_h + \Upsilon_s),
\end{align}
where the last inequality uses $\|\widehat{c}_k\|\leq\kappa_c$ and $\|\widehat{h}_k\|\leq\kappa_h$ from the projection in \eqref{eq:proj_momentum}, and $\|\bs_k\|\leq\Upsilon_s$ from the discussion following Assumption~\ref{assump1}.
Now we investigate the right-hand side of \eqref{eq14}. We have the following terms.

\noindent $\bullet$ For the first term in \eqref{eq14}, as $\Delta_k= \eta_{k}\alpha_k$ by \eqref{eq:tr_radius}, we have
\begin{equation*}
\frac{\min\left\{ \Delta_k,\epsilon_s \right\} }{\bargamma_k \|R_k\| } \leq \frac{ \Delta_k}{\bargamma_k\|R_k\| } = \frac{\eta_k\alpha_k}{\bargamma_k\|R_k\| }  .
\end{equation*}
Since $\|S_k^{-1}\bv_k^s\|\leq   \bigg\|\begin{pmatrix}
I & 0 \\
0 &  S_k^{-1}
\end{pmatrix} \begin{pmatrix}
\bv_k^x \\ \bv_k^s 
\end{pmatrix}\bigg\| = \|R_k \bv_k\|$, we have 
\begin{equation*}
\bargamma_k = \min\left\{        
\frac{\omega\epsilon_s}{\|S_k^{-1}\bv_k^s\|},
\frac{\omega\Delta_k}{\|R_k\bv_k\|}, \tilde{\zeta}\Delta_k ,
1 \right\} \geq \min\left\{
\frac{\omega\epsilon_s}{\|R_k \bv_k\|},
\frac{\omega\eta_k\alpha_k}{\|R_k\bv_k\|},
 \tilde{\zeta}\eta_k\alpha_k, 1 \right\}.  
\end{equation*}
Denote the right-hand side above by $\underline{\gamma}_k$, so that $\frac{\eta_k\alpha_k}{\bargamma_k\|R_k\|}\leq\frac{\eta_k\alpha_k}{\underline{\gamma}_k\|R_k\|}$. We discuss four cases, according to which term attains the minimum in $\underline{\gamma}_k$:

\noindent $\bullet\bullet$ (a) When $\underline{\gamma}_k = \frac{\omega\epsilon_s}{\|R_k\bv_k\|}$, we have $\frac{\eta_k\alpha_k}{\underline{\gamma}_k \|R_k\| } = \frac{\eta_k\alpha_k\|R_k\bv_k\|}{\omega\epsilon_s\|R_k\| } \leq  \frac{\eta_k\alpha_k\|\bv_k\|}{\omega\epsilon_s} \stackrel{\eqref{bound_of_vk}}{\leq} \frac{\eta_{\max} \beta_{\max}}{\zeta \omega\epsilon_s\sqrt{\kappa_{1,A}}}(\kappa_c + \kappa_h + \Upsilon_s)$,
where we also use the fact that $\eta_k\alpha_k \leq \frac{\eta_{\max}\beta_{\max}}{ \zeta }$ (cf. Lemma~\ref{lemma:eta_and_delta} and \eqref{def:control_para}) in the last inequality.

\noindent $\bullet\bullet$ (b) When $\underline{\gamma}_k = 
\frac{\omega\eta_k\alpha_k}{\|R_k\bv_k\|}$, we have $\frac{\eta_k\alpha_k}{\underline{\gamma}_k \|R_k\| } = \frac{\|R_k\bv_k\|}{\omega \|R_k\|} \leq \frac{\|\bv_k\| }{\omega} \stackrel{\eqref{bound_of_vk}}{\leq} \frac{\kappa_c + \kappa_h+\Upsilon_s}{ 
\omega\sqrt{\kappa_{1,A}}}$.

\noindent $\bullet\bullet$ (c) When $\underline{\gamma}_k = \tilde{\zeta}\eta_k\alpha_k$, as $\|R_k\|\geq 1$, we have $\frac{\eta_k\alpha_k}{\underline{\gamma}_k \|R_k\| } = \frac{1}{\tilde{\zeta}\|R_k\|} \leq \frac{1}{\tilde{\zeta}}$.

\noindent $\bullet\bullet$ (d) When $\underline{\gamma}_k=1$, as $\|R_k\|\geq 1$, we have $\frac{\eta_k\alpha_k}{\underline{\gamma}_k \|R_k\|} \leq \frac{\eta_k\alpha_k}{\underline{\gamma}_k} = \eta_k\alpha_k \leq \frac{\eta_{\max}\beta_{\max}}{ \zeta }$.

Combining the above four cases, we have, for all $k\geq 0$,
\begin{equation}\label{mu1}
\frac{\min\left\{ \Delta_k,\epsilon_s \right\} }{\bargamma_k \|R_k\| } \leq \tilde{\mu}_1 \coloneqq \max\left\{\frac{\kappa_c+\kappa_h+\Upsilon_s}{\omega\sqrt{\kappa_{1,A}}}\max\Big\{1,\frac{\eta_{\max}\beta_{\max}}{\zeta\epsilon_s}\Big\},\; \frac{1}{\tilde{\zeta}},\; \frac{\eta_{\max}\beta_{\max}}{\zeta}\right\}.
\end{equation}
\noindent $\bullet$ For the last term in \eqref{eq14}, since $\bw_k = \bargamma_k\bv_k$, and the choice of $\bargamma_k$ ensures that $\| R_k \bw_k \| \leq \breve{\Delta}_k = \omega\Delta_k = \omega\eta_k\alpha_k\leq \omega\eta_{\max}\beta_{\max}/\zeta $, we have
\begin{equation*}
\frac{\bargamma_k}{ 2 \sqrt{\kappa_{1,A}}}\|\bar{W}_k R_k^{-1}\| \|R_k\bv_k\| = \frac{1}{ 2 \sqrt{\kappa_{1,A}}}\|\bar{W}_k R_k^{-1}\| \|R_k\bw_k\| \leq \frac{\omega \eta_{\max} \beta_{\max}}{ 2 \zeta  \sqrt{\kappa_{1,A}}}\|\bar{W}_k R_k^{-1}\|.
\end{equation*}
By the construction of $\bar{W}_k$ and $R_k$, we have
\begin{align*}
\|\bar{W}_k R_k^{-1}\| & =  \bigg\| \begin{pmatrix}
\barH_k & 0 \\
0 & \phi_kS_k^{-2}
\end{pmatrix} \begin{pmatrix}
I & 0 \\ 0 & S_k
\end{pmatrix} \bigg\| = \bigg\| \begin{pmatrix}
\barH_k & 0 \\
0 & \phi_k S_k^{-1}
\end{pmatrix}\bigg\| \\
& \leq \|\barH_k\| + \phi_k\|S_k^{-1}\| =  \|\barH_k\| + \phi_k/\bs_k^{\min} \leq \kappa_H + \tau^{\max},       
\end{align*}
where we use Assumption~\ref{assump1} in the last inequality. We thus have
\begin{equation}\label{mu2}
\frac{\bargamma_k}{ 2 \sqrt{\kappa_{1,A}}}\|\bar{W}_k R_k^{-1}\| \|R_k\bv_k\| \leq \frac{\omega \eta_{\max} \beta_{\max}}{ 2 \zeta  \sqrt{\kappa_{1,A}}}(\kappa_H + \tau^{\max}) \eqqcolon \tilde{\mu}_2 .
\end{equation}
\noindent $\bullet$ For the middle two terms in \eqref{eq14}, we apply 
\begin{equation*}
\|\widehat{\psi}_k\| = \|(\widehat{g}_k ; -\phi_k S_k^{-1} \boldsymbol{e})\| \leq \| \widehat{g}_k \|  + \phi_k\|S_k^{-1}\boldsymbol{e}\| \leq \| \widehat{g}_k \|  + (\phi_k/\bs_{k}^{\min})\|\boldsymbol{e}\| \leq \kappa_{\nabla f} + \tau^{\max} \sqrt{n},
\end{equation*}
where the last inequality follows from \eqref{eq:proj_momentum} and Assumption~\ref{assump1}, and $\Delta_k = \eta_k\alpha_k \leq \eta_{\max}\beta_{\max}/\zeta$, and obtain  
\begin{equation}\label{mu3}
\frac{2}{\sqrt{\kappa_{1,A}}} \|\widehat{\psi}_k\|  +\frac{1}{\sqrt{\kappa_{1,A}}}(\kappa_H + \tau^{\max})  \Delta_k  
\leq \frac{2}{\sqrt{\kappa_{1,A}}} (\kappa_{\nabla f} + \tau^{\max} \sqrt{n})  +  \frac{\eta_{\max}\beta_{\max}}{\zeta \sqrt{\kappa_{1,A}}} (\kappa_H + \tau^{\max}) \eqqcolon \tilde{\mu}_3.
\end{equation}
Combining \eqref{mu1}, \eqref{mu2}, and \eqref{mu3}, we find that \eqref{eq14} holds provided that $\barmu_k \geq \tilde{\mu}_1 + \tilde{\mu}_2 + \tilde{\mu}_3 \eqqcolon \tilde{\mu}$.

Since each update multiplies $\barmu_k$ by $\rho>1$ and \eqref{eq:pred_threshold} holds once $\barmu_k\geq\tilde{\mu}$, condition \eqref{eq:pred_threshold} is satisfied after finitely many updates. By the updating scheme of $\barmu_k$, we have $\barmu_k \leq \max\{ \barmu_{-1}, \rho \tilde{\mu}\} $ for all $ k  \geq 0$. Thus we set $\hatmu = \max\{\barmu_{-1},\rho \tilde{\mu}\}$ and complete the proof.
\end{proof}

\subsection{Proof of Lemma~\ref{lemma:4.10}}\label{proof_lemma:4.10}

\begin{proof}
Dividing both sides of the conclusion of Lemma~\ref{lemma:combination} by $\barmu_k$, we obtain
\begin{align}\label{eq:lemma8eq1}
 \frac{ \kappa_{fcd} \| Q_k \|}{\barmu_k}& \frac{\min\{\Delta_k,\epsilon_s\}}{\|R_k\| }  
 \leq \frac{1}{\barmu_k}\left(\L_{\barmu_k,\phi_k}^{k} - \L_{\barmu_k,\phi_k}^{k+1} \right) +  \frac{1}{\barmu_k}\left(\Delta_k + \frac{\Delta_k}{\|R_k\|}\right) \|\nabla f_k - \widehat{g}_k\| \notag \\
& \quad +  \left(\Delta_k + \frac{\kappa_{\nabla f} + \tau^{\max}\sqrt{n}}{\barmu_k \sqrt{\kappa_{1,A}}}\frac{\Delta_k}{\|R_k\|}\right) \left\{ \|G_k - \widehat{G}_k\| + \|J_k - \widehat{J}_k\| \right\} \notag \\
& \quad + \left( 2 \bargamma_k + \frac{\Delta_k}{\barmu_k \|R_k\|} \right) \left\{ \| c_k - \widehat{c}_k \| + \| h_k - \widehat{h}_k \|\right\} +\frac{\tilde{\delta}_k}{2\barmu_k} \Delta_k^2.
\end{align} 
Since $\barmu_{-1}\leq \barmu_k \leq \hatmu$ (cf. Lemma~\ref{lemma: mu_stabilize}) and $\Delta_k = \eta_{k}\alpha_k = \frac{\eta_{k} \beta_k}{\eta_{k}\sqrt{\delta_k}+\zeta} \leq \frac{\beta_k}{\sqrt{\delta_k} }$ (cf. \eqref{def:control_para}),~we~have
\begin{equation}\label{eq:lemma8eq3}
\frac{ \tilde{\delta}_k }{\barmu_k} \Delta_k^2 \leq \frac{ \tilde{\delta}_k }{\barmu_k}\left(\frac{\beta_k}{ \sqrt{\delta_k} }\right)^2 = \frac{\tilde{\delta}_k \beta_k^2}{\barmu_k \delta_k } .
\end{equation}
Next we upper-bound $\frac{\tilde{\delta}_k }{\barmu_k \delta_k }$. Let $a_k = L_{\nabla f , k }+ 2 \|\barH_k\| + \phi_k(\frac{2}{1-\epsilon_s}+2)$ and $b_k = L_{G,k} + L_{J,k}$, so that $\delta_k = a_k + \barmu_{k-1}b_k$ by \eqref{def:control_para} and $\tilde{\delta}_k = a_k + \barmu_{k}b_k$ by Lemma~\ref{lemma:diff_ared_pred_wo_corr_step2}. Since $\barmu_{-1}\leq\barmu_{k-1}\leq\barmu_k$, we have
\begin{equation}\label{eq:lemma8eq4}
\frac{\tilde{\delta}_k }{\barmu_k} = \frac{a_k}{\barmu_k} + b_k \leq \frac{a_k}{\barmu_{k-1}} + b_k = \frac{\delta_k}{\barmu_{k-1}}, \qquad \text{and hence} \qquad \frac{\tilde{\delta}_k }{\barmu_k \delta_k } \leq \frac{1}{\barmu_{k-1}} \leq \frac{1}{\barmu_{-1}} .
\end{equation}
Combining \eqref{eq:lemma8eq3} and \eqref{eq:lemma8eq4}, we have
\begin{equation}\label{eq:lemma8eq5}
\frac{ \tilde{\delta}_k }{\barmu_k} \Delta_k^2 \leq \frac{\beta_k^2}{ \barmu_{-1}} .
\end{equation}
In addition, the definition of the rescaled $\ell_2$ merit function in \eqref{def:rescaled_merit_func} implies
\begin{equation*}
\frac{1}{\barmu_k} \left( \L_{\barmu_{k},\phi_k}^{k} - \L_{\barmu_{k},\phi_k}^{k+1} \right) = \frac{1}{\barmu_k}\left[(\L_{\barmu_{k},\phi_k}^{k} - f_{\inf}) - (\L_{\barmu_{k},\phi_k}^{k+1} - f_{\inf} ) \right] = \Phi_{\barmu_{k},\phi_k}^{k} - \Phi_{\barmu_{k},\phi_k}^{k+1},   
\end{equation*}
which, combined with \eqref{eq:lemma8eq1}, \eqref{eq:lemma8eq5}, and the fact that $\barmu_{-1}\leq \barmu_k$, leads to
\begin{align*}
& \frac{\kappa_{fcd} \| Q_k \|}{\barmu_k}  \frac{\min\{\Delta_k,\epsilon_s\}}{\|R_k\| }  
 \leq \Phi_{\barmu_{k},\phi_k}^{k} - \Phi_{\barmu_{k},\phi_k}^{k+1} +  \frac{1}{\barmu_{-1}}\left(\Delta_k + \frac{\Delta_k}{\|R_k\|}\right) \|\nabla f_k - \widehat{g}_k\| \notag \\
& \quad + \left( 2 \bargamma_k + \frac{\Delta_k}{\barmu_{-1} \|R_k\|} \right) \left\{ \| c_k - \widehat{c}_k \| + \| h_k - \widehat{h}_k \|\right\} \notag \\
& \quad +  \left(\Delta_k + \frac{\kappa_{\nabla f} + \tau^{\max}\sqrt{n}}{\barmu_{-1} \sqrt{\kappa_{1,A}}}\frac{\Delta_k}{\|R_k\|}\right) \left\{ \|G_k - \widehat{G}_k\| + \|J_k - \widehat{J}_k\| \right\} + \frac{ \beta_k^2}{ 2\barmu_{-1}}.
\end{align*} 
As $\bargamma_k \leq \tilde{\zeta} \Delta_k = \frac{\tilde{\zeta}\eta_k\beta_k}{\eta_{k}\sqrt{\delta_k} + \zeta }\leq \frac{\eta_{\max} \tilde{\zeta} \beta_k}{ \zeta } $ and $\Delta_k = \frac{\eta_k\beta_k}{\eta_{k}\sqrt{\delta_k} + \zeta }\leq \frac{\eta_{\max} \beta_k}{ \zeta } $ (cf. Lemma~\ref{lemma:eta_and_delta}), we further have
\begin{align}\label{eq20}
 \frac{\kappa_{fcd} \| Q_k \|}{\barmu_k}  \frac{\min\{\Delta_k,\epsilon_s\}}{\|R_k\| } 
& \leq \Phi_{\barmu_{k},\phi_k}^{k} - \Phi_{\barmu_{k},\phi_k}^{k+1}  +  \left(1 + \frac{1}{\|R_k\|}\right) \frac{\eta_{\max} \beta_k}{\zeta \barmu_{-1} }\|\nabla f_k - \widehat{g}_k\| \notag \\
& \quad + \left( 2  \tilde{\zeta} + \frac{1}{\barmu_{-1}\|R_k\|}\right) \frac{\eta_{\max} \beta_k}{\zeta } \left\{ \| c_k - \widehat{c}_k \| + \| h_k - \widehat{h}_k \|\right\} \notag \\
& \quad +  \left(1 + \frac{\kappa_{\nabla f} + \tau^{\max}\sqrt{n}}{\barmu_{-1}\sqrt{\kappa_{1,A}}\|R_k\|}\right) \frac{\eta_{\max} \beta_k}{ \zeta } \left\{ \|G_k - \widehat{G}_k\| + \|J_k - \widehat{J}_k\| \right\} + \frac{ \beta_k^2}{2\barmu_{-1}} \notag\\
& \leq \Phi_{\barmu_{k},\phi_k}^{k} - \Phi_{\barmu_{k},\phi_k}^{k+1}  +  \left(1 + \kappa_S \right) \frac{\eta_{\max} \beta_k}{\zeta \barmu_{-1} }\|\nabla f_k - \widehat{g}_k\| \notag \\
& \quad + \left( 2  \tilde{\zeta} + \frac{\kappa_S}{\barmu_{-1}}\right) \frac{\eta_{\max} \beta_k}{\zeta } \left\{ \| c_k - \widehat{c}_k \| + \| h_k - \widehat{h}_k \|\right\} + \frac{ \beta_k^2}{2\barmu_{-1}} \notag \\
& \quad +  \left(1 + \frac{(\kappa_{\nabla f} + \tau^{\max}\sqrt{n})\kappa_S}{\barmu_{-1}\sqrt{\kappa_{1,A}}}\right) \frac{\eta_{\max} \beta_k}{ \zeta } \left\{ \|G_k - \widehat{G}_k\| + \|J_k - \widehat{J}_k\| \right\} ,
\end{align}
where $\|R_k \| \geq \|S_k^{-1}\| = 1/\bs_k^{\min} \geq 1/\kappa_S$ is used in the last inequality. Note that as $R_k = \begin{pmatrix}
I & 0 \\ 0 & S_k^{-1}
\end{pmatrix}$ and $S_k = \text{diag}(\bs_k^{(1)}, \dots, \bs_k^{(n)})$, we have $\|R_k \| \leq \|I\|+ \|S_k^{-1}\| = 1 + 1/\bs_k^{\min} = \frac{1 + \bs_k^{\min}}{\bs_k^{\min}} \leq \frac{1 + \kappa_S}{\bs_k^{\min}}$ (cf. Assumption~\ref{assump1}), which, together with $\Delta_k = \frac{\eta_k\beta_k}{\eta_{k}\sqrt{\delta_k} + \zeta } \geq \frac{\eta_{\min} \beta_k}{ \eta_{\max}\sqrt{\delta_{\max}} + \zeta }$ (cf. Lemma~\ref{lemma:eta_and_delta} and \eqref{eq:delta_max}) and $\barmu_k \leq \hatmu$ (cf. Lemma~\ref{lemma: mu_stabilize}), implies
\begin{align*}
 \frac{\kappa_{fcd} \| Q_k \|}{\barmu_k}  \frac{\min\{\Delta_k,\epsilon_s\}}{\|R_k\| }  & \geq  \frac{\kappa_{fcd} \| Q_k \|}{\hatmu \|R_k\|}  \min\left\{\frac{\eta_{\min} \beta_k}{\eta_{\max}\sqrt{\delta_{\max}} + \zeta },\epsilon_s\right\} \geq  \frac{\kappa_{fcd} \| Q_k \| \bs_k^{\min} }{\hatmu(1+\kappa_S)} \min\left\{\frac{\eta_{\min} \beta_k}{\eta_{\max}\sqrt{\delta_{\max}} + \zeta},  \epsilon_s \right\}.
\end{align*}
As $\phi_k/\bs_k^{\min}\leq \tau^{\max}$ (cf. Assumption~\ref{assump1}), we have $\bs_k^{\min} \geq \phi_k/\tau^{\max}$, which, together with 
$\beta_k \leq \beta_{\max}$, further leads to
\begin{equation}\label{eq:Q}
\frac{\kappa_{fcd} \| Q_k \|}{\barmu_k}  \frac{\min\{\Delta_k,\epsilon_s\}}{\|R_k\| }
\geq \frac{\kappa_{fcd} }{(1+\kappa_S)\tau^{\max} \hatmu }  \min\left\{\frac{\eta_{\min}}{\eta_{\max}\sqrt{\delta_{\max}} + \zeta},  \frac{\epsilon_s}{\beta_{\max}} \right\} \phi_k \beta_k \| Q_k \|.
\end{equation}
Combining \eqref{eq20} and \eqref{eq:Q} and dividing both sides by the coefficient of $\phi_k\beta_k\|Q_k\|$ in \eqref{eq:Q}, we complete the proof.
\end{proof}

\subsection{Proof of Lemma~\ref{lemma:4.12}}\label{proof_lemma:4.12}

\begin{proof}
We separate the proof into three parts: (1) $\mE[ \| \nabla f_k-\widehat{g}_k \| ] $; (2) $\mE[\| c_k - \widehat{c}_k \|] , \mE[ \| h_k - \widehat{h}_k \|] $; and (3) $\mE[\| G_k - \widehat{G}_k\|], \mE[ \| J_k - \widehat{J}_k\|]$.

\noindent $\bullet$ \textbf{Part 1.} Since $\|\nabla f_k \|\leq \kappa_{\nabla f}$ by Assumption~\ref{assump1}, we have $ \nabla f_k = \text{Proj}_{\mathcal{B}(\kappa_{\nabla f})}(\nabla f_k)$. By the definition of $\widehat{g}_k$ (cf. \eqref{eq:proj_momentum}), we have
\begin{align*}
\| \nabla f_k-\widehat{g}_k \| & = \| \text{Proj}_{\mathcal{B}(\kappa_{\nabla f})}(\nabla f_k)-\text{Proj}_{\mathcal{B}(\kappa_{\nabla f})}(\widetilde{g}_k) \| \leq \| \nabla f_k-\widetilde{g}_k \| \stackrel{\mathclap{\eqref{eq:momentum}}}{=} \| \nabla f_k - (1-\theta_k) \widetilde{g}_{k-1} - \theta_k \barg_k \| \\
& = \| \theta_k (\nabla f_k - \barg_k) + (1-\theta_k) (\nabla f_{k-1} - \widetilde{g}_{k-1} ) + (1-\theta_k)(\nabla f_k - \nabla f_{k-1}) \| .
\end{align*}
In the inequality, we use the fact that the projection onto a Euclidean ball is nonexpansive. The above recursive structure in the last equality implies that for $k\geq 1$,
\begin{multline*}
\| \nabla f_k-\widehat{g}_k \| \leq \bigg\| \prod_{j=1}^k(1-\theta_j) (\nabla f_{0} - \widetilde{g}_{0})
+ \sum_{t=1}^k \prod_{j=t}^{k}(1-\theta_j) (\nabla f_t - \nabla f_{t-1}) + \sum_{t=1}^k \theta_t  \prod_{j=t+1}^{k}(1-\theta_j) (\nabla f_t - \barg_t) \bigg\|.    
\end{multline*}
We denote $\Pi_{t:k} \coloneqq \prod_{j=t}^{k}(1-\theta_j)$ for $t\leq k$ with the convention $\Pi_{t:k}= 1$ for $t > k$. Taking expectations and noting that $\widetilde{g}_0 = \barg_0$ by construction, we have
\begin{multline}\label{eq:lemma11eq1}
\mE [ \|\nabla f_k-\widehat{g}_k \| ] \leq  \Pi_{1:k} \mE[ \| \nabla f_{0} - \bar{g}_{0} \| ] + \sum_{t=1}^k \Pi_{t:k} \mE[ \|\nabla f_t - \nabla f_{t-1} \| ] 
+ \mE\left[ \bigg\| \sum_{t=1}^k  \theta_t  \Pi_{t+1:k} (\nabla f_t - \barg_t) \bigg\| \right].
\end{multline}
Now we investigate the three terms on the right-hand side of \eqref{eq:lemma11eq1} separately. For the first term, we apply H\"older's inequality and Assumption~\ref{assump2} and obtain
\begin{equation}\label{eq:lemma11eq2}
\mE [ \| \nabla f_0 - \barg_0 \|    ]  \leq \left( \mE [ \| \nabla f_0 - \barg_0 \|^p    ] \right)^{1/p} = \left( \mE [ \mE_0[\| \nabla f_0 - \barg_0 \|^p  ]   ] \right)^{1/p} \leq \sigma_g .   
\end{equation}
In addition, by the Lipschitz continuity of $\nabla f(\bx)$, we have
\begin{align*}
\mE[\| \nabla f_t - \nabla f_{t-1} \| ] \leq \mE[ L_{\nabla f,t-1}\| \Delta\bx_{t-1} \|    ] \leq \mE [L_{\nabla f , t-1 }\Delta_{t-1} ] = \mE [L_{\nabla f , t-1 }\eta_{t-1}\alpha_{t-1}    ] = \mE \left[\frac{L_{\nabla f , t-1 }\eta_{t-1} \beta_{t-1} }{\eta_{t-1}\sqrt{\delta_{t-1}}+\zeta }\right].   
\end{align*}
By \eqref{def:control_para}, $\delta_{t-1} = L_{\nabla f , t-1 } + 2 \|\barH_{t-1}\| + \barmu_{t-2}(L_{G,t-1} + L_{J,t-1}) + \phi_{t-1}(\frac{2}{1-\epsilon_s} + 2 )\geq L_{\nabla f , t-1 }$. Thus,
\begin{equation*}
\frac{L_{\nabla f , t-1 }\eta_{t-1} \beta_{t-1} }{\eta_{t-1} \sqrt{\delta_{t-1}} +\zeta }  \leq  \frac{L_{\nabla f , t-1 }\eta_{t-1} \beta_{t-1} }{\eta_{t-1}\sqrt{\delta_{t-1}}} \leq  \frac{L_{\nabla f , t-1 }  \beta_{t-1} }{\sqrt{L_{\nabla f , t-1 }}} = \sqrt{L_{\nabla f , t-1 }} \beta_{t-1} \leq \sqrt{L_{\nabla f}}\beta_{t-1},  
\end{equation*}
where Assumption~\ref{assump1} is used in the last inequality. Therefore, we have
\begin{equation}\label{eq:lemma11eq3}
\mE[\| \nabla f_t - \nabla f_{t-1} \|    ] \leq \sqrt{L_{\nabla f}}\beta_{t-1} .
\end{equation}
For the last term of \eqref{eq:lemma11eq1}, we apply H\"older's inequality and get
\begin{align}\label{eq:lemma11eq4} 
& \mathbb{E}\left[\left\|\sum_{t=1}^k \theta_t  \Pi_{t+1:k} (\nabla f_t - \barg_t)\right\|   \right] 
\leq \left(\mathbb{E}\left[\left\|\sum_{t=1}^k \theta_t  \Pi_{t+1:k} \left(\nabla f_t-\barg_t\right)\right\|^p   \right] \right)^{1/p} \notag \\
& \stackrel{\text{Lemma~\ref{append_B:lemma2}}}{\leq} \left(2^{2-p}\sum_{t=1}^k \theta_t^p  \Pi_{t+1:k}^p \mathbb{E}\left[ \left\| \nabla f_t-\barg_t \right\|^p   \right] \right)^{1/p}  = \left(2^{2-p}\sum_{t=1}^k \theta_t^p  \Pi_{t+1:k}^p \mathbb{E}\left[\mE_t [ \left\| \nabla f_t-\barg_t \right\|^p ] \right] \right)^{1/p} \notag \\
& \stackrel{\text{Assump.~\ref{assump2}}}{\leq} \left(2^{2-p}\sum_{t=1}^k \theta_t^p  \Pi_{t+1:k}^p \sigma_g^p  \right)^{1/p}  \leq 2^{\frac{2}{p}-1} \sigma_g \left( \sum_{t=1}^k \theta_t^p  \Pi_{t+1:k}^p\right)^{1/p}.
\end{align}
Combining \eqref{eq:lemma11eq1}, \eqref{eq:lemma11eq2}, \eqref{eq:lemma11eq3}, and \eqref{eq:lemma11eq4}, we get
\begin{equation*}
\mE [ \|\nabla f_k-\widehat{g}_k \| ] \leq  \Pi_{1:k} \sigma_g  + \sqrt{L_{\nabla f}}\sum_{t=1}^k \Pi_{t:k} \beta_{t-1} + 2^{\frac{2}{p}-1} \sigma_g \left( \sum_{t=1}^k \theta_t^p  \Pi_{t+1:k}^p\right)^{1/p}.
\end{equation*}
\noindent $\bullet$ \textbf{Part 2.} 
As in the derivation of \eqref{eq:lemma11eq1}, we have
\begin{align}\label{eq:lemma11eq4.5}
\mE[\|c_k-\widehat{c}_k\|   ] & \leq \Pi_{1:k} \mE [ \| c_{0} - \bar{c}_{0} \|   ]  +  \sum_{t=1}^k \Pi_{t:k} \mE[\| c_t - c_{t-1} \|  ]  + \mE\left[\left\| \sum_{t=1}^k \theta_t \Pi_{t+1:k}  (c_t - \bar{c}_t) \right\|   \right].
\end{align}    
Using analysis identical to that of \eqref{eq:lemma11eq2} and \eqref{eq:lemma11eq4}, we have 
\begin{equation}\label{eq:lemma11eq5}
\mE [\| c_0 - \bar{c}_0 \|   ] \leq \left( \mE [ \| c_0 - \bar{c}_0 \|^p   ] \right)^{1/p} \leq \sigma_c  \text{ and }
\mE\left[\left\| \sum_{t=1}^k \theta_t \Pi_{t+1:k}  (c_t - \bar{c}_t) \right\|   \right] 
 \leq 2^{\frac{2}{p}-1} \sigma_c \left( \sum_{t=1}^k \theta_t^p  \Pi_{t+1:k}^p\right)^{1/p} .
\end{equation}
To analyze the second term in \eqref{eq:lemma11eq4.5}, we note that Assumption~\ref{assump1} only assumes the Lipschitz continuity of the constraint Jacobians. We thus apply a Taylor expansion and obtain
\begin{align}\label{lemma10_eq20}
\mE[\| c_t - c_{t-1} \|   ] & \leq \mE\left[\| G_{t-1}\| \| \Delta\bx_{t-1} \| + \frac{1}{2}L_{G,t-1} \|\Delta\bx_{t-1}\|^2   \right]  \leq \mE\left[\| G_{t-1}\| \Delta_{t-1} + \frac{1}{2}L_{G,t-1} \Delta_{t-1}^2   \right] \notag \\
& \leq \mE\left[ \frac{\eta_{t-1}\sqrt{\kappa_{2,A}} \beta_{t-1}}{\eta_{t-1} \sqrt{\delta_{t-1}}+\zeta} + \frac{\eta_{t-1}^2 L_{G,t-1} \beta_{t-1}^2 }{2(\eta_{t-1}\sqrt{\delta_{t-1}}+\zeta)^2}   \right],
\end{align}
where the last inequality uses $\|G_{t-1}\|\leq \kappa_G\leq \sqrt{\kappa_{2,A}}$ (cf. Assumption~\ref{assump1} and the discussion following it). To further upper bound the right-hand side, we note that
\begin{equation}\label{lemma10_eq21}
\frac{\eta_{t-1}\sqrt{\kappa_{2,A}} \beta_{t-1}}{\eta_{t-1}\sqrt{\delta_{t-1}}+\zeta} \leq \frac{\eta_{t-1}\sqrt{\kappa_{2,A}} \beta_{t-1}}{\zeta} \leq \frac{\eta_{\max}\sqrt{\kappa_{2,A}} \beta_{t-1}}{\zeta}.    
\end{equation}
Moreover, the definition in \eqref{def:control_para} implies $\delta_{t-1} = L_{\nabla f , t-1 }+ 2 \|\barH_{t-1}\| + \barmu_{t-2}(L_{G,t-1} + L_{J,t-1}) + \phi_{t-1}(\frac{2}{1-\epsilon_s}+2)  \geq \barmu_{t-2}L_{G,t-1} $. Therefore, we have
\begin{equation}\label{lemma10_eq22}
\frac{\eta_{t-1}^2 L_{G,t-1} \beta_{t-1}^2 }{2(\eta_{t-1}\sqrt{\delta_{t-1}}+\zeta)^2} \leq \frac{\eta_{t-1}^2 L_{G,t-1} \beta_{t-1}^2 }{2\eta_{t-1}^2\delta_{t-1}}  \leq \frac{L_{G,t-1} \beta_{t-1}^2 }{2 \delta_{t-1}} \leq \frac{\beta_{t-1}^2 }{2 \barmu_{t-2} } \leq \frac{ \beta_{t-1}^2 }{2 \barmu_{-1} } .
\end{equation}
Combining \eqref{lemma10_eq20}, \eqref{lemma10_eq21}, and \eqref{lemma10_eq22}, we have
\begin{align}\label{eq:lemma11eq7}
\mE[\| c_t - c_{t-1} \|   ] \leq \frac{\eta_{\max}\sqrt{\kappa_{2,A}} \beta_{t-1} }{\zeta} + \frac{ \beta_{t-1}^2 }{2 \barmu_{-1} } & = \left(\frac{\eta_{\max}\sqrt{\kappa_{2,A}} }{\zeta} + \frac{ \beta_{t-1} }{2 \barmu_{-1} } \right) \beta_{t-1} \notag \\
& \leq \underbrace{\left(\frac{\eta_{\max}\sqrt{\kappa_{2,A}} }{\zeta} + \frac{ \beta_{\max} }{2 \barmu_{-1} } \right)}_{\Upsilon_6} \beta_{t-1} .
\end{align}
Combining \eqref{eq:lemma11eq4.5}, \eqref{eq:lemma11eq5}, and \eqref{eq:lemma11eq7}, we have
\begin{equation*}
\mE[\|c_k-\widehat{c}_k\|   ]  \leq \Pi_{1:k} \sigma_c  + \Upsilon_6 \sum_{t=1}^k \Pi_{t:k} \beta_{t-1}   + 2^{\frac{2}{p}-1} \sigma_c \left( \sum_{t=1}^k \theta_t^p  \Pi_{t+1:k}^p\right)^{1/p} .
\end{equation*}
Using identical analysis, we also have
\begin{equation*}
\mE[\| h_k-\widehat{h}_k\|   ] \leq \Pi_{1:k} \sigma_h  + \Upsilon_6 \sum_{t=1}^k \Pi_{t:k} \beta_{t-1}   + 2^{\frac{2}{p}-1} \sigma_h \left( \sum_{t=1}^k \theta_t^p  \Pi_{t+1:k}^p\right)^{1/p} .
\end{equation*}
\noindent $\bullet$ \textbf{Part 3.} 
Since $\|G_k\|\leq \kappa_G$ by Assumption~\ref{assump1}, we have $\|\widetilde{G}_k-\widehat{G}_k\| = \max\{\|\widetilde{G}_k\|-\kappa_G,0\} \leq \max\{\|\widetilde{G}_k\|-\|G_k\|,0\} \leq \|\widetilde{G}_k-G_k\|$, and hence $\|G_k-\widehat{G}_k\| \leq \|G_k-\widetilde{G}_k\| + \|\widetilde{G}_k-\widehat{G}_k\| \leq 2\|G_k-\widetilde{G}_k\|$. With this bound, the derivation of \eqref{eq:lemma11eq1} gives
\begin{align*}
\mE[\|G_k-\widehat{G}_k\|   ] & \leq 2\Pi_{1:k} \mE [ \| G_{0} - \bar{G}_{0} \|   ]  +  2\sum_{t=1}^k \Pi_{t:k} \mE[\| G_t - G_{t-1} \|  ]  + 2\mE\left[\left\| \sum_{t=1}^k \theta_t \Pi_{t+1:k}  (G_t - \bar{G}_t) \right\| \right] .   
\end{align*}
For the first term, we use $\|\cdot\| \leq \|\cdot\|_F$ and H\"older's inequality to obtain
\begin{equation}\label{eq:lemma11eq8}
\mE [ \| G_0 - \bar{G}_0 \|   ] \leq \mE [ \| G_0 - \bar{G}_0 \|_F   ] \leq \left( \mE [ \| G_0 - \bar{G}_0 \|_F^p   ] \right)^{1/p} \leq \sigma_G. 
\end{equation}
For the second term, the Lipschitz continuity of $G(\bx)$ (cf. Assumption~\ref{assump1}) and $\delta_{t-1} = L_{\nabla f , t-1 }+ 2 \|\barH_{t-1}\| + \barmu_{t-2}(L_{G,t-1} + L_{J,t-1}) + \phi_{t-1}(\frac{2}{1-\epsilon_s}+2)  \geq \barmu_{t-2}L_{G,t-1} $ yield
\begin{align}\label{eq:lemma11eq9}
\mE[\| G_t - G_{t-1} \|   ] & \leq \mE[ L_{G,t-1}\| \Delta\bx_{t-1} \|   ] \leq \mE[ L_{G,t-1}\Delta_{t-1}   ]  = \mE\left[ \frac{\eta_{t-1} L_{G,t-1}\beta_{t-1} }{\eta_{t-1}\sqrt{\delta_{t-1}}+\zeta }   \right] \leq \mE\left[ \frac{\eta_{t-1} L_{G,t-1}\beta_{t-1} }{\eta_{t-1}\sqrt{\delta_{t-1}} }   \right] \notag \\
& \leq  \mE\bigg[\frac{ L_{G,t-1} \beta_{t-1} }{\sqrt{\barmu_{t-2}L_{G,t-1}}}\bigg] \leq  \mE\bigg[\frac{ \sqrt{L_{G,t-1}} \beta_{t-1} }{ \sqrt{\barmu_{-1}}}\bigg] \leq  \frac{ \sqrt{L_{G}} \beta_{t-1} }{ \sqrt{\barmu_{-1}}} .   
\end{align}
For the third term, by Lemma~\ref{append_B:lemma3}, we have
\begin{align}\label{eq:lemma11eq10}
\mE&\left[\left\| \sum_{t=1}^k \theta_t \Pi_{t+1:k}  (G_t - \bar{G}_t) \right\| \right]   \leq \mathbb{E}\left[\left\|\sum_{t=1}^k \theta_t \Pi_{t+1:k} (G_t - \bar{G}_t)\right\|_F   \right] \notag \\
& \leq \left(\mathbb{E}\left[\left\|\sum_{t=1}^k\theta_t \Pi_{t+1:k} \left(G_t-\bar{G}_t\right)\right\|_F^p   \right] \right)^{1/p}  \leq \left(2^{2-p}\sum_{t=1}^k \theta_t^p \Pi_{t+1:k}^p  \mathbb{E}\left[ \left\| G_t-\bar{G}_t \right\|_F^p  \right] \right)^{1/p} \notag \\
& \stackrel{\text{Assump.~\ref{assump2}}}{\leq} \left(2^{2-p} \sum_{t=1}^k\theta_t^p \Pi_{t+1:k}^p  \sigma_G^p  \right)^{1/p}  \leq 2^{\frac{2}{p}-1} \sigma_G \left( \sum_{t=1}^k\theta_t^p \Pi_{t+1:k}^p \right)^{1/p} .
\end{align}
Combining \eqref{eq:lemma11eq8}, \eqref{eq:lemma11eq9}, and \eqref{eq:lemma11eq10} leads to
\begin{equation*}
\mE[\|G_k-\widehat{G}_k\|  ]  \leq 2\Pi_{1:k} \sigma_G +  \frac{2\sqrt{L_G}}{\sqrt{\barmu_{-1}}} \sum_{t=1}^k \Pi_{t:k} \beta_{t-1} + 2^{\frac{2}{p}} \sigma_G \left( \sum_{t=1}^k\theta_t^p \Pi_{t+1:k}^p \right)^{1/p} .
\end{equation*}
Identically, we have
\begin{equation*}
 \mE[\| J_k-\widehat{J}_k\|  ]  \leq 2\Pi_{1:k} \sigma_J +  \frac{2\sqrt{L_J}}{\sqrt{\barmu_{-1}}} \sum_{t=1}^k \Pi_{t:k} \beta_{t-1} + 2^{\frac{2}{p}} \sigma_J \left( \sum_{t=1}^k\theta_t^p \Pi_{t+1:k}^p \right)^{1/p} .
\end{equation*}
We thus complete the proof.
\end{proof}

\section{Auxiliary Lemmas}

\begin{lemma}[{Adapted from \citealp[Lemma 3]{Leluc2023Asymptotic}}]\label{lem:polynomial_product_rate}
Let $\{\nu_k\}_{k\geq 1}$ be a nonnegative sequence converging to zero, and let $\lambda>0$, $m\geq1$, and $q\geq0$. Consider two nonnegative sequences $\{A_k\}_{k\geq0}$ and $\{\varepsilon_k\}_{k\geq1}$ such that, for all sufficiently large $k$, $A_k = (1-\lambda\nu_k)^m A_{k-1} + \nu_k^{q+1}\varepsilon_k$.
If $\nu_k = \nu_0/(k+1)^a$ with $\nu_0>0$ and $a\in(0, 1)$, then
\begin{equation*}
\limsup_{k\rightarrow\infty} \frac{A_k}{\nu_k^q} \leq \frac{1}{m\lambda}\limsup_{k\rightarrow\infty}\varepsilon_k.
\end{equation*}
\end{lemma}

\begin{lemma}[{Vector-valued Burkholder-type inequality, \citealp[Lemma D.1]{Fang2026Why}}]\label{append_B:lemma2}
Let $X_k, k=0,1,\dots,T-1$, be random vectors with $\mathbb{E}[X_k \mid X_{0:k-1} ]=\boldsymbol{0}$ and $\mathbb{E}[\|X_k\|^{p} ]<\infty$ for all $0 \leq k \leq T-1$ and some $p \in (1,2]$. Then, we have
\begin{equation*}
\mathbb{E}\left[ \left\| \sum_{k=0}^{T-1} X_k \right\| ^{p}   \right] \leq 2^{2-p} \sum_{k=0}^{T-1} \mathbb{E}[\|X_k\|^{p} ].	
\end{equation*}
\end{lemma}

\begin{lemma}[Matrix-valued Burkholder-type inequality]\label{append_B:lemma3}
Let $X_k\in\mathbb{R}^{d_1\times d_2}, k=0,1,\dots,T-1$, be random matrices  with $\mathbb{E}[X_k\mid X_{0:k-1} ]=\boldsymbol{0}$ and $\mathbb{E}[\|X_k\|_F^{p}]<\infty$ for all $0 \leq k \leq T-1$ and some $p \in (1,2]$. Then, we have
\begin{equation*}
\mathbb{E}\left[ \left\| \sum_{k=0}^{T-1} X_k \right\|_F ^{p} \right] \leq 2^{2-p} \sum_{k=0}^{T-1} \mathbb{E}[\|X_k\|_F^{p} ].	
\end{equation*}
\end{lemma}

\begin{proof}
This follows from Lemma~\ref{append_B:lemma2} applied to the vectorizations $\mathrm{vec}(X_k)\in\mathbb{R}^{d_1d_2}$, since $\|X\|_F=\|\mathrm{vec}(X)\|$ for any matrix $X$.
\end{proof}

\end{document}